\documentclass[11pt, english, reqno]{amsart}
\usepackage{fullpage}
\usepackage[utf8]{inputenc}
\usepackage[T1]{fontenc}
\usepackage{amsmath,amssymb,stmaryrd,array,multirow,dsfont,mathrsfs}
\usepackage{amsthm}
\usepackage{enumerate}
\usepackage{xcolor}
\usepackage{color}
\usepackage{hyperref}
\usepackage{indentfirst}
\usepackage{mathabx}

\usepackage{cite}
\usepackage[utf8]{inputenc}
\usepackage[T1]{fontenc}
\usepackage{microtype}
\usepackage{graphics}
\usepackage{amsmath,amssymb,stmaryrd,array,multirow,dsfont,mathrsfs}
\usepackage{amsthm}
\usepackage{xcolor}
\usepackage{color}
\usepackage{hyperref}

\graphicspath{{Images/}}

\xdefinecolor{darkgreen}{rgb}{0,0.4,0}

\newcommand\bpm{\begin{pmatrix}}
\newcommand\epm{\end{pmatrix}}

\newcommand{\beq}{\begin{equation}}
\newcommand{\eeq}{\end{equation}}
\newcommand{\beqs}{\begin{equation*}}
\newcommand{\eeqs}{\end{equation*}}
\newcommand{\ben}{\begin{eqnarray}}
\newcommand{\een}{\end{eqnarray}}
\newcommand{\beno}{\begin{eqnarray*}}
\newcommand{\eeno}{\end{eqnarray*}}
\newcommand{\ba}{\begin{align}}
\newcommand{\ea}{\end{align}}
\renewcommand{\Re}{{\rm Re}\,}
\renewcommand{\Im}{{\rm Im}\,}

\DeclareMathOperator{\Span}{Span}

\DeclareMathOperator{\Div}{div}

\newcommand{\Id}{{\rm Id}\,}
\newcommand{\Supp}{{\rm Supp}\,}

\newcommand{\Rmnum}[1]{\uppercase\expandafter{\romannumeral #1} }
 \numberwithin{equation}{section}
\usepackage{mathtools}

\DeclarePairedDelimiterX{\inp}[2]{\langle}{\rangle}{#1, #2}

\newtheorem{thm}{Theorem}[section]
\newtheorem{lem}[thm]{Lemma}
\newtheorem{prop}[thm]{Proposition}
\newtheorem{rmk}[thm]{Remark}
\newtheorem{ass}[thm]{Assumption}
\newtheorem*{rmkstar}{Remark}
\newtheorem{cor}[thm]{Corollary}

\def \Op {\mathrm{Op}}
\def \d {\mathrm {d}}
\def\cA{{\mathcal A}}
\def\cB{{\mathcal B}}

\def\cD{{\mathcal D}}
\def\cE{{\mathcal E}}
\def\cF{{\mathcal F}}

\def\cH{{\mathcal H}}

\def\cL{{\mathcal L}}

\def\cQ{{\mathcal Q}}
\def\cR{{\mathcal R}}
\def\cS{{\mathcal S}}
\def\cT{{\mathcal T}}
\def\cU{{\mathcal U}}

\let\f=\frac
\def \p {\partial}
\def\mC {\mathbb{C}}
\def\mR {\mathbb{R}}

\def \vep {\varepsilon}

\def \d {\mathrm{d}}

\def \pt {\partial_{t}}

\def \ba {\bar{\alpha}}

\def \diag {\textnormal{diag}}
\def \per {\mathrm{per}}
\def \vp {\varphi}
\def \i {\mathrm{i}}

\def \rx {\mathrm{x}}
\def \rz {\mathrm{z}}
\def \rW {\mathrm{W}}
\def \rL {\mathrm{L}}
\def \rF {\mathrm{F}}
\def \rR {\mathrm{R}}

\def \cL {\mathcal{L}}

\def \na{\nabla}

 \def \eps {\varepsilon}

\title{Nonlinear instability of finite-depth Stokes waves of arbitrary amplitude}
\date{\today}
\author{L.~Miguel Rodrigues}
\address{
Univ Rennes, CNRS, IRMAR - UMR 6625, F-35000 Rennes, France}
\email{{\tt luis-miguel.rodrigues@univ-rennes1.fr}}
\author{Changzhen Sun}
\address{Universit\'e Marie et Louis Pasteur, CNRS, Laboratoire de Math\'ematiques de Besan\c{c}on (UMR CNRS 6623), F-25000 Besançon, France.}

\email {changzhen.sun@cnrs.fr }
\begin{document}

\begin{abstract}
We prove that every spectrally unstable smooth finite-depth periodic gravity water wave is nonlinearly unstable under localized perturbations, with no restriction on its amplitude or the mechanism of spectral instability. Instability is understood in the space-modulated sense, that is, modulo admissible spatially varying phase shifts. Combined with our companion paper on spectral instability, this shows that, for almost every wavenumber, all but a discrete set of waves along the global bifurcation curve of Stokes waves are nonlinearly unstable. A major difficulty is that the second variation of the augmented Hamiltonian has infinitely many negative directions at each Floquet exponent, which prevents a direct application of the index theory developed by Lin and Zeng. Our key new ingredient is a high-frequency analysis of the linearized operator, which yields uniform resolvent estimates and shows that the semigroup growth bound equals the spectral bound. To implement Grenier's scheme, we establish well-posedness of the remainder equation in Sobolev spaces on the line, around a non-decaying approximate solution, up to the instability time.

\vspace{0.5em}

\vspace{0.5em}

\end{abstract}
\maketitle

\section{Introduction}
\subsection{The water wave problem}
The water-wave system describes the dynamics of an inviscid, incompressible fluid within a time-dependent, strip-like domain
\beqs
\Omega_{\zeta(t,\cdot)}=\big\{(x,z)\big| \,x\in \mR,\,-h< z< \zeta(t,x)\big\}
\eeqs
where $h>0$ is a fixed finite constant and $\zeta(t,x)$ denotes the free surface. The fluid velocity $(u,v)$ is divergence-free and related to the velocity potential by $ (u,v)=(\p_x \phi,\p_z \phi).$ Therefore
\beqs
\Delta\phi=0 \quad \text{ in }\Omega_{\zeta(t,\cdot)}
\eeqs
On the free surface, the equation is described by the kinematic and Bernoulli conditions
\begin{align}\label{o-sur}
\left\{\begin{aligned}&\p_t \zeta + \p_x \zeta\p_x \phi -\p_z \phi=0,\\
&\p_t \phi + \f12 |\nabla_{x,z}\phi|^2 +g\,\zeta=0.\end{aligned}\,\right.
\end{align}
where the pressure has been assumed to be zero on the free surface. On the bottom we impose
\beqs
\p_z\phi =0 \qquad \text{on } \,z=-h.
\eeqs
Traveling waves of speed $c$ are solutions of \eqref{o-sur} of the form $\zeta(x-ct),\phi(x-ct,z).$ Upon performing the change of variable and normalizations
\beqs
t\rightarrow \frac{c}{h}t,\quad x\rightarrow \frac{x-ct}{h},\quad z\rightarrow \frac{z}{h},\quad \zeta\rightarrow \frac{\zeta}{h},\quad \phi\rightarrow \frac{\phi}{c h},
\eeqs
the system reduces to
\begin{align*}
\left\{\begin{aligned}&\p_t \zeta-\p_x \zeta + \p_x \zeta\p_x \phi -\p_z \phi=0\\
&\p_t \phi -\p_x \phi+ \f12 |\nabla_{x,z}\phi|^2+\gamma\,\zeta=0\end{aligned}\,\right. &\hspace{2cm}\text{on $\{z=\zeta(t,\cdot)\}$}
\end{align*}
with
\beq\label{potential-eq}
\Delta \phi=0 \qquad \text{ in } \,\Omega_{\zeta}=\{-1<z<\zeta\}, \qquad \p_z\phi =0 \qquad \text{on } \,z=-1.
\eeq
In the above $\gamma:=\f{g\,h}{c^2}$ is the inverse square of the Froude number. By introducing the Dirichlet-Neumann operator
\beq\label{def-DN}
G[\zeta]\vp=\big(\p_z \phi-\p_x \phi \p_x \zeta\big)|_{z=\zeta},
\eeq
where $\phi$ solves \eqref{potential-eq} supplemented with the boundary condition $\phi =\vp$ on $ z=\zeta(t,x),$ the water-wave system can be further reduced in the Zakharov/Craig--Sulem formulation to the free surface as
\begin{align}\label{sur-mov-uni}
\left\{\begin{array}{l} \p_t \zeta =\p_x \zeta+ G[\zeta]\vp\,, \\
\p_t \vp=\p_x \vp-\f12 (\p_x \vp)^2+\f12 \f{\big(G[\zeta]\vp+\p_x \vp\p_x \zeta\big)^2}{1+(\p_x \zeta)^2}-\gamma\zeta\,.
\end{array} \right.
\end{align}
The periodic wave solution of \eqref{o-sur}, 
classically referred to as Stokes waves,
now corresponds to the steady solution of 
\eqref{sur-mov-uni}. 

\subsection{Linearization around Stokes waves}
In the sequel, we consider a fixed smooth $\ell$-periodic steady solution $\underline U=(\underline{\zeta},\underline{\vp})^t$ of \eqref{sur-mov-uni}, with $\underline{\zeta}$ nonconstant and $\inf_{\mR}(1+\underline{\zeta})>0$, and set $\kappa=2\pi/\ell$.  Denote
\beqs
\underline{B}:=\f{G[\underline{\zeta}]\underline{\vp}+\p_x\underline{\zeta}\p_x\underline{\vp}}{1+|\p_x\underline{\zeta}|^2},\qquad
\underline{V}:=\p_x\underline{\vp}-\underline{B}\p_x\underline{\zeta}
\eeqs
the traces of the vertical and horizontal velocities on the free surface, respectively.
We now linearize the system \eqref{sur-mov-uni} about $\underline U$. Using the shape derivative of the Dirichlet--Neumann operator with respect to the surface (see \cite[Theorem 3.2.1]{Lannes-book}), we obtain the linearized system
\begin{align*}
\pt \bpm \zeta\\\vp \epm =\cL \bpm \zeta\\\vp \epm
\end{align*}
where the unknowns $(\zeta,\vp)$ denote perturbations of the surface elevation and the surface velocity potential and the linearized operator is defined by
\begin{align*}
\cL=\bpm \p_x\big((1-\underline{V})\cdot\big)-G[\underline{\zeta}](\underline{B}\cdot) & G[\underline{\zeta}] \\[4pt] -\big(\gamma+\underline{B} \,\underline{V}'\big)-\underline{B} G[\underline{\zeta}](\underline{B}\cdot) & (1-\underline{V})\p_x+\underline{B} G[\underline{\zeta}] \epm.
\end{align*}
To simplify the structure of the linearized equations, we introduce ``good unknowns'' à la Alinhac: $$ W=P \bpm \zeta\\\vp \epm, \, \text{ with} \quad P:=\bpm 1 & 0 \\ -\underline{B} & 1\epm, $$ which solves a system with the compact form
\beq\label{def-L}
\p_t W=L W, \qquad \qquad L=P\cL P^{-1}= \left( \begin{array}{cc} \p_x\big((1-\underline{V}) \cdot\big) & G[\underline{\zeta}] \\[5pt]
-\gamma+(1-\underline{V})\underline{B}' & (1-\underline{V})\p_x
\end{array}\right)\, .
\eeq
We note that the smooth periodic wave $\underline {U}$
considered above satisfies the non-stagnation and Taylor sign conditions
\begin{align}\label{non-chara-local}
1-\underline{V}(x)>0,\qquad
\gamma-(1-\underline{V}(x))\underline{B}'(x)>0,
\qquad x\in\mR.
\end{align}
Indeed, the relative stream function $\Psi$, defined by
$\p_z\Psi=1-\p_x\phi$ and $\p_x\Psi=\p_z\phi$, is harmonic,
$\ell$-periodic in $x$, and constant on the free surface
and on the bottom. Since $\p_z\Psi$ has mean one on $\{z=-1\}$, by the maximum principle and Hopf's lemma, the value of $\Psi$ on the free surface is larger than that on the bottom. A further application of Hopf's lemma
gives $1-\underline V=\p_z\Psi|_{z=\underline{\zeta}}>0$. The second condition is the Taylor sign condition and will be recalled in Subsection~\ref{subsec-prelim-ww}.

The aim of this work is to show that any spectrally unstable Stokes wave is also nonlinearly unstable. We thus make the following spectral instability assumption.
\begin{ass}\label{ass-wave}
The operator $L$ acting on
$L^2(\mR)\times\sqrt{G[0]}^{-1}L^2(\mR)$ satisfies
\begin{align}\label{specinsta-condition}
\sigma(L)\cap\{z\in\mC:\Re z>0\}\neq\varnothing.
\end{align}
\end{ass}

\begin{rmkstar}
In our companion paper \cite{RSY-large}, we prove that Assumption~\ref{ass-wave} holds generically along the global bifurcation curve of Stokes waves constructed in \cite{CSV-acta}: for almost every wave number $\kappa>0$, the corresponding periodic waves satisfy the assumption except possibly for a discrete set of values of the bifurcation parameter. Moreover, outside a possibly larger countable exceptional set, the spectrum contains infinitely many instability bubbles. The mechanism based on analytic reparametrization in \cite{RSY-large} may also apply to other branches admitting an analytic reparametrization, as constructed for instance in \cite{KL-23}, provided the corresponding instability indices are not identically zero along those branches. Let us also mention the existence of subharmonic bifurcations from the primary branch established in \cite{Koz23,Koz24}.
The nonlinear instability result of the present paper does not depend on the existence of an analytic parametrization.
\end{rmkstar}

\subsection{Main result--linear instability implies nonlinear instability}
We now fix a periodic wave $\underline U=(\underline{\zeta},\underline{\vp})^{\rm t}$ satisfying Assumption~\ref{ass-wave}. Our main result shows that every such wave is nonlinearly unstable under localized perturbations, when instability is measured in the space-modulated distance:
\begin{align}\label{space-modulatednorm}
N(W,\underline{U}):=\inf_{\substack{\psi\in L^{\infty}(\mR), \, \p_x \psi\in L^2\cap L^1(\mR) ,\\\Supp \hat{\psi}\subset [-\pi/\ell,\pi/\ell]}}\|W-\underline{U}\circ (\Id-\psi)\|_{X^0(\mR)}+\|\p_x\psi\|_{L^2\cap L^1(\mR)},
\end{align}
\begin{thm}\label{thm-nonlinear}
Let $\underline U$ be a smooth $\ell$-periodic steady solution of \eqref{sur-mov-uni}, with $\underline{\zeta}$ nonconstant, $\inf_{\mR}(1+\underline{\zeta})>0$, satisfying Assumption~\ref{ass-wave}. There exists $\theta_1>0$ such that, for any sufficiently small $\delta>0$, there exist initial data $U^\delta(0,x)=(\zeta^\delta,\vp^\delta)(0,x)$ satisfying
\beqs
\|U^\delta(0,\cdot)-\underline U(\cdot)\|_{X^r}\leq \delta
\eeqs
for $r>0$ sufficiently large, such that the corresponding solution $U^\delta(t,x)$ of the water-wave system exists uniquely on a time interval $[0,T_\delta]$, with $ T_\delta\sim \log \f1\delta$ and satisfies
\beqs
N\big(U^\delta(T_\delta),\underline U\big)\geq \theta_1 .
\eeqs
\end{thm}
Combining Theorem~\ref{thm-nonlinear} with the results of \cite{RSY-large},
we deduce that, for almost every wavenumber $\kappa>0$, all but a discrete set of waves along the global bifurcation curve of $\frac{2\pi}{\kappa}$-periodic
waves constructed in \cite{CSV-acta} are nonlinearly unstable under localized perturbations in the space-modulated sense.

\subsubsection{Background on the spectral stability of Stokes waves}
The stability of Stokes waves—periodic traveling wave solutions of the gravity water wave equations—has been an important theme in the study of water waves. A key phenomenon in this context is modulational instability, where long-wavelength perturbations can cause the wave train to destabilize. This effect, commonly referred to as the Benjamin--Feir instability, was first observed by Benjamin and Feir through experiments and formal calculations in the 1960s \cite{benjamin1967disintegration}. A rigorous mathematical foundation was laid by Bridges and Mielke \cite{BM-BFins}, who analyzed the modulational stability of Stokes waves in finite depth using a Hamiltonian spatial dynamics framework and center-manifold reduction. Recently, Nguyen and Strauss \cite{Nguyen-Strauss} proved modulational instability of deep-water Stokes waves, a situation where the spatial center-manifold reduction cannot be employed. In \cite{Hur-Yang-ARMA}, Hur and Yang re-examined the spectral instability of finite-depth Stokes waves using the Evans function approach. They identified a criterion for modulational instability and also detected instability at the next spectral crossing away from the origin. In a series of papers \cite{BMP-ARMA,BMP-deep,berti-highfreq}, Berti et al. investigated the stability of Stokes waves based on Bloch--Floquet theory by employing the analytic perturbation theory of Kato \cite{Kato}. We also refer to \cite{CDT-highfreq} for a formal perturbative analysis and numerical simulations concerning the high-frequency instabilities of Stokes waves. Recent progress includes the study of gravity-capillary periodic waves \cite{Hur-Yang-capillary,SW-capillary,Hsiao-Maspero}, the (in-)stability of planar Stokes waves under transverse perturbations \cite{CNS-deep,CNS-finite}, and the study of combined longitudinal and transverse perturbations \cite{JRSY-cmp}.

Beyond the small-amplitude regime discussed above, large-amplitude Stokes waves have also been investigated in recent numerical studies \cite{Bernard-PNAS,Benard-JFM}. We also mention the recent work \cite{Dmitry-steepStokes-deep} on recurrent bifurcations of the modulational stability spectrum for steep deep-water Stokes waves. 
As shown in \cite{RSY-large}, spectral instability is a generic phenomenon along the global bifurcation curve: generically, the waves exhibit infinitely many high-frequency instability bubbles. We also refer to the introduction of \cite{RSY-large} for a more comprehensive account of the background on the spectral (in)stability of Stokes waves.

All of the above results concern the \textit{spectral} (in-)stability of Stokes waves. To our knowledge, the only work so far addressing \textit{nonlinear} instability is due to Chen and Su \cite{chen-su}. By rigorously justifying the NLS approximation and leveraging the modulational instability of periodic NLS waves, they established the nonlinear instability of \textit{small-amplitude} Stokes waves under subharmonic perturbations (i.e., perturbations that are periodic with a period equal to an integer multiple of the Stokes-wave period), without relying directly on the spectral instability of the underlying Stokes waves. However, this method does not seem to extend to large-amplitude waves, for which a rigorous modulation approximation of this type is not presently available.
\subsubsection{Comments on the nonlinear instability result Theorem \ref{thm-nonlinear} }
For the nonlinear problem,
it would be quite interesting to obtain a complete invariant-manifold description of the dynamics near a Stokes wave, in analogy with the stable/unstable manifold theory constructed for solitary waves; see for instance \cite{Nakanishi-Schlag-book,Jin-Lin-Zeng-gkdv,Jin-Lin-Zeng-GP,shatah-zeng_capillarywaves}, or other configurations, such as capillary jets, see \cite{shao-yang-jets}. This appears to be a very delicate problem for \textit{pure gravity} Stokes waves under localized perturbations. Indeed, after Bloch--Floquet decomposition, the unstable spectrum is described by spectral bands depending on the Floquet parameter, rather than by a finite collection of isolated eigenvalues. Moreover, in the pure gravity case the high-frequency dispersion is only of order ${1/2}$, and Stokes waves may exhibit infinitely many high-frequency instability bubbles \cite{berti-highfreq,RSY-large}. Thus the unstable directions on the line should be viewed as families of Bloch wave packets, possibly distributed over infinitely many frequency regions, rather than as a finite-dimensional unstable eigenspace. This feature makes the classical finite-dimensional invariant-manifold picture from solitary-wave theory difficult to implement in the present problem.

For this reason, we focus here on proving a nonlinear instability result, following the general approach pioneered by Grenier \cite{Grenier}. Starting from an unstable Bloch
wave packet, we use the semigroup estimates to construct an approximate solution whose leading part grows according to the linearized dynamics. The energy estimates
for the remainder only provide an exponential growth rate that may exceed the spectral bound; we compensate for this by taking an approximate solution of
sufficiently high order. This shows that the growth predicted by the linearized dynamics persists up to the logarithmic instability time.
This is in the same spirit as the study of nonlinear transverse
instability of solitary waves \cite{RT_solitary}.

The proof contains three main new ingredients. First, we establish semigroup estimates for the linearized operator around a large-amplitude Stokes wave. These estimates cannot be obtained by a direct application of existing methods such as the index theory developed by Lin and Zeng \cite{Lin-Zeng}. The idea behind the Lin--Zeng index theory is to exploit the Hamiltonian structure $L=J\mathcal A$ and to relate the number of unstable eigenvalues of $L$ to the Morse index of the constrained Hessian $\mathcal A$. When $\mathcal A$ has only finitely many negative directions, this provides a powerful finite-dimensional counting mechanism and serves as an effective tool for deriving suitable semigroup estimates. In the present problem, however, this mechanism does not directly apply: after Floquet--Bloch decomposition, the fibered Hessian has infinitely many negative directions, due to the high-frequency contribution of the momentum term in the augmented Hamiltonian. Thus the usual finite-dimensional index count does not yield the uniform semigroup bounds needed for building an approximate solution.

Let us explain the obstruction more explicitly. In the moving frame, the water-wave system has the Hamiltonian structure associated with the augmented Hamiltonian
\beqs
\mathcal H(\zeta,\vp) := \f12\int_{\mR}\vp\,G[\zeta]\vp\,\d x +\f{\gamma}{2}\int_{\mR}\zeta^2\,\d x -\int_{\mR}\zeta\,\p_x\vp\,\d x .
\eeqs
Here the last term is the momentum contribution coming from the passage to the moving frame. The Stokes wave $\underline U=(\underline{\zeta},\underline{\vp})^t$ is a critical point of $\mathcal H$. If one introduces the good unknown
\beqs
W=(\varsigma, \psi)^t,\qquad \psi= \varphi-\underline{B}\,\varsigma,
\eeqs
then the second variation of $\mathcal H$ at $\underline U$ takes the form
\beqs
\langle \mathcal A W,W\rangle=\int_{\mR} \Big(\psi\,G[\underline{\zeta}]\psi +\underline{w}\varsigma^2-2 \underline{d}\, \varsigma\,\p_x \psi\Big)\,\d x,
\eeqs
where
\beqs
\underline{d}:=1-\underline{V}, \qquad \underline{w}:=\gamma-\underline{d}\p_x\underline{B} .
\eeqs
Equivalently,
\beqs
\mathcal A=
\begin{pmatrix}
\underline{w} & -\underline{d}\p_x \\
\p_x\big(\underline{d}\cdot\big) & G[\underline{\zeta}]
\end{pmatrix}.
\eeqs
After the Floquet--Bloch decomposition, the corresponding fibered Hessian is
\beqs
\mathcal A_\xi=
\begin{pmatrix}
\underline{w} & -\underline{d}(\p_{x}+\i\,\xi) \\[4pt]
(\p_{x}+\i\,\xi)\big(\underline{d}\cdot\big) & G_\xi[\underline{\zeta}]
\end{pmatrix},
\qquad \text{ with \,} G_{\xi}[\underline{\zeta}]:=e^{-\i\,\xi x}G[\underline{\zeta}] e^{\i\,\xi x}.
\eeqs
The source of the difficulty can already be seen from the high-frequency principal part. Since $G_{\xi}[\underline{\zeta}]-G_{\xi}[0]\in \Psi^0,$ the principal symbol is
\beqs
a(x,\eta)=
\begin{pmatrix}
0 & -\i \underline{d}(x)\eta \\
\i \underline{d}(x)\eta & \eta \tanh(\eta)
\end{pmatrix}, \qquad \eta:=n\kappa+\xi.
\eeqs
The eigenvalues of this principal (matrix-valued) symbol are
\beqs
\nu_\pm(x,\eta) =\f12\left(\eta\tanh(\eta) \pm \sqrt{(\eta\tanh(\eta))^2+4\,\underline{d}^2(x)\eta^2} \right).
\eeqs
In particular, as $|\eta|\to+\infty$,
\beqs
\nu_-(x,\eta) = -\f12\big(\sqrt{1+4\underline{d}(x)^2}-1\big)|\eta| +O(1).
\eeqs
Since $\underline{d}$ is bounded from below by a positive constant (see \eqref{non-chara-local}), the negative branch is a first order pseudo-differential operator with negative principal symbol. 
Therefore, after a pseudo-differential diagonalization at high frequency of $\cA_\xi$, one obtains a negative scalar branch whose principal symbol is elliptic and strictly negative of order one. By the G{\r a}rding inequality, this branch contributes infinitely many negative eigenvalues to each Floquet fiber $\mathcal{A}_\xi$. Thus each Floquet fiber contains infinitely many negative directions at high frequency. Let us notice that this phenomenon is caused by the momentum part of the augmented Hamiltonian, which contributes the order-one off-diagonal term
\beqs
-\int (1-\underline{V})\varsigma\,\p_x\psi\,\d x .
\eeqs
Consequently, the second variation of the fibered Hamiltonian does not have finite Morse index, and the index count theory developed in \cite{Lin-Zeng} could not be applied to obtain the semigroup estimates needed here. We therefore prove the semigroup estimates directly, through a new high-frequency analysis of the linearized water-wave operator. We also point out that the strategy used here appears to be robust and may be applicable to other problems, in particular to models with sublinear dispersion.

Second, we need a local well-posedness theory adapted to the nonlinear remainder around the periodic wave. Let us stress that there is already a very rich literature on the Cauchy theory for water waves. The local well-posedness theory in Sobolev spaces was initiated, for general gravity water waves, by the seminal works of Wu \cite{Wu-2D,Wu-3D}; see also the geometric approach of Shatah--Zeng \cite{Shatah-Zeng}. For the finite-depth gravity water-wave problem considered here, local well-posedness in the usual Sobolev spaces was established in \cite{Lannes-JAMS,ABZ-gravity}, while a theory in uniformly local Sobolev spaces was developed in \cite{ABZ-uniformlocal}. The latter framework is especially close in spirit to our setting, since it allows one to treat non-decaying solutions such as perturbations of periodic waves. However, the result in uniformly local Sobolev spaces \cite{ABZ-uniformlocal} controls the full solution in a uniformly local topology. For the implementation of Grenier's scheme, we need a more precise statement: the exact solution should remain close to the approximate solution in the usual localized Sobolev space, namely the difference $U=U^\delta-U^a$ has to be controlled in $H^m(\mR)$-type norms on the logarithmic instability time scale. This does not seem to follow directly from the existing uniformly local theory, since the difference between a uniformly local solution and a periodic wave is not automatically controlled in the usual Sobolev space. We therefore derive a local well-posedness and continuation result directly for the remainder equation. The argument follows the usual good-unknown approach for the water-wave system, but some additional care is needed because the approximate solution is not localized. In particular, we need estimates for differences of Dirichlet--Neumann operators in which the approximate solution is controlled in uniform norms, whereas the difference is estimated in the usual Sobolev spaces. Similar estimates are also needed for the differences of the surface velocities and of the Taylor coefficients. To avoid derivative loss, we introduce second-order good unknowns for both the exact and approximate solutions and work with their difference. The corresponding remainder equations contain several additional terms, but these terms can be estimated in such a way that the localized Sobolev regularity is preserved. This allows us to close the energy estimates for the remainder and to continue the solution up to the logarithmic instability time.

Third, we obtain nonlinear instability in a space-modulated distance. This is the appropriate notion for periodic waves, since localized phase shifts should be factored out when measuring the distance to the orbit of the wave, see for instance, \cite{JNRZ}. This formulation is sharper and more intrinsic than the direct-distance instability used for instance in \cite{Lin-nonlinear}. The proof relies on separating the unstable component from the neutral translation direction and showing that the projection of the leading unstable wave packet remains of size at least comparable to $\theta$ at the instability time, while the higher-order approximate terms and the nonlinear remainder remain of smaller order.

\section{Semigroup estimates}
We begin with a uniform resolvent estimate for the operator $L$ defined in \eqref{def-L}, which is the key ingredient in the proof of the semigroup bounds.
\begin{lem}\label{lem-reso-L}
Let $\mu_0:=\sup\,\{\Re \lambda\,|\,\lambda\in \sigma(L)\}.$ For any $\mu_1>\mu_0,$ there exists a constant $C(\mu_1)\in (0,+\infty),$ such that the following uniform resolvent estimate holds
\begin{align}\label{Resol-es}
\sup_{\lambda=\mu_1+\i \tau} \|(\lambda I-L)^{-1}\|_{X^0}\leq C(\mu_1)
\end{align}
where $X^0=L^2(\mR)\times \sqrt{G[0]}^{-1}L^2(\mR).$
Moreover, the spectrum of $L$ satisfies
\beq\label{property-infty}
\lim_{M\rightarrow+\infty}
\sup \big\{\Re z:z\in\sigma(L),\
\Re z\geq 0,\ |\Im z|\geq M\big\}=0.
\eeq
\end{lem}

\begin{proof}[Proof of Lemma \ref{lem-reso-L}]
Let us observe that for any $\tau\in\mR,$ $\mu_1+\i\tau\in \rho(L).$ By the continuity of the resolvent, for any $M>0,$ there is $C(\mu_1,M)<+\infty$ such that
\begin{align*}
\sup_{ 
|\tau|\leq M} \|(\mu_1+\i\tau-L)^{-1}\|_{X^0}\leq C(\mu_1,M).
\end{align*}
As a result, it suffices to establish the uniform resolvent estimate when $|\tau|\geq M$ for $M$ sufficiently large. Assume $W$ solves
\begin{align}\label{resolpb-0}
(\lambda I-L)W=F .
\end{align}
To continue, we perform several transformations of the above equation.

\textit{Step 1. Change the linear operator into a simpler form.} The presence of the Dirichlet--Neumann operator $G[\underline{\zeta}]$ in the linearized operator $L$ (see \eqref{def-L}) makes the spectral analysis more delicate, particularly for waves of large amplitude. To address this, inspired by \cite{Pego-Sun,CNS-finite}, we use a conformal mapping to recast $L$ into a more convenient form. By Lemma~\ref{lem-conformal}, there exist $\ell_c>0$ and a conformal mapping $Z_{1}(\rx,\rz)+\i Z_{2}(\rx,\rz)$ from $\Omega_0=\mR\times(-1, 0)$ onto $\Omega_{\underline{\zeta}}$ which satisfies
\begin{align*}
Z_{1}(\rx+\ell_c,\rz)&=Z_1(\rx,\rz)+\ell,& Z_{2}(\rx+\ell_c, \rz)&=Z_2(\rx,\rz),&& \\
Z_{2}(\rx,0)&=\underline{\zeta}\circ Z_{1}(\rx,0)=:u(\rx),&Z_{2}(\rx,-1)&=-1.
\end{align*}
Moreover, the `Riemann stretch' $\rho(\rx):=Z_{1}(\rx,0)$ satisfies $\rho'(\rx)>0$ for $\rx\in\mR$. Following \cite{Pego-Sun}, we introduce the pullback and weighted pullback operators acting on functions $f:\mR\mapsto \mR$ by
\begin{align*}
\rho_{\#} f=f\circ \rho, \quad \rho_{*} f= \rho' \rho_{\#} f = \rho' (f\circ \rho).
\end{align*}
Then by the definition of the DN operator \eqref{def-DN}, we can verify that
\beq\label{changeDN}
\rho_{*}G[\underline{\zeta}]=G[0]\rho_{\#}
\eeq
where $G[0]=|D_{\rx}|\tanh(|D_{\rx}|)$ denotes the Dirichlet--Neumann operator for the flat strip $\Omega_0$. Since $\rho$ is smooth and is a diffeomorphism of $\mR$ onto itself, for any $r\in \mR,$ any $f\in H^r,$
\begin{align*}
\|f\|_{H^r} \sim \|\rho_{\#} f\|_{H^r}.
\end{align*}
Let $\mathrm{W}=(\rho_{*}W^1,\;\rho_{\#}W^2)^T$ and $\mathrm{F}=(\rho_{*}F_1,\;\rho_{\#}F_2)^T.$ Using \eqref{changeDN}, the resolvent problem \eqref{resolpb-0} is equivalent to
\begin{align}\label{resolpb-1}
(\lambda I-\mathrm{L})\mathrm{W}=\mathrm{F}
\end{align}
where
\begin{align*}
\mathrm{L}:=\bpm \p_{\rx} (\underline{\mathrm{d}}\cdot)&G[0]\\-\underline{\mathrm{w}}&\underline{\mathrm{d}}\,\p_{\rx} \epm,
\end{align*}
with $\underline{\mathrm{d}}(\rx)$ and $\underline{\mathrm{w}}(\rx)$ defined by
\begin{align*}
\underline{\mathrm{d}}(\rx)=\f{1-\rho_{\#}\underline{V}} {\rho'}(\rx),\qquad \underline{\mathrm{w}}(\rx)=\f{\gamma-(1-\rho_{\#}\underline{V})\rho_{\#}\underline{B}'}{\rho'}(\rx).
\end{align*}
Note that by \eqref{non-chara-local}, $\underline{\mathrm{d}}(\cdot)$ and $\underline{\mathrm{w}}(\cdot)$ are strictly positive and $\ell_c$-periodic functions.

\textit{Step 2. Diagonalization of the operator $\mathrm{L}.$ } Let
\begin{align*}
\mathrm{L}_{1}=\cT_1\, \mathrm{L} \cT_1^{-1} \quad \text{ with }\,\, \cT_1=\bpm 1 & 0\\ 0 & \sqrt{G[0]}\epm .
\end{align*}
Then \eqref{resolpb-1} is equivalent to
\begin{align*}
(\lambda I -\mathrm{L}_1)(\cT_1 \rW)=\cT_1 \,\rF
\end{align*}
Since $\|\cT_1 \cdot \|_{L^2(\mR)^2}\sim \|\cdot\|_{X^0(\mR)},$ it suffices to show that for $|\Im \lambda|\geq M\gg 1,$ there exists $C_2(\mu_1,M)<+\infty$
\begin{align*}
\|(\lambda I-\rL_1)^{-1}\|_{B(L^2(\mR)^2)}\leq C_2(\mu_1,M).
\end{align*}
Direct computations show that
\begin{align*}
\rL_1&=\left( \begin{array}{cc} \p_{\rx}(\underline{\mathrm{d}}\,\cdot) & \sqrt{G[0]} \\[5pt]-\sqrt{G[0]} \big(\underline{\mathrm{w}}\cdot\big)& \underline{\mathrm{d}} \, \p_{\rx}+[ \sqrt{G[0]}, \underline{\mathrm{d}}]\p_{\rx} \sqrt{G[0]}^{-1}\end{array}\right)\\
&=\left( \begin{array}{cc} \underline{\mathrm{d}}\p_{\rx} & \sqrt{G[0]} \\[5pt]-\sqrt{G[0]} \big(\underline{\mathrm{w}}\cdot\big)& \underline{\mathrm{d}} \p_{\rx}\end{array}\right)+\left( \begin{array}{cc} \underline{\mathrm{d}}' & 0 \\[5pt] 0& \f12 \underline{\mathrm{d}}'\end{array}\right)+\rR_{1, -1}.
\end{align*}
where $\rR_{1, -1} $ is a matrix-valued pseudodifferential operator (PDO) of order $-1.$ Note that by standard result of commutators of PDOs, it holds that
\begin{align*}
[ \sqrt{G[0]}, \underline{\mathrm{d}}]\p_{\rx} \sqrt{G[0]}^{-1}&=\Op \bigg(\big\{\sqrt{\eta\tanh \eta},\underline{\mathrm{d}}(\rx)\big\} \f{\,\eta}{\sqrt{\eta\tanh \eta}}\bigg) + \Psi^{-1}\\
&= \Op\bigg( \f{1}{2} \underline{\mathrm{d}}' (\rx) \big(1+\f{2\eta}{\sinh (2\eta)}\big) \bigg)+\Psi^{-1}=\f{1}{2} \underline{\mathrm{d}}' (\rx)+\Psi^{-1}.
\end{align*}
Let us remark that
the remainder operator exhibits no singular behavior at low frequencies.

We now symmetrize the leading order of $\rL_1$ by using the pseudo-differential calculus.
Define
\begin{align*}
\cT_2=\frac{1}{2}\left( \begin{array}{cc} 1 & -\i\sqrt{\underline{\mathrm{w}}}^{-1}\\
1 & \i\sqrt{\underline{\mathrm{w}}}^{-1}
\end{array}\right), \qquad   \cT_2^{-1}=\left( \begin{array}{cc}
1 & 1\\
\i\sqrt{\underline{\mathrm{w}}} & - \i\sqrt{\underline{\mathrm{w}}}
\end{array}\right),
\end{align*}
and
\begin{align*}
\lambda_{\pm,1}(\rx,D_{\rx})= \underline{\mathrm{d}}(\rx) \p_{\rx}\pm \i \sqrt{\underline{\mathrm{w}}(\rx)}\sqrt{ |D_{\rx}|\tanh(|D_{\rx}|)}\,.
\end{align*}
Then we compute
\beq \label{sec-trans}
\begin{aligned}
\cT_2\, \rL_1 \cT_2^{-1}&=\bpm \lambda_{+,1}(\rx,D_{\rx})& 0\\0 & \lambda_{-,1}(\rx,D_{\rx}) \epm + \cT_2\, \bpm \underline{\mathrm{d}}' & 0\\ 0 &\f{\underline{\mathrm{d}}}{2}\big(\f{\underline{\mathrm{d}}'}{\underline{\mathrm{d}}}+\f{\underline{\mathrm{w}}'}{\underline{\mathrm{w}}}\big) \epm \cT_2^{-1}+\rR_{2,-\f12}\\
&=\bpm \lambda_{+,1}(\rx,D_{\rx})& 0\\0 & \lambda_{-,1}(\rx,D_{\rx}) \epm + 
\bpm m_0 & m_1\\ m_1 & m_0\epm +\rR_{2,-\f12}
\end{aligned}
\eeq
where
\begin{align*}
m_0:=\f{\underline{\mathrm{d}}}{4}\big(\f{3\underline{\mathrm{d}}'}{\underline{\mathrm{d}}}+\f{\underline{\mathrm{w}}'}{\underline{\mathrm{w}}}\big) ,\qquad m_1:=\f{\underline{\mathrm{d}}}{4}\big(\f{\underline{\mathrm{d}}'}{\underline{\mathrm{d}}}-\f{\underline{\mathrm{w}}'}{\underline{\mathrm{w}}}\big).
\end{align*}
Hereafter we denote $\rR_{m, -\f12} (m\in \mathbb{N})$ some matrix-valued pseudo-differential operator (PDO) of order $-1/2.$ We now perform another transformation to remove the zero-order off-diagonal entries on the right-hand side of \eqref{sec-trans}, thereby diagonalizing the operator $\rL_1$ up to zero order. Define
\begin{align*}
\cT_3=\Op\bigg(\Id+ \bpm 0 & \frac{m_1}{2\i \sqrt{\underline{\mathrm{w}}}} \f{1}{\big(J^2+\eta^2\big)^{1/4}} \\ -\frac{m_1}{2\i \sqrt{\underline{\mathrm{w}}}} \f{1}{(J^2+\eta^2)^{1/4}}& 0 \epm \bigg),
\end{align*}
where $J\gg 1$ is sufficiently large so that $\cT_3^{-1}$ exists. We can compute that
\begin{align*}
\rL_3:= \cT_3 \cT_2\, \rL_1 \cT_2^{-1}\cT_3^{-1}&= \cT_3 \bpm \lambda_{+,1}(\rx,D_{\rx})& 0\\0 & \lambda_{-,1}(\rx,D_{\rx}) \epm \cT_3^{-1} + \bpm m_0 & m_1\\ m_1 & m_0\epm +\tilde{\rR}_{3,-\f12} \\
&= \bpm {\lambda}_{+}(\rx,D_{\rx})& 0\\0 & {\lambda}_{-}(\rx,D_{\rx}) \epm +{\rR}_{3,-\f12}
\end{align*}
where
\beq\label{leadingop}
{\lambda}_{\pm}(\rx,D_{\rx})=\underline{\mathrm{d}}(\rx) \p_{\rx}\pm \i \sqrt{\underline{\mathrm{w}}(\rx)}\sqrt{ |D_{\rx}|\tanh(|D_{\rx}|)}+m_0(\rx).
\eeq
Since $\cT_2,\cT_3$ are bounded operators in $L^2(\mR)^2,$ we are reduced to studying the resolvent $(\lambda I-\rL_3)^{-1}$ in $L^2(\mR)^2.$

\textit{Step 3. Make the diagonal entries constant coefficient.} The presence of the variable coefficients $\underline{\mathrm{d}}(\rx),\sqrt{\underline{\mathrm{w}}}, m_0(x)$ in \eqref{leadingop} complicates the subsequent analysis. We therefore perform an additional change of variables to make this coefficient constant. Let
\beq\label{ycoordinates}
y=Y(\rx)=c\int_0^{\rx} \f{1}{\underline{\mathrm{d}}(\tau)}\d \tau,\, \,\qquad \text{ with }\,\, c:=\bigg(\f{1}{\ell_c}\int_0^{\ell_c}\, \f{1}{\underline{\mathrm{d}}(\tau)}\d \tau\bigg)^{-1}\in\mR.
\eeq
Then $Y(\rx+\ell_c)=Y(\rx)+\ell_c$ and $Y'(\rx)=\f{c}{\, \underline{\mathrm{d}}(\rx)}>0$ for any $\rx\in\mR,$ so that the inverse map exists and we denote it as $X(y).$ On the one hand,
\begin{align*}
(\underline{\mathrm{d}}(\rx)\p_{\rx} f) \big(X(y)\big)= c \p_y \big(f\circ X(y)\big).
\end{align*}
On the other hand, by Proposition \ref{PDO-changevar} and the expansion \eqref{sym-expan}, under the change of variables \eqref{ycoordinates}, the transformed operator $q(\rx,D_{\rx})=\i \sqrt{\underline{\mathrm{w}}(\rx)}\sqrt{ |D_{\rx}|\tanh(|D_{\rx}|)}$ in the new variable is still a PDO and has the form
\begin{align*}
\i\sqrt{ \f{c\,\underline{\mathrm{w}}}{\underline{\mathrm{d}}}(X(y))} \,|D_y|^{\f12}+\Psi^{-\f12}.
\end{align*}
Consequently, we find that the new operator in $y$ variable reads
\begin{align*}
\rL_4=c\bpm \p_y +\i \beta_{\f12}(y) \,|D_y|^{\f12}+\beta_0 & 0\\ 0 & \p_y -\i \beta_{\f12}(y) \,|D_y|^{\f12}+\beta_0\epm +\rR_{4,-\f12},
\end{align*}
where 
\begin{align*}
\beta_{\f12}(y):= \sqrt{\f{\underline{\mathrm{w}}}{c\,\underline{\mathrm{d}}}(X(y))}>0, \qquad \beta_0(y):=c^{-1} m_0 (X(y))\,.
\end{align*}
At this stage, it is useful to note that $\beta_0(y)$ is periodic and has zero mean over one period $\ell_c.$ Indeed, by the change of variable and the fact $X(0)=0,X(\ell_c)=\ell_c$ we have
\begin{align*}
\int_0^{\ell_c} \beta_0(y)\,\d y=\int_0^{\ell_c} c^{-1}m_0(X(y))\,\d y=\int_0^{\ell_c} \frac{m_0}{\underline{\mathrm{d}}}(\rx) \, \d \rx
\end{align*}
and the last integral vanishes since $m_0/\underline{\mathrm{d}}=\f14\p_{\rx}\log(\underline{\mathrm{d}}^3\underline{\mathrm{w}})$ and $\underline{\mathrm{d}},\underline{\mathrm{w}}$ are positive $\ell_c$-periodic functions. As a result, the function $y\mapsto e^{\int_0^y \beta_0(y')\d y'}$ is bounded above and below by positive constants and the multiplication operator $M_{\beta_0}: M_{\beta_0} f=e^{\int_0^y \beta_0(y')\,\d y'}f$ is a bounded isomorphism on $L^2(\mR)^2.$ This motivates us to introduce
\begin{align*}
\rL_5= M_{\beta_0}\rL_4 M_{\beta_0}^{-1} = c\bpm \p_y +\i \beta_{\f12}(y) \,|D_y|^{\f12}& 0\\ 0 & \p_y -\i \beta_{\f12}(y) \,|D_y|^{\f12}\epm +\rR_{5,-\f12},
\end{align*}
where ${\rR}_{5,-\f12}$ is a matrix-valued PDO of order $-1/2.$
It remains to study the resolvent problem for $\rL_5$ in $L^2(\mR)^2.$ To facilitate the subsequent analysis, we make a further transformation to change the term $\i \beta_{\f12}(y) \,|D_y|^{\f12}$ into a constant-coefficient operator $\i c_{\f12} \,|D_y|^{\f12} $ where $$c_{\f12}=\langle \beta_{\f12}\rangle=\f{1}{\ell_c}\int_0^{\ell_c} \beta_{\f12} (y)\,\d y.$$ This can be done by conjugation of flow generated by some suitable operators. Define $$A^{\pm}(y,D_y)=\pm \i\, a(y)|D_y|^{\f12}, \qquad \text{with}\,\, a(y)=\int_0^y \big(\beta_{\f12}-\langle \beta_{\f12}\rangle\big)\, \d y$$ and denote $e^{t A^{\pm} }$ the flow generated by $A^{\pm}(y,D_y).$ By direct energy estimates, we see that for $t$ in any bounded interval, $e^{t A^{\pm}}$ is bounded in any Sobolev space $H^{r}, r\geq 0.$ Using the fact
\begin{align*}
e^{A} B e^{-A}=B+[A,B]+\int_0^1 (1-t) e^{t A} [A,[A,B]]e^{-t A} \d t
\end{align*}
we compute that
\begin{align*}
e^{A^{\pm}} \big(\p_y \pm\i \beta_{\f12}(y) \,|D_y|^{\f12}\big) e^{-A^{\pm}}=\p_y\pm \i c_{\f12}|D_y|^{\f12}+\tilde{K}_{\pm,0}+\Psi^{-\f12}
\end{align*}
where
\begin{align*}
\tilde{K}_{\pm,0}=-[a|D_y|^{\f12}, \beta_{\f12}|D_y|^{\f12}]+\f12 [a|D_y|^{\f12}, a' |D_y|^{\f12} ]=K_0+\Psi^{-\f12}
\end{align*}
where $K_{0}\in \Psi^0$ and $K_{0}^{*}=-K_{0}.$

Let $Q=\diag (e^{ A^{+}}, e^{ A^{-}})$ and define
\begin{align*}
\rL_6= Q \rL_5 Q^{-1}=c\bpm \p_y +\i c_{\f12}\,|D_y|^{\f12}+K_{+,0}& 0\\ 0 & \p_y -\i c_{\f12} \,|D_y|^{\f12}+K_{-,0}\epm +\rR_{6,-\f12}\,.
\end{align*}
\textit{Step 4. Resolvent estimate of $\rL_6$ in $L^2(\mR)^2.$} Consider the problem
\begin{align}\label{resolpb-3}
(\lambda I-\rL_6)V=F, \qquad F\in L^2(\mR)^2.
\end{align}
where $\lambda=\mu_1+\i \tau, |\tau|\geq 1.$ Without loss of generality we assume $\tau>0.$ Let $\chi_{\tau}(\cdot)$ be a characteristic function on $[-\f{\tau}{10 \,c}, \f{\tau}{10 \,c}].$
We write $V= 
V_{l}+V_h$ where $V_l=\chi_{\tau}(D)V.$ We will prove, there exists $M_1>0$ such that for any $\tau>M_1,$ there exists $C_1(M_1)>0, C_2=C_2(\mu_1, M_1)>0$ that is independent of $\tau,$ such that
\begin{align}
& \|V_{l}\|_{L^2}\leq C_1 \tau^{-1}\big(\|V_h\|_{L^2}+\|F\|_{L^2} \big), \label{es-V1}\\
& \|V_h\|_{L^2}\leq C_2\big(\|V_l\|_{L^2}+\|F\|_{L^2} \big). \label{es-V2}
\end{align}
We thus can find $M<+\infty$ and a constant $C=C(\mu_1,M)$ such that as long as $\tau\geq M$
\begin{align*}
\|V\|_{L^2}\lesssim \|F\|_{L^2}.
\end{align*}
To prove \eqref{es-V1}, we take the $L^2(\mR)^2$ inner product of \eqref{resolpb-3} with $V_{l},$ and then extract the imaginary part of the resulting identity. This gives that
\begin{align}\label{es-V1-pre}
\tau \|V_l\|_{L^2}&\leq \big(\f{\tau}{10}+c_{\f12}\tau^{\f12}+C\big)\|V_l\|_{L^2}+C\|V_h\|_{L^2} +\|\mathrm{R}_{6,-\f12}V\|_{L^2}+\| F\|_{L^2}.
\end{align}
We bound $\|\mathrm{R}_{6,-\f12}V\|_{L^2}\lesssim \|V\|_{L^2}$ which, combined with \eqref{es-V1-pre}, leads to \eqref{es-V1} upon choosing $\tau$ large enough. On the other hand, to show \eqref{es-V2}, we take the $L^2(\mR)^2$ inner product of \eqref{resolpb-3} with $V_h,$ and then extract the real part of the resulting identity:
\begin{align*}
\mu_1 \|V_h\|_{L^2}\lesssim
\|(1-\chi_{\tau})(D)\mathrm{R}_{6,-\f12} V\|_{L^2} 
+\|(V_l, F)\|_{L^2}\lesssim \tau^{-\f12}\|V_h\|_{L^2} 
+\|(V_l, F)\|_{L^2}.
\end{align*}
Thus \eqref{es-V2} follows by taking $\tau$ large enough. The proof of \eqref{Resol-es} is now complete.

Let us finally prove \eqref{property-infty}. We notice that the
arguments leading to \eqref{es-V1} and \eqref{es-V2} only require
a positive lower bound on $\Re\lambda$. Thus, for any
$\varepsilon>0$, there exist $M_\varepsilon,C_\varepsilon>0$
such that
\beqs
\|V\|_{L^2}\leq C_\varepsilon
\|(\lambda I-\rL_6)V\|_{L^2},\qquad
\Re\lambda\geq\varepsilon,\quad |\Im\lambda|\geq M_\varepsilon.
\eeqs
Since $\rL_6$ is a bounded perturbation of a skew-adjoint
operator, $\lambda I-\rL_6$ is invertible for sufficiently
large $\Re\lambda$. The above uniform estimate, combined
with a continuation argument in $\Re\lambda$ for fixed
$\Im\lambda$ by using the identity 
$$\lambda I-\rL_6
=\big(I+(\lambda-\lambda_0)(\lambda_0 I-\rL_6)^{-1}\big)
(\lambda_0 I-\rL_6),$$
ensures that
\beqs
\{\lambda:\Re\lambda\geq\vep,|\Im\lambda|\geq M_\vep\}\subset\rho(\rL_6).
\eeqs
Since $L$ and $\rL_6$ are conjugate and $\varepsilon>0$
is arbitrary, this proves \eqref{property-infty}.
\end{proof}

To continue, for any $r\geq 0,$ we introduce the space
\begin{align}\label{def-norm}
X^r:=H^r(\mR)\times \sqrt{G[0]}^{-1}H^r(\mR),
\end{align}
equipped with the norm
\begin{align*}
\|U\|_{X^r} := \bigg(\|U_1\|_{H^r(\mR)}^2 + \|\sqrt{G[0]}U_2\|_{H^r(\mR)}^2\bigg)^{\f12}, \qquad U=(U_1,U_2)^t.
\end{align*}
Thanks to the uniform resolvent estimate established above, we are now able to prove the following semigroup estimate.

\begin{prop}\label{cor-semigroup-L}
Let $r\geq 0.$ The operator $L,$ with domain $D(L;X^r)=X^{r+1},$ generates a $C^0-$group $(e^{tL})_{t\in\mR}$ on $X^r.$ Moreover, for every $\mu_1>\mu_0,$ there exists a constant $C_{r,\mu_1}>0$ such that
\begin{align}\label{semigroup-L-X0}
\|e^{tL}U\|_{X^r} \leq C_{r,\mu_1}e^{\mu_1t}\|U\|_{X^r}, \qquad t\geq0,\quad U\in X^r.
\end{align}
\end{prop}
\begin{proof}
We first prove for $r=0.$ Recall from the proof of Lemma \ref{lem-reso-L} that there exists a bounded isomorphism $\cT:X^0\longrightarrow L^2(\mR)^2,$ such that
\begin{align}\label{conjugation-L-L6-cor}
L=\cT^{-1}\rL_6\cT,
\end{align}
where
\begin{align}\label{decomposition-L6}
\rL_6=\cA_0 +c\bpm K_{+,0}&0\\
0&K_{-,0} \epm +\rR_{6,-\f12}.
\end{align}
Here
\begin{align*}
\cA_0:=c\bpm \p_y+\i c_{\f12}|D_y|^{\f12}&0\\
0&\p_y-\i c_{\f12}|D_y|^{\f12} \epm, \qquad D(\cA_0)=H^1(\mR)^2,
\end{align*}
and
\begin{align*}
K_{\pm,0}\in\Psi^0, \qquad \rR_{6,-\f12}\in\Psi^{-\f12}.
\end{align*}
Since $\p_y$ is skew-adjoint, $|D_y|^{\f12}$ is self-adjoint, and these two Fourier multipliers commute, the operator $\cA_0$ is skew-adjoint on $L^2(\mR)^2.$ It therefore generates a unitary $C^0$-group on $L^2(\mR)^2.$ On the other hand, the operator
\begin{align*}
\cB:= c\bpm K_{+,0}&0\\
0&K_{-,0} \epm +\rR_{6,-\f12}
\end{align*}
is bounded on $L^2(\mR)^2.$ Thus, by the bounded perturbation theorem, $\rL_6=\cA_0+\cB,$ with domain $H^1(\mR)^2,$ generates a $C^0$-group on $L^2(\mR)^2.$ Since $\rL_6$ and $L$ are conjugate by the bounded isomorphism $\cT,$ it follows that $L,$ with domain $X^1,$ generates a $C^0$-group on $X^0.$ 
Let now $\mu_1>\mu_0.$ Combining the uniform high-frequency resolvent estimate in the proof of
Lemma \ref{lem-reso-L} and the
continuity of the resolvent, we obtain
\begin{align*}
\sup_{\Re\lambda\geq\mu_1}
\big\|(\lambda-L)^{-1}\big\|_{\mathcal B(X^0)}
<+\infty.
\end{align*}
Since $X^0$ is a Hilbert space with the inner product
\begin{align*}
\langle U,V\rangle_{X^0} := \langle U_1,V_1\rangle_{L^2(\mR)} + \big\langle \sqrt{G[0]}U_2, \sqrt{G[0]}V_2\big\rangle_{L^2(\mR)},
\end{align*}
we then apply the Gearhart--Prüss theorem to obtain
\begin{align*}
\|e^{tL}\|_{\mathcal B(X^0)} \leq C_{0,\mu_1}e^{\mu_1t}, \qquad t\geq0,
\end{align*}
which proves \eqref{semigroup-L-X0} for $r=0.$

We next consider the case $r\geq1.$ We first establish the graph-norm properties of $L.$
We claim that, for every $\tau\geq0,$
\begin{align}\label{domain-graph-L}
D(L;X^\tau)=X^{\tau+1}, \qquad \|U\|_{X^{\tau+1}} \sim_\tau \|U\|_{X^\tau}+\|LU\|_{X^\tau}.
\end{align}
It suffices, in view of \eqref{conjugation-L-L6-cor}, to prove the corresponding statement for $\rL_6$ in space $H^{\tau}(\mR)^2.$ Assume that $V\in H^s(\mR)^2$ and $\rL_6V\in H^s(\mR)^2$ in the distributional sense. Since
\begin{align*}
\rL_6=c\p_yI_2+\cB_{\f12}, \qquad \cB_{\f12}\in\Psi^{\f12},
\end{align*}
a direct bootstrap shows that if $V\in H^r(\mR)^2,\, \rL_6V\in H^r(\mR)^2$ then $V\in H^{r+1}(\mR)^2.$ Therefore,
\begin{align*}
D\big(\rL_6;H^r(\mR)^2\big)=H^{r+1}(\mR)^2.
\end{align*}
Moreover, since $\cB_{\f12}\in\Psi^{\f12},$ for every $\tau\in\mR$,
\begin{align*}
\|\cB_{\f12}V\|_{H^\tau(\mR)^2} \lesssim_\tau \|V\|_{H^{\tau+\f12}(\mR)^2}.
\end{align*}
Therefore, for $V\in H^{\tau+1}(\mR)^2,$
\begin{align*}
\|V\|_{H^{\tau+1}(\mR)^2} &\lesssim \|V\|_{H^\tau(\mR)^2} +\|\p_yV\|_{H^\tau(\mR)^2} \lesssim_\tau \|V\|_{H^\tau(\mR)^2} +\|\rL_6V\|_{H^\tau(\mR)^2} +\|V\|_{H^{\tau+\f12}(\mR)^2}.
\end{align*}
It follows from interpolation and Young's inequality that
\begin{align*} 
\|V\|_{H^{\tau+1}(\mR)^2} \lesssim_\tau \|V\|_{H^\tau(\mR)^2} +\|\rL_6V\|_{H^\tau(\mR)^2}.
\end{align*}
The converse estimate $\|\rL_6V\|_{H^\tau(\mR)^2}\lesssim_\tau \|V\|_{H^{\tau+1}(\mR)^2}$ follows directly from \eqref{decomposition-L6}.

We next show that, for every integer $k\geq1,$
\begin{align}\label{domain--graph-Lk}
D(L^k;X^0)=X^k, \qquad \|U\|_{X^k} \sim_k \sum_{j=0}^k\|L^jU\|_{X^0}.
\end{align}
We argue by induction. The case $k=1$ follows from \eqref{domain-graph-L} with $\tau=0.$ Suppose that the assertion holds for some $k\geq1.$ By the definition of the domain of a power,
\begin{align*}
U\in D(L^{k+1};X^0) \quad\Longleftrightarrow\quad U\in D(L;X^0) \quad\text{and}\quad LU\in D(L^k;X^0).
\end{align*}
If $U\in D(L^{k+1};X^0),$ then $U\in D(L^k;X^0)=X^k$ and $LU\in X^k.$ Hence by \eqref{domain-graph-L} with $\tau=k,$ we have $U\in X^{k+1}.$ Conversely, if $U\in X^{k+1},$ then $U\in D(L;X^0)$ and $LU\in X^k=D(L^k;X^0),$ so that $U\in D(L^{k+1};X^0).$ This proves the first assertion in \eqref{domain--graph-Lk}. The second assertion in \eqref{domain--graph-Lk} follows from the same induction. Indeed, using \eqref{domain-graph-L} at the level $\tau=k,$ we obtain
\begin{align*}
\|U\|_{X^{k+1}} &\lesssim_k \|U\|_{X^k}+\|LU\|_{X^k}\\
&\lesssim_k \sum_{j=0}^k\|L^jU\|_{X^0} +\sum_{j=0}^k\|L^{j+1}U\|_{X^0}\lesssim_k \sum_{j=0}^{k+1}\|L^jU\|_{X^0}.
\end{align*}
The reverse inequality follows from the boundedness $L^j:X^{k+1}\rightarrow X^{k+1-j}, (0\leq j\leq k+1).$ Let $S(t):=e^{tL}.$ Since $S(t)$ commutes with $L^j,$ by the semigroup estimate in $X^0$,
\begin{align*}
\|S(t)U\|_{X^k} &\lesssim_k \sum_{j=0}^k\|L^jS(t)U\|_{X^0}= \sum_{j=0}^k\|S(t)L^jU\|_{X^0}\\
&\lesssim_{k,\mu_1} e^{\mu_1t}\sum_{j=0}^k\|L^jU\|_{X^0} \lesssim_{k,\mu_1} e^{\mu_1t}\|U\|_{X^k}, \qquad t\geq0.
\end{align*}
Moreover, for $U\in X^k=D(L^k;X^0),$
\begin{align*}
\|S(t)U-U\|_{X^k} \lesssim_k \sum_{j=0}^k \|S(t)L^jU-L^jU\|_{X^0} \rightarrow0
\end{align*}
as $t\rightarrow0.$ Thus, the restriction of $S(t)$ to $X^k$ is a $C^0$-group on $X^k.$
The estimates for arbitrary real $r\ge0$ follow by interpolation between the integer-order estimates.
The strong continuity in $X^r$ follows by density from the strong continuity in $X^{[r]+1}$ and the local boundedness of $e^{tL}$ on $X^r.$ This completes the proof.
\end{proof}

\begin{cor}\label{cor-semi-cL}
Let $\cL=P^{-1}LP$ with $P=\bpm 1 & 0 \\ -\underline{B} & 1\epm. $ Then, for any $m\geq0$ and every $\mu_1>\mu_0,$ there exists a constant $C_{m,\mu_1}>0$ such that 
\begin{align}\label{semi-cL}
\|e^{t\cL} U\|_{X^m}\leq C_{m,\mu_1} e^{\mu_1 t} \|U\|_{X^{m+1}} .
\end{align}
As a result, if $\mathcal{U}$ solves the equation
\begin{align*}
(\pt-\mathcal{L})\mathcal{U}=F, \,\, (t\in [0,T]); \qquad \mathcal{U}(0)=0
\end{align*}
with
\beqs
\| F(t,\cdot)\|_{X^{m+1}}\leq M_{m}\f{e^{\mu t}}{(1+t)^{\alpha}} , \quad \forall \,t\in[0,T],\quad \mu>\mu_0, \, \alpha\geq 0,
\eeqs
then for any $t\in [0, T],$
\begin{align}\label{semi-forced}
\|\mathcal{U}(t)\|_{X^m}\leq C_{m,\mu} M_{m} \f{e^{\mu t}}{(1+t)^{\alpha}}.
\end{align}
\end{cor}

\begin{proof}
The estimate \eqref{semi-cL} follows from the fact that $P$ and $P^{-1}$ are bounded operators from $X^{r+\f12}$ to $X^r.$

Now we prove \eqref{semi-forced}. Choose $\mu_1\in(\mu_0,\mu).$ By the Duhamel formula and the semigroup estimate of Proposition \ref{cor-semigroup-L}, we have
\begin{align*}
\|\cU(t)\|_{X^m} &\leq C_{m,\mu_1} \int_0^t e^{\mu_1(t-\tau)} \|F(\tau)\|_{X^{m+1}}\,\d\tau\\
&\leq C_{m,\mu_1}M_m e^{\mu t} \int_0^t \f{e^{-(\mu-\mu_1)(t-\tau)}}{(1+\tau)^\alpha}\,\d\tau.
\end{align*}
Since $\mu-\mu_1>0,$
\begin{align*}
\int_0^t \f{e^{-(\mu-\mu_1)(t-\tau)}}{(1+\tau)^\alpha}\,\d\tau \lesssim_{\mu-\mu_1,\alpha} \f{1}{(1+t)^\alpha}.
\end{align*}
Therefore,
\begin{align*}
\|\cU(t)\|_{X^m} \leq C_{m,\mu}M_m\f{e^{\mu t}}{(1+t)^\alpha}, \qquad 0\leq t\leq T.
\end{align*}
\end{proof}

\section{Approximate solutions}
In this section, we construct an approximate solution of the water-wave system near the periodic wave $\underline U=(\underline{\zeta},\underline{\vp})^t$, which departs from $\underline U$ by a fixed distance after a suitable time. The construction starts from the generalized eigenfunction associated with the most unstable part of the spectrum of the linearized operator.

We begin with the linearized operator $L$ defined in \eqref{def-L}.  For $\xi\in(-\kappa/2,\kappa/2]$, let $$L_{\xi}:=e^{-\i\,\xi x}Le^{\i\,\xi x}, \qquad G_\xi[0]:=e^{-\i\xi x}\,G[0]\,e^{\i\xi x} $$ 
and define $$X_{\per,\xi}^0=L^2_{\per}(\mathbb{T}_{\kappa})\times \sqrt{G_{\xi}[0]}^{-1} L_{\per}^{2}(\mathbb{T}_{\kappa}),$$
where, at $\xi=0$, the potential component is defined modulo
constants.
For the subsequent spectral analysis, it is convenient to regard
$L_\xi$ as a closed operator on the fixed Hilbert space
$\cH_{\per}:=L^2_{\per}(\mathbb T_\kappa)^2$ with domain
$\cD_{\per}:=H^1_{\per}(\mathbb T_\kappa)^2$. By standard elliptic theory, $G_\xi[\underline{\zeta}]$
depends analytically on $\xi$ as an operator from
$H^{r+1}_{\per}$ to $H^r_{\per}$.
Since $\underline{d}>0$, the operator $L_\xi$ is elliptic
of order one. Thus $\xi\mapsto L_\xi$ is an analytic
family of closed operators on $\cH_{\per}$ with common
domain $\cD_{\per}$,
thus $L_\xi$ has compact resolvent. 

\begin{lem}\label{lem-spectralid}
The following spectral identities hold:
\begin{align}
\sigma\big(L|_{X^0}\big)
&=\bigcup_{\xi\in(-\kappa/2,\kappa/2]}
\sigma\big(L_\xi|_{X_{\per,\xi}^0}\big),
\label{spectralid}\\
\sigma\big(L|_{X^0}\big)
&=\bigcup_{\xi\in(-\kappa/2,\kappa/2]}
\sigma\big(L_\xi|_{\cH_{\per}}\big).
\label{spectralid-fixed}
\end{align}
\end{lem}
The proof of Lemma~\ref{lem-spectralid} is postponed to
Appendix~\ref{app-spectral}.

By the spectral instability assumption and \eqref{property-infty}, the spectral bound is positive and is attained.
We therefore choose $\lambda_0$ such that 
\begin{align*}
\Re \lambda_0= \max\{\Re \lambda\,|\lambda \in\sigma(L)\}:=\mu_0.
\end{align*}
By \eqref{spectralid-fixed}, there is some $\xi_0\in (-\kappa/2, \kappa/2],$ 
and a vector function $q(\xi_0, x)\in \cH_{\rm per}$ such that
\begin{align*}
L_{\xi_0} q(\xi_0, x) = \lambda_0 \, q(\xi_0, x).
\end{align*}
If $\lambda_0$ is a simple eigenvalue of $L_{\xi_0},$ we can apply the analytic perturbation theory \cite{Kato} of linear operators to find a smooth curve of unstable eigenvalues $\lambda(\xi)$ of $L_{\xi}$ when $\xi$ varies in the neighborhood of $\xi_0,$ denoted by $(\xi_0-\iota,\xi_0+\iota)$ such that $$\lambda(\xi_0)=\lambda_0, \qquad \inf_{|\xi-\xi_0|\leq \iota}\Re \lambda(\xi)\geq {\Re \lambda_0}/{2}\,.$$ Since $\Re \lambda(\xi)$ attains its maximum at $\xi_0,$ if $\Re \lambda(\xi)$ is not locally constant near $\xi_0,$ there exists an even integer $l\geq2$ such that
\begin{align*}
(\Re \lambda)'(\xi_0)=\cdots= (\Re\lambda)^{(l-1)}(\xi_0)=0, \quad (\Re\lambda)^{(l)}(\xi_0)< 0\,.
\end{align*}
In the more general case where $\lambda_0$ is a multiple eigenvalue of $L_{\xi_0},$ one can study the eigenvalues of $L_\xi$ for $\xi$ close to $\xi_0$ by constructing finite-dimensional representation matrices $M_\xi$ whose eigenvalues coincide with the spectrum of $L_\xi$ in a neighborhood of $\lambda_0.$ Since $\lambda_0$ is isolated in $\sigma(L_{\xi_0}),$ we can find a small contour $\Gamma$ enclosing $\lambda_0$ and containing no other point of $\sigma(L_{\xi_0}).$ The Riesz projection
\begin{align*}
\Pi_\xi := \f{1}{2\pi\i} \int_\Gamma (zI-L_\xi)^{-1}\,\d z
\end{align*}
is then well-defined and analytic for $\xi$ close to $\xi_0,$ and has constant finite rank. The finite-dimensional representation matrix $M_\xi$ can then be constructed from the range of $\Pi_\xi,$ and its eigenvalues admit Puiseux expansions near $\xi_0.$ Moreover, by analytic perturbation theory, the corresponding
eigenvectors of $M_\xi$ can be chosen to admit Puiseux expansions with nonzero limits at $\xi_0$.

Since $\Re\lambda_0$ is the maximal spectral growth rate, all the branches in the corresponding Puiseux cycle have real parts bounded above by $\Re\lambda_0.$ The argument of \cite[Lemma 5.1]{Lin-nonlinear} then shows that the first nonvanishing term in the real part must be an even integer power of $\xi-\xi_0.$ Hence one can choose a one-sided interval with endpoint $\xi_0,$ say $I_{\xi_0}=(\xi_0-\iota,\xi_0),$ and an eigenvalue branch $\lambda(\xi)\in\sigma(M_\xi)$ such that
\begin{align*}
\Re\lambda(\xi)-\Re\lambda(\xi_0) = -a_0(\xi-\xi_0)^l +o(|\xi-\xi_0|^l), \qquad \xi\in I_{\xi_0},
\end{align*}
for some $a_0>0$ and some even integer $l\geq2.$ If $\Re\lambda(\xi)$ is locally constant, the same construction applies with the polynomial factor omitted. Let $q(\xi,\cdot)\in \mathcal {H}_{\rm per}=L^2_{\per}(\mathbb{T}_{\kappa})^2$ be a corresponding continuous eigenfunction branch associated with the chosen eigenvalue branch on $I_{\xi_0}$
with $q(\xi_0,\cdot)\neq0$.
By elliptic regularity, $q(\xi,\cdot)$ is smooth and periodic in $x$ for every $\xi\in I_{\xi_0}$.

We now return to the original variables. By \eqref{def-L}, it holds that $\tilde{q}(\xi,\cdot):=P^{-1}q(\xi,\cdot)\in X_{\per}^k\, (\forall\, k\geq 0)$ is an eigenfunction of the fibered operator $\cL_{\xi}=e^{-\i\,\xi x}\cL e^{\i\,\xi x}$ associated with $\lambda(\xi).$ We normalize  $\tilde{q}(\xi,\cdot)$ so that
\beqs
\|\tilde {q}(\xi,\cdot)\|_{X_{\per,\xi}^0}=1,
\qquad \xi\in\overline{I_{\xi_0}}
\eeqs
and still denote it by $\tilde{q}(\xi,\cdot).$
Since $\overline{\cL_{\xi}}=\cL_{-\xi}$, it holds that $\lambda(-\xi)=\overline{\lambda(\xi)},\, \tilde{q}(-\xi,\cdot)=\overline{\tilde{q}(\xi,\cdot)}$. This motivates us to define the wave packet
\begin{align}\label{def-U1}
q_1(x)= \int_{-I_{\xi_0}\cup I_{\xi_0}} \,e^{\i\xi \cdot x}\tilde{q}(\xi,x)\, \d \xi, \qquad U_1(t, x)= \int_{-I_{\xi_0}\cup I_{\xi_0}} \,e^{\lambda(\xi)t} e^{\i\xi \cdot x}\tilde{q}(\xi,x)\, \d \xi.
\end{align}
Then it holds that
\beq\label{linear-U1}
(\pt-\cL)U_1=0,\qquad U_1|_{t=0}=q_1(x).
\eeq

The following lemma shows that $\|U_1(t)\|_{X^k}$ grows like ${e^{\Re \lambda_0 t}}/{(1+t)^{\f{1}{2l}}}:$
\begin{lem}
Let $\mu_0=\Re \lambda_0.$ For every $k\geq 0,$ there exists a constant $C=C(k)>1$ such that for any $t\geq 0,$ it holds that \footnote{\,If $\Re \lambda(\xi)$ is locally constant, the same construction applies with the polynomial factor omitted.}
\begin{align}\label{esofU1}
\f{1}{C}\f{e^{\mu_0 t}}{(1+t)^{1/2l}} \leq \|U_1(t,\cdot)\|_{X^k(\mR)} \leq C\f{e^{\mu_0 t}}{(1+t)^{1/2l}}.
\end{align}
\end{lem}
The proof follows from the identity
\begin{align*}
\|f\|_{X^k}^2= \kappa \int_{-\kappa/2}^{\kappa/2} \|(\cB f)(\xi,\cdot)\|_{X_{\per,\xi}^k}^2 \d \xi
\end{align*}
and the direct computation. We refer to Lemma 5.3 of \cite{Lin-nonlinear} for the detailed proof.

We now turn to the high-order approximations. Let us write the water wave system in the moving frame \eqref{sur-mov-uni} in the following abstract way:
\begin{align}\label{EP-abstract}
\pt U= \cF(U), \quad U=(\zeta, \vp)^t
\end{align}
where
\begin{align*}
\cF(U)=\bpm \p_x \zeta+ G[\zeta]\vp\\[3pt] \p_x \vp-\f12 (\p_x \vp)^2+\f12 \f{\big(G[\zeta]\vp+\p_x \vp\p_x \zeta\big)^2}{1+(\p_x \zeta)^2}-\gamma\zeta \epm
\end{align*}
The main result is the following:
\begin{prop}[Existence of the approximate solution]\label{prop-approx}
Let $\underline{U}=(\underline{\zeta},\underline{\vp})^t$ be the background wave. For any integers $N\geq 1, m\geq 3, $ any $\delta>0$ small, there exists an expansion
\begin{align*}
U^{a}=\underline{U}+\sum_{j=1}^N \delta^j U_j,
\end{align*}
where $U_j\in C(\mR_{+}; X^{m+2+3(N-j)})$ satisfies
\beq\label{es-Uj}
\|U_{j}(t)\|_{X^{m+2+3(N-j)}}\lesssim \f{e^{\mu_0 j t}}{(1+t)^{{j}/{2l}}}, \qquad \forall \, t>0.
\eeq
Moreover, $U^{a}$ solves the approximate equation
\begin{align}\label{eq-approx}
\pt U^{a}= \cF(U^{a})+R^{a}, \quad U^{a}|_{t=0}=\underline{U}+\delta q_1(x)
\end{align}
where $q_1(x)$ is defined in \eqref{def-U1} and the remainder $R^{a}$ satisfies
\begin{align}\label{es-Ra}
\|R^a(t)\|_{X^{m}}\lesssim \bigg( \f{\delta e^{\mu_0 t}}{(1+t)^{1/2l}}\bigg)^{N+1}, \qquad \forall \, t\in [0, T_{\delta,\theta}]
\end{align}
where $T_{\delta,\theta}$ is defined by
\beq\label{Tdelta}
\Theta_\delta(t):=\delta \f{e^{\mu_0t}}{(1+t)^{1/(2l)}}, \qquad \Theta_\delta(T_{\delta,\theta})=\theta<1.
\eeq
\end{prop}

\begin{proof}
It follows from the expansions of the equation \eqref{EP-abstract} in terms of $\delta.$ Recall that $U_1$ is defined in \eqref{def-U1} and satisfies the linearized equation \eqref{linear-U1} around the periodic wave.

We then construct $U_j (j\geq 2)$ iteratively by solving the following equation:
\begin{align}\label{eq-jth}
(\pt-\cL)U_j=\sum_{k=2}^j\sum_{\substack{i_1+\cdots+i_k=j\\1\leq i_1,\cdots, i_k \leq j-1 }} \f{1}{k!} D^{k}\cF[\underline{U}]\big(U_{i_1},\cdots,U_{i_k}\big):=\cF_{j}(U_1,\cdots U_{j-1}), \qquad U_j|_{t=0}=0.
\end{align}
For instance $U_2$ solves
\begin{align}\label{eq-U2}
(\pt-\cL)U_2= \f12 D^2\cF[\underline{U}](U_1,U_1):=\cF_2(U_1)
\end{align}
By estimates in Proposition \ref{prop-varder-DN} for the variational derivative of the Dirichlet-Neumann operator and the product estimate
\begin{align}\label{productes}
\|(f g)(t)\|_{H^{r}}\lesssim \|f(t)\|_{H^{r}}\|g(t)\|_{H^{r}}, \qquad \forall \, t\geq 0, \, r> 1/2,
\end{align}
as well as estimate \eqref{esofU1} for $U_1,$ it holds that
\begin{align*}
\|\cF_2(U_1)(t)\|_{X^{m+3(N-1)}}
\lesssim \|U_1(t)\|_{X^{m+2+3(N-1)}}^2
\lesssim \f{e^{2\mu_0 t}}{(1+t)^{\f1l}},
\qquad \forall\, t\geq0.
\end{align*}
We then apply Corollary \ref{cor-semi-cL} to find a solution of \eqref{eq-U2} that satisfies
\begin{align*}
\|U_2(t)\|_{X^{m+2+3(N-2)}}
\lesssim \f{e^{2\mu_0 t}}{(1+t)^{\f1l}},
\qquad \forall\, t\geq0.
\end{align*}
Assume $U_1,\cdots,U_{j-1}$ have been constructed with
$j\geq3$ and there holds 
\begin{align}\label{preasup_Uj}
\|U_{k}(t)\|_{X^{m+2+3(N-k)}}\lesssim \f{e^{\mu_0 k t}}{(1+t)^{\f{k}{2l}}}, \qquad \forall\, 1\leq k\leq j-1.
\end{align}
We apply again Corollary \ref{cor-semi-cL} to \eqref{eq-jth} to find a solution $U_j.$ Note that by \eqref{varder-DN-1}, \eqref{productes} and \eqref{preasup_Uj} one can verify that, since $i_p\leq j-1$
\begin{align*}
\|\cF_j\|_{X^{m+3(N+1-j)}}
&\lesssim \sum_{k=2}^j
\sum_{\substack{i_1+\cdots+i_k=j\\
1\leq i_1,\cdots,i_k\leq j-1}}
\prod_{p=1}^k
\|U_{i_p}\|_{X^{m+2+3(N+1-j)}}\\
&\lesssim \sum_{k=2}^j
\sum_{\substack{i_1+\cdots+i_k=j\\
1\leq i_1,\cdots,i_k\leq j-1}}
\prod_{p=1}^k
\|U_{i_p}\|_{X^{m+2+3(N-i_p)}}
\lesssim \f{e^{j\mu_0 t}}{(1+t)^{\f{j}{2l}}}.
\end{align*}
We also note that
\beqs
\|\vp_j(t)\|_{L^2}\lesssim
\f{e^{j\mu_0t}}{(1+t)^{j/(2l)}}.
\eeqs
For $j=1$, this follows directly from \eqref{def-U1}
and the Bloch--Plancherel identity. For $j\geq2$, taking
the second component of \eqref{eq-jth} and using the same product estimates, we have
\beqs
\begin{aligned}
\|\pt\vp_j(t)\|_{L^2}
&\lesssim \|U_j(t)\|_{X^1}
+\|(\cF_j)_2(t)\|_{L^2}\lesssim \f{e^{j\mu_0t}}{(1+t)^{j/(2l)}}.
\end{aligned}
\eeqs
The desired estimate then follows by time integration,
since $\vp_j(0)=0$ for $j\geq2$.
Finally, set
\begin{align*}
H^a:=U^a-\underline{U}=\sum_{j=1}^N\delta^jU_j.
\end{align*}
Since the equations defining $U_1,\ldots,U_N$ cancel all the terms of order at most $N$ in $\delta,$ one has
\beqs
\begin{aligned}
R^a ={}&-\Pi_{>N}\left[ \sum_{q=2}^{N}\f1{q!} D^q\cF[\underline{U}](H^a,\ldots,H^a) \right] \notag\\
&-\f1{N!}\int_0^1(1-\tau)^N D^{N+1}\cF[\underline{U}+\tau H^a] (H^a,\ldots,H^a)\,\d\tau,
\end{aligned}
\eeqs
where $\Pi_{>N}$ denotes the sum of all monomials of degree strictly larger than $N$ in $\delta.$ The estimates for $U_j$ and the tame estimates for the derivatives of $\cF$ imply, as long as $\Theta_\delta(t)\leq \theta<1,$
\begin{align*}
\|R^a(t)\|_{X^m} \lesssim \Theta_\delta(t)^{N+1} = \left( \delta\f{e^{\mu_0t}}{(1+t)^{1/(2l)}} \right)^{N+1}.
\end{align*}
For instance, the polynomial part of  $R^a$ has the form
\begin{align*}
R^{a}_p=-\sum_{k=N+1}^{N^2}\delta^{k} \sum_{j=2}^N \sum_{\substack{i_1+\cdots+i_j=k\\1\leq i_1,\cdots, i_j \leq N }} \f{1}{j!} D^{j}\cF[\underline{U}]\big(U_{i_1},\cdots,U_{i_j}\big)
\end{align*}
and can be bounded by
\begin{align*}
\|R^{a}_p\|_{X^m}&\lesssim \sum_{k=N+1}^{N^2} \delta^k \sum_{j=2}^N \sum_{\substack{i_1+\cdots+i_j=k\\1\leq i_1,\cdots, i_j \leq N }} \|U_{i_1}\|_{X^{m+2}}\cdots \|U_{i_j}\|_{X^{m+2}} 
\lesssim \sum_{k=N+1}^{N^2} ( \Theta_\delta(t))^k\lesssim ( \Theta_\delta(t))^{N+1}
\end{align*}
for $0\leq t\leq T_{\delta,\theta}$ with $ \Theta_\delta(T_{\delta,\theta}) =\theta<1. $ The integral remainder can be estimated similarly, since the estimates of Proposition \ref{prop-varder-DN} extend uniformly to sufficiently small $H^{m+2}$
perturbations of the background periodic surface. This finishes the proof.
\end{proof}

In the proof of Proposition \ref{prop-approx}, we used the following estimates for the variational derivatives of the Dirichlet--Neumann operator.

\begin{prop}\label{prop-varder-DN}
Let $m\geq 2.$ It holds that for any integer $j\geq 1,$ 
\begin{align}\label{varder-DN-1}
\| D_{\zeta}^j G[\underline{\zeta}] (u)\cdot (h_1,\cdots h_j)\|_{H^m}\lesssim \|\sqrt{G[0]} u\|_{H^{m+\f12}} \prod_{k=1}^j \|h_k\|_{H^{m+1}}.
\end{align}
Moreover, for any smooth periodic function $u$, it holds that
\beqs
\|D_\zeta^j G[\underline{\zeta}]u\cdot
(h_1,\cdots,h_j)\|_{H^m}
\lesssim C_u\prod_{k=1}^j\|h_k\|_{H^{m+1}}.
\eeqs
\end{prop}
\begin{proof}
Let us introduce the change of coordinate
\begin{align*}
\mathfrak{C}: \cS=\mR\times[-1,0]&\rightarrow\Omega=\mR\times[-1,\underline{\zeta}] \\
(x,{z})&\mapsto(x, \rho(x,z)),
\end{align*}
where
\begin{align*}
\rho(x,z):=z+(1+z)e^{\epsilon z \langle D_x\rangle}\underline{\zeta}, \qquad (\epsilon>0).
\end{align*}
We compute
\begin{align*}
\p_z\rho&=1+ e^{\epsilon z \langle D_x\rangle}\big(\underline{\zeta}+\epsilon(1+z) \langle D_x\rangle\underline{\zeta}\big)\\
&= 1+\underline{\zeta} +\epsilon\bigg( \epsilon^{-1}(e^{\epsilon z \langle D_x\rangle}-1)\underline{\zeta}+(1+z)e^{\epsilon z \langle D_x\rangle}\langle D_x\rangle\underline{\zeta}\bigg).
\end{align*}
Since $\inf_{x\in\mR}(1+\underline{\zeta})>0,$ $\|\underline{\zeta}\|_{W^{1,\infty}}<+\infty$ and the operator $e^{\epsilon z \langle D_x\rangle}$ is bounded in $L^{\infty}(\mR)$ for any $z\in [-1,0],$ there exists $\epsilon_0>0$ such that for any $\epsilon\in (0, \epsilon_0),$ it holds that
\begin{align*}
\inf_{(x,z)\in\cS} \p_z \rho(x,z) \geq 2 c_0>0.
\end{align*}
By the chain rule, if $\phi^u$ solves the elliptic problem
\begin{align*}
\Delta \phi^u=0 \quad \text{in} \,\, \Omega, \quad \phi^u=u \quad \text{on} \, \{z=\underline{\zeta}\}, \quad \p_z \phi^u=0 \quad \text{on} \, \{z=-1\},
\end{align*}
then $\psi^u=\phi^u\circ \mathfrak{C}$ solves
\begin{align}\label{def-psiu}
\Div_{x,{z}} \big(g(x,{z})\nabla_{x,{z}} \,\psi^u\big)=0 \quad \text{in} \,\, \cS, \quad \psi^u=u \quad \text{on} \, \{z=0\}, \quad \p_z \psi^u=0 \quad \text{on} \, \{z=-1\},
\end{align}
where the matrix $g$ is defined as
\begin{align}\label{def-g}
g(x,z)= \bpm \p_z\rho & -\p_x\rho \\ -\p_x \rho & \f{1+(\p_x\rho)^2}{\p_z\rho} \epm , \qquad (x,z)\in \cS.
\end{align}
By the standard elliptic regularity theory, \footnote{ One lifts up the boundary term $u$ by harmonic extension $u^H(x,z)=\f{\cosh((z+1)|D_x|)}{\cosh (|D_x|)} u(x)$ and uses the fact $$\|\nabla u^H\|_{H^r(\cS)}\lesssim \|{|D|}{\langle D\rangle^{-1/2}}\,u\|_{H^r(\mR)}\lesssim\|\sqrt{G[0]}u\|_{H^r(\mR)}.$$} it holds that for any $r\geq 0$
\begin{align}\label{elliptic-rough}
\|\nabla \psi^u\|_{H^r(\cS)}\lesssim \Lambda\big(\f{1}{c_0}, \|g\|_{W^{r,\infty}}\big) \|\sqrt{G[0]}u\|_{H^{r}(\mR)}\lesssim \Lambda\big(\f{1}{c_0}, \|\underline{\zeta}\|_{W^{r+1,\infty}}\big) \|\sqrt{G[0]} u\|_{H^{r}(\mR)}
\end{align}
where hereafter we denote $\Lambda$ as a smooth non-decreasing function that may change from line to line.

The Dirichlet-Neumann operator can be expressed as
\begin{align*}
G[\underline{\zeta}] u= e_2\cdot g(x,{z})\nabla_{x,{z}} \psi^u|_{z=0}\,,
\end{align*}
which, together with \eqref{def-psiu} and Green's formula, yields that, for any $v\in H^m(\mR)$
\beq \label{id-GN}
\begin{aligned}
\big\langle \langle D_x\big\rangle^m G[\underline{\zeta}]u, v \rangle_{L^2(\mR)}&=\big\langle G[\underline{\zeta}]u, \langle D_x \rangle^m v \big\rangle_{L^2(\mR)}\\
&= \int_{\mathcal{S}} \big(g(x,z)\nabla_{x,z}\psi^u\big) \cdot \overline{\langle D_x \rangle^m \nabla_{x,z} v^H} \,\d x \d z,
\end{aligned}
\eeq
where $v^H(x,z)$ is such that $v^H(x,0)=v(x).$ For simplicity, we choose
\begin{align*}
v^H(x,z)=\f{\cosh((z+1)|D_x|)}{\cosh (|D_x|)} v(x).
\end{align*}
It is easy to see that $v^H$ satisfies
\begin{align}\label{es-vH}
\|v^H\|_{H^r(\cS)}\lesssim \|v\|_{H^{r-\f12}(\mR)}, \qquad \forall \, r\in \mR.
\end{align}
Now we are in a position to prove \eqref{varder-DN-1}. We will only detail the proof of the case $j=1,$ other cases $j\geq 2$ can be treated by induction arguments (we refer to \cite{A-David} for similar arguments). We will prove the desired estimate by duality. For any $v\in L^2(\mR),$ by the identity \eqref{id-GN}, it follows that
\beq\label{id-var-1}
\begin{aligned}
\big\langle \langle D_x\big\rangle^m D_{\zeta} G[\underline{\zeta}]u\cdot h_1, v \rangle_{L^2(\mR)}&= \int_{\mathcal{S}} \langle D_x \rangle^m\big((D_{\zeta}g \cdot h_1)\nabla_{x,z}\psi^u\big) \cdot \overline{ \nabla_{x,z} v^H} \,\d x \d z\\
&\qquad+\int_{\mathcal{S}} \langle D_x \rangle^m \big(g(x,z)\nabla_{x,z}(D_{\zeta}\psi^u\cdot h_1)\big) \cdot \overline{\nabla_{x,z} v^H} \,\d x \d z\\
&:=I_1+I_2.
\end{aligned}
\eeq
Note that in the above, we have used the notation
\begin{align*}
D_{\zeta} f \cdot h=\f{\d}{\d \delta} f[\zeta+\delta h]|_{\delta=0}\,.
\end{align*}
Under this definition, we see from \eqref{def-g} that
\begin{align*}
D_{\zeta} g \cdot h_1=\bpm \p_z\rho_1 & -\p_x\rho_1 \\ -\p_x \rho_1 & -\f{(1+(\p_x\rho)^2)}{(\p_z\rho)^2}\p_z\rho_1+\f{2\p_x\rho}{\p_z\rho}\p_x\rho_1 \epm ,\qquad \text{with}\, \,\rho_1:=(1+z)e^{\epsilon z \langle D_x\rangle} h_1,
\end{align*}
from which we derive that for any $r\geq 0,$
\begin{align}\label{es-var-g}
\| D_{\zeta} g \cdot h_1 \|_{H^r}\lesssim \Lambda(c_0, \|\rho\|_{W^{r+1,\infty}(\cS)})\|\rho_1\|_{H^{r+1}}\lesssim \Lambda\big(\f1{c_0},\|\rho\|_{W^{r+1,\infty}(\cS)}\big)\|h_1\|_{H^{r+\f12}(\mR)}.
\end{align}
By the fact $m\geq 2,$ the estimates \eqref{es-vH}, \eqref{elliptic-rough}, \eqref{es-var-g}, we can bound the first term in \eqref{id-var-1} as
\begin{align}
|I_1 |&\lesssim \|\langle D_x \rangle^m\big((D_{\zeta}g \cdot h_1)\nabla_{x,z}\psi^u\big)\|_{H^{\f12}(\cS)}\|v\|_{L^2(\mR)}\nonumber\\
&\lesssim \|D_{\zeta}g \cdot h_1\|_{H^{m+\f12}(\cS)}\|\nabla_{x,z}\psi^u\|_{H^{m+\f12}}\|v\|_{L^2(\mR)}\nonumber\\
& \lesssim \Lambda(\|\underline{\zeta}\|_{W^{m+\f32,\infty}(\mR)})\|\sqrt{G[0]}u\|_{H^{m+\f12}(\mR)}\|h_1\|_{H^{m+1}(\mR)}\|v\|_{L^2(\mR)}. \label{es-I1}
\end{align}
It remains to estimate the second term $I_2,$ which can be bounded firstly
\beq\label{es-I2-pre}
\begin{aligned}
|I_2|&\lesssim \|g \nabla_{x,z}(D_{\zeta}\psi^u\cdot h_1)\|_{H^{m+\f12}(\cS)}\|v\|_{L^2(\mR)}\\
&\lesssim \Lambda(\|g\|_{W^{m+1,\infty}(\cS)})\|\nabla \big(D_{\zeta}\psi^u\cdot h_1\big)\|_{H^{m+\f12}(\cS)}\|v\|_{L^2(\mR)}\\
&\lesssim \Lambda\big(\f{1}{c_0}, \|\underline{\zeta}\|_{W^{m+2,\infty}(\mR)}\big)\|\nabla \big(D_{\zeta}\psi^u\cdot h_1\big)\|_{H^{m+\f12}(\cS)}\|v\|_{L^2(\mR)}.
\end{aligned}
\eeq
It therefore suffices to estimate $\nabla \big(D_{\zeta}\psi^u\cdot h_1\big).$ Taking the variational derivative on the equation \eqref{def-psiu}, we find that
\begin{align*}
\Div \big(g\, \nabla (D_{\zeta}\psi^u\cdot h_1)\big)=-\Div ( (D_{\zeta}g\cdot h_1)\nabla \psi^u) \quad \text{in} \,\, \cS, \quad
\end{align*}
with homogeneous boundary conditions
\begin{align*}
D_{\zeta}\psi^u\cdot h_1=0 \quad \text{on} \, \{z=0\}, \quad \p_z (D_{\zeta}\psi^u\cdot h_1)=0 \quad \text{on} \, \{z=-1\}.
\end{align*}
Again, by the standard elliptic regularity theory, it holds that
\begin{align*}
\|\nabla (D_{\zeta}\psi^u\cdot h_1)\|_{H^{m+\f12}(\cS)}&\lesssim \Lambda\big(\f{1}{c_0}, \|g\|_{W^{m+1,\infty}(\cS)}\big) \|(D_{\zeta}g\cdot h_1)\nabla \psi^u\|_{H^{m+\f12}(\cS)}\\
&\lesssim \Lambda\big(\f{1}{c_0}, \|\underline{\zeta}\|_{W^{m+2,\infty}(\mR)}\big) \|D_{\zeta}g\cdot h_1\|_{H^{m+\f12}(\cS)} \|\nabla \psi^u\|_{H^{m+\f12}(\cS)}.
\end{align*}
Plugging the above estimate into \eqref{es-I2-pre} and applying \eqref{elliptic-rough} \eqref{es-var-g} with $r=m+\f12,$ we obtain
\begin{align*}
|I_2|\lesssim \Lambda(\|\underline{\zeta}\|_{W^{m+2,\infty}(\mR)})\|\sqrt{G[0]}u\|_{H^{m+\f12}(\mR)}\|h_1\|_{H^{m+1}(\mR)}\|v\|_{L^2(\mR)}.
\end{align*}
It follows from the above estimate, \eqref{es-I1} and duality argument that
\begin{align*}
\|D_{\zeta}G[\underline{\zeta}]u\cdot h_1\|_{H^m(\mR)}\lesssim \Lambda(\|\underline{\zeta}\|_{W^{m+2,\infty}(\mR)})\|\sqrt{G[0]}u\|_{H^{m+\f12}(\mR)}\|h_1\|_{H^{m+1}(\mR)},
\end{align*}
which is \eqref{varder-DN-1} with $j=1.$

Finally, when $u$ is smooth and periodic, so is $\psi^u$ in the
horizontal variable. The same proof applies by using the boundedness of the derivatives of $\nabla\psi^u$
instead of its Sobolev norm in the product estimates.
\end{proof}

\section{A priori estimates for the remainder}
Let $U^\delta=(\zeta^\delta,\vp^\delta)^t$ be a sufficiently smooth solution of
\beqs
\p_tU^\delta=\cF(U^\delta),\qquad U^\delta(0)=\underline U+\delta q_1,
\eeqs
and let $U^a$ be the approximate solution constructed in Proposition \ref{prop-approx}. We denote
\beqs
U:=U^\delta-U^a=(\zeta,\vp)^t
\eeqs
the remainder between the exact solution and the approximate solution. Recall that
\beqs
\p_tU^a=\cF(U^a)+R^a,
\eeqs
with $R^a$ satisfying \eqref{es-Ra}. Hence $U$ solves
\begin{align}\label{eq-remainder-abstract}
\p_tU=\cF(U^\delta)-\cF(U^a)-R^a,\qquad U(0)=0 .
\end{align}
The aim of this section is to prove the local well-posedness of the remainder system \eqref{eq-remainder-abstract} in Sobolev spaces, up to a sufficiently long time scale of order $\log(1/\delta)$. In parallel, we derive suitable energy estimates for the remainder $U$, showing that it remains small on this time interval and is therefore negligible compared with the approximate solution.

The main result will be stated in Subsection \ref{subsec-localposedness}. We begin by recalling some basic facts on the local well-posedness theory for the finite-depth gravity water-wave system, which will also prepare the analysis of the remainder.

\subsection{Preliminary analysis on the water-wave system}\label{subsec-prelim-ww}

The purpose of this subsection is to recall some facts on the local well-posedness theory for the finite-depth gravity water-wave system.

As explained in the introduction, the local well-posedness of \eqref{sur-mov-uni} was established in \cite{Lannes-JAMS} and \cite{ABZ-gravity}, respectively by means of the Nash--Moser method and paradifferential calculus. The main difficulty is that direct energy estimates on high-order derivatives of the unknowns $(\zeta,\vp)^t$ lead to a loss of derivatives on the surface variable $\zeta$, which prevents one from closing the energy estimates. As observed in \cite{Lannes-JAMS, Alazard-Metivier}, this difficulty is bypassed by introducing Alinhac's good unknowns. It is also useful to note that, already present in \cite{Iguchi}, the water-wave system can be written in a form that admits a natural energy estimate after differentiating the equations sufficiently many times \footnote{In \cite{Iguchi}, the equation is differentiated three times in order to prove uniform estimates with respect to a relevant parameter. For the purpose of deriving the local well-posedness estimates used here, differentiating twice is sufficient.} . Since our purpose is to control the remainder in sufficiently high Sobolev norms rather than to optimize the regularity for local well-posedness, we work directly with the equations satisfied by the second-order good unknowns, without resorting to paradifferential calculus.

We now explain in more detail how to identify the good unknowns arising from differentiating the equations twice.
Let 
\begin{align*}
\zeta':=\p_x\zeta,\qquad \zeta'':=\p_x^2\zeta,\qquad \vp':=\p_x\vp,\qquad \vp'':=\p_x^2\vp
\end{align*}
and define the traces of the vertical and horizontal velocities on the free surface by
\begin{align*}
B:=\f{G[\zeta]\vp+\zeta'\vp'}{1+(\zeta')^2}, \qquad V:=\vp'-B\zeta' .
\end{align*}
We also set
\beqs
D_t:=\p_t-\p_x+V\p_x .
\eeqs
Let us first explain why one should not work only with the first-order good unknown $V=\vp'-B\zeta'$. Differentiating the equation
\beqs
\p_t\zeta-\p_x\zeta=G[\zeta]\vp
\eeqs
and using the shape derivative formula
\begin{align}\label{shape-derivative-G}
D_\zeta G[\zeta]\vp\cdot \eta = -G[\zeta](B\eta)-\p_x(V\eta),
\end{align}
we obtain
\beqs
D_t\zeta'-G[\zeta]V=-V'\zeta' .
\eeqs
The corresponding equation for $V$ has the expected form, as will be computed below,
\beqs
D_tV+b\,\zeta'=0, \qquad b:=\gamma+D_tB.
\eeqs
Although the principal part is already symmetrizable, the source term $-V'\zeta'$ still produces a loss of derivatives. Indeed, applying $\p_x^m$ to this term produces a contribution containing $\zeta'\p_x^{m+1}V$. On the other hand, the natural energy only controls $\sqrt{G[\zeta]}V$ in $H^m$, which controls only $m+\f12$ derivatives of $V$ at high frequency. Therefore, we need to differentiate the equations once more.

Differentiating the surface equation twice, we obtain
\begin{align*} 
(\p_t-\p_x)\zeta'' &= G[\zeta]\vp'' +D_\zeta G[\zeta]\vp\cdot \zeta'' +D_\zeta^2G[\zeta]\vp(\zeta',\zeta') +2D_\zeta G[\zeta]\vp'\cdot\zeta' .
\end{align*}
Using \eqref{shape-derivative-G} and introducing the second-order good unknown
\beqs
V_2:=\vp''-B\zeta'',
\eeqs
we find
\begin{align}\label{eq-zeta2-good-unknown}
D_t\zeta''-G[\zeta]V_2 =D_\zeta^2G[\zeta]\vp \cdot (\zeta',\zeta') +2D_\zeta G[\zeta]\vp'\cdot\zeta' -V'\zeta'' :=f_{21} .
\end{align}
The point is that
\beqs
V'=V_2-B'\zeta',
\eeqs
so that the term $V'\zeta''$ contains no derivative of $V_2$.

We next derive the equation for $V_2$. Recall that
\begin{align*}
(\p_t-\p_x)\vp = -\f12|\vp'|^2 +\f12(1+(\zeta')^2)B^2 -\gamma\zeta .
\end{align*}
Differentiating once, we obtain
\begin{align*}
(\p_t-\p_x)\vp' &= -\vp'\p_x\vp' -\gamma\zeta' -\zeta'\zeta''B^2 +B\big(G[\zeta]\vp+\vp'\zeta'\big)' \\
&= -\gamma\zeta' -V\p_x\vp' +BV\zeta'' +B\big(G[\zeta]\vp\big)' .
\end{align*}
Differentiating once more, we obtain
\begin{align*}
(\p_t-\p_x)\vp'' &= -\gamma\zeta'' -V\p_x(\vp''-B\zeta'') -V'(\vp''-B\zeta'') \\
&\quad +B\big(G[\zeta]\vp\big)'' +B'\big(G[\zeta]\vp\big)' .
\end{align*}
Using
\beqs
\big(G[\zeta]\vp\big)'' =(\p_t-\p_x)\zeta'', \qquad \big(G[\zeta]\vp\big)' =G[\zeta]V-\p_x(\zeta'V),
\eeqs
we obtain
\begin{align}\label{eq-V2}
D_tV_2+b\,\zeta'' = f_{22},
\end{align}
where
\begin{align*}
b:=\gamma+D_tB, \qquad f_{22}:=B'G[\zeta]V- V'\big(V_2+B'\zeta'\big).
\end{align*}
The terms $f_{21}$ and $f_{22}$ are lower-order source terms in the following sense: by the tame estimates for the shape derivatives of the Dirichlet--Neumann operator, they can be controlled in the same Sobolev norms as $\zeta''$ and $V_2$, with coefficients depending only on lower norms of $(\zeta,\vp)$. In particular, they do not introduce the derivative loss present in the first-order formulation.

Let us recall the meaning of the coefficient $b$. In the original formulation inside the fluid domain
\beqs
\Omega_\zeta=\{(x,z)\in\mR^2\,:\,-1<z<\zeta(t,x)\},
\eeqs
the Bernoulli equation reads
\beqs
(\p_t-\p_x)\phi+\f12|\na_{x,z}\phi|^2+\gamma z+P=0.
\eeqs
A direct computation shows
\beqs
b=-\p_zP|_{z=\zeta}.
\eeqs
Indeed, using the boundary conditions and the fact that $\Delta\phi=0$, the pressure solves
\beqs
\Delta P=-|\na_{x,z}^2\phi|^2 \quad \text{in } \Omega_\zeta,\qquad \p_zP|_{z=-1}=-\gamma,\qquad P|_{z=\zeta}=0.
\eeqs
For smooth solutions over a flat bottom, the maximum principle and Hopf's lemma imply
\beqs
b=-\p_zP|_{z=\zeta}>0.
\eeqs
This is the Taylor sign condition. Under this condition, the system \eqref{eq-zeta2-good-unknown}, \eqref{eq-V2} admits the natural symmetrizer given by the energy
\beqs
\sum_{k=0}^m \int_{\mR} b |\p_x^k\zeta''|^2 + G[\zeta](\p_x^kV_2)\,\p_x^kV_2 \,\d x, \qquad m\geq 2.
\eeqs
Together with the lower-order energy estimates for $(\zeta,\vp)$, this yields closed \textit{a priori} estimates for the water-wave system.

\subsection{Statement of the a priori estimates}
With the preparations in the previous subsection, we now state the main a priori estimate for the remainder.

Let us define for $\sigma=\delta,a$
\begin{align}
B^{\sigma}&:=\f{G[\zeta^{\sigma}]\vp^{\sigma}+\p_x\zeta^{\sigma}\p_x\vp^{\sigma}}{1+(\p_x\zeta^{\sigma})^2}, \quad V^{\sigma}:=\p_x\vp^{\sigma}-B^{\sigma}\p_x\zeta^{\sigma}, \label{BVdelta}\\
\eta^{\sigma}&:=\p_x^2\zeta^{\sigma}, \qquad \qquad \qquad \qquad V_2^{\sigma}:=\p_x^2\vp^{\sigma}-B^{\sigma}\p_x^2\zeta^{\sigma},
\end{align}
and
\beq\label{def-bsigma}
D_t^\sigma:=\p_t-\p_x+V^\sigma\p_x,\qquad b^\sigma:=-\p_z P^{\sigma}|_{z=\zeta^{\sigma}}
\eeq
By the computations in the previous subsection and since $U^{\delta}$ is an exact solution while $U^a$ solves the water-wave system up to the residual $R^a$, we have
\begin{align*}
\left\{ \begin{array}{l} D_t^{\delta}\eta^{\delta} -G[\zeta^{\delta}]V_2^{\delta}=f_{21}^{\delta}, \\[4pt]
D_t^{\delta}V_2^{\delta}+b^{\delta} \eta^{\delta}=f_{22}^{\delta},
\end{array}
\right. ; \qquad \left\{ \begin{array}{l} D_t^{a}\eta^a -G[\zeta^{a}]V_2^{a}=f_{21}^{a}+\cR^a_1, \\[4pt]
D_t^{a}V_2^{a}+b^{a} \eta^{a}=f_{22}^{a}+\cR^a_2\,,
\end{array}
\right.
\end{align*}
where
\beq\label{def-cRa}
\cR_1^a=\p_x^2R_1^a\,,\qquad \cR_2^a=\p_x^2 R_2^a- B^a\p_x^2 R_1^a-\eta^a D B[U^a]R^a.
\eeq
Here, $DB[U^a]$ denotes the Fréchet derivative of the functional $B[U]$ at $U^a$.
Taking the difference between the equations satisfied by the exact solution and the approximate solution, we obtain the system for
\beq \label{def-eta-W}
\eta:=\eta^\delta-\eta^a =\p_x^2(\zeta^\delta-\zeta^a), \qquad W:=V_2^\delta-V_2^a ,
\eeq
which reads
\begin{align}\label{eq-diff-eta-W}
\left\{
\begin{aligned}
D_t^\delta \eta-G[\zeta^\delta]W &= f_{21}^\delta-f_{21}^a +\big(G[\zeta^\delta]-G[\zeta^a]\big)V_2^a -(V^\delta-V^a)\p_x\eta^a -\cR_1^a \\
&:=F_1-\cR_1^a, \\
D_t^\delta W+b^\delta\eta &= f_{22}^\delta-f_{22}^a -(V^\delta-V^a)\p_xV_2^a -(b^\delta-b^a)\eta^a -\cR_2^a \\
&:=F_2-\cR_2^a .
\end{aligned}
\right.
\end{align}
We recall the definition of the norm $X^m$ in \eqref{def-norm}. Define
\begin{align}\label{energy}
E_m(t)=\|(\zeta,\vp)(t)\|_{X^0}+\|(\eta, W)(t)\|_{X^m}.
\end{align}
The main result of this section is the following:
\begin{thm}[A priori estimate for the remainder]\label{thm-apriori-remainder}
Assume that
\begin{align}\label{assumption-zetad}
\inf_{x\in\mR}\,\min\{1+\zeta^{\delta}(t,x),\,1+\zeta^{a}(t,x)\}\geq 2c_0>0, \qquad \forall\, t\in [0,T].
\end{align}
Then, for any sufficiently smooth solution of \eqref{eq-remainder-abstract} on $[0,T]$ and for any $m\geq2$, one has
\begin{align}\label{main-ineq}
E_m(t)\lesssim \overline\Lambda_{m,T}\int_0^t 
\big(E_m(\tau)+\|R^a(\tau)\|_{X^{m+\f52}}\big)\, \d \tau,
\end{align}
where
\beq\label{def-TLmt}
\overline\Lambda_{m,T}:=\sup_{t\in[0,T]} \Lambda\Big(\f1{c_0},\|U^a(t)\|_{W^{m+4,\infty}}+E_m(t)\Big).
\eeq
As a consequence, it holds that
\begin{align*}
E_m(t)\lesssim \overline\Lambda_{m,T}
\int_0^t e^{(t-\tau)\overline\Lambda_{m,T}}
\|R^a(\tau)\|_{X^{m+\f52}}\,\d\tau.
\end{align*}
\end{thm}

\begin{rmk}\label{rmk-norm}
By interpolation and the definition of $W$, one has
\beqs
\|\zeta(t)\|_{H^{m+2}}+\|\sqrt{G[0]}\vp(t)\|_{H^{m+\f32}} +\|(\eta,W)(t)\|_{X^m} \lesssim \Lambda\Big(\f1{c_0},\|U^a(t)\|_{W^{m+4,\infty}}+E_m(t)\Big)E_m(t).
\eeqs
\end{rmk}

The proof of this result is split into several subsections.

\subsection{Preliminary estimates on the Dirichlet--Neumann operator}
In this subsection, we establish several estimates on Dirichlet-Neumann operator $G[\zeta^{\delta}]\cdot,$ which will be needed to prove the a-priori estimates for the remainder in the next subsection.

\begin{prop}\label{prop-GN-remainder}
Assume that
\begin{align}\label{assump-zetad}
\inf_{x\in\mR}\min\{1+\zeta^\delta(x),1+\zeta^a(x)\}
\geq 2c_0>0.
\end{align}
Then it holds that

{\rm(1)}. There exists $C=C\big(\f{1}{c_0}, \|\zeta^{\delta}\|_{W^{1,\infty}} \big)>1$ such that
\begin{align}\label{equiv-norm}
C^{-1}\|\sqrt{G[0]} u\|_{L^2}^2 \leq \langle G[\zeta^{\delta}]u, u \rangle \leq C \|\sqrt{G[0]} u\|_{L^2}^2
\end{align}
{\rm(2)}.
\begin{align}\label{Frechet-zeroorder}
\|\sqrt{G[0]}^{-1} D_{\zeta} G[\zeta^{\delta}]u\cdot h\|_{L^2}\lesssim \Lambda\big(\f{1}{c_0},\|\zeta^{\delta}\|_{W^{1,\infty}}\big)\big\|\sqrt{G[0]} u \big\|_{L^2} \|h\|_{W^{1,\infty}}.
\end{align}
{\rm(3)}. Recall $\zeta^\delta=\zeta^a+\zeta$ and denote
\beqs
\Lambda_m= \Lambda \big(\f{1}{c_0}, \|\zeta^a\|_{W^{m+4,\infty}}+\|\zeta\|_{H^{m+2}} \big)
\eeqs
where $\Lambda_m$ is a smooth non-decreasing function in its arguments that can change from line to line. It holds that for $m\geq 2,$ $\sigma\in [0,1],$\\[2pt]
(3.1). 
\begin{align}\label{highorder-GN}
\|G[\zeta^{\delta}]u\|_{H^{m+\sigma}}\lesssim \Lambda_m \|\sqrt{G[0]}u\|_{H^{m+\sigma+\frac12}}.
\end{align}
(3.2). 
For 
$n\geq1$, and $0\leq n_0\leq n-1$,
\begin{align}\label{highfrechet-GN}
\|D_{\zeta}^n G[\zeta^{\delta}] u \cdot (h_1,h_2,\cdots h_n)\|_{H^{m+\sigma}}\lesssim \Lambda_m \|u\|_{W^{m+2,\infty}} 
\prod_{j=1}^{n_0} \|h_j\|_{W^{m+2,\infty}}\prod_{j=n_0+1}^n \|h_j\|_{H^{m+\sigma+1}}.
\end{align}
\end{prop}

\begin{proof}
We use notation similar to that in the proof of Proposition \ref{prop-varder-DN}. Introduce the change of variable
\beq\label{def-flatten-delta}
\begin{aligned}
\mathfrak{C}^{\delta}: \cS=\mR\times[-1,0]&\rightarrow\Omega=\mR\times[-1,\zeta^{\delta}] \\
(x,{z})&\mapsto(x, \rho^{\delta}(x,z)),
\end{aligned}
\eeq
where
\begin{align*}
\rho^{\delta}(x,z):=z+(1+z)e^{\epsilon z \langle D_x\rangle}\zeta^{\delta}, \qquad (\epsilon>0).
\end{align*}
We can choose $\epsilon$ sufficiently small such that
\begin{align*}
\inf_{(x,z)\in\cS} (\p_z \rho^{\delta})(x,z)\geq c_0\,.
\end{align*}
Let $\psi^u$ solve
\begin{align}\label{defpsiu}
\Div_{x,{z}} \big(g^{\delta}(x,{z})\nabla_{x,{z}} \,\psi^u\big)=0 \quad \text{in} \,\, \cS, \quad \psi^u=u \quad \text{on} \, \{z=0\}, \quad \p_z \psi^u=0 \quad \text{on} \, \{z=-1\},
\end{align}
with
\begin{align}\label{def-gdelta}
g^{\delta}(x,z)= \bpm \p_z\rho^{\delta} & -\p_x\rho^{\delta} \\ -\p_x \rho^{\delta} & \f{1+(\p_x\rho^{\delta})^2}{\p_z\rho^{\delta}} \epm , \qquad (x,z)\in \cS.
\end{align}
It is easy to check that $g^{\delta}$ is symmetric and positive definite -- there exists $C=C\big(\f{1}{c_0}, \|\zeta^{\delta}\|_{W^{1,\infty}} \big)$ such that for any vector $\xi\in\mR^2$
\begin{align}\label{g-bounds}
C^{-1}|\xi|^2 \leq g^{\delta} \xi \cdot \xi \leq C |\xi|^2.
\end{align}
\textbf{Proof of \eqref{equiv-norm}.} It has been proven in \cite[Proposition 3.12]{Lannes-book}. For the sake of self-containedness, we present an alternative proof. We use the variational definition of the Dirichlet--Neumann operator. By Green's formula, it holds that
\beqs
\langle G[\zeta^{\delta}] u, u\rangle=\int_{\cS} g^{\delta}\nabla\psi^u\cdot\,\nabla\psi^u \, \d x\d z; \quad \langle G[0] u, u\rangle=\int_{\cS} \nabla u^H\,\cdot\nabla u^H \d x\d z \,
\eeqs
where $u^{H}(x,z):= \f{\cosh((z+1)|D_x|)}{\cosh (|D_x|)} u$ solves
\begin{align*}
\Delta u^H=0 \quad \text{in } \cS; \qquad u^H|_{z=0}=u, \qquad \p_z u^H|_{z=-1}=0.
\end{align*}
Since $\psi^u$ is the weak solution of elliptic problem \eqref{defpsiu}, it is the Euler–Lagrange minimizer of the energy functional
\begin{align*}
E_{g^{\delta}}(\psi^u)=\int_{\cS} g^{\delta}\nabla\psi^u\,\nabla\psi^u \,\d x\d z.
\end{align*}
That is, for any $w\in \dot{H}^1(\cS)$ such that $w|_{z=0}=u,$ it holds that
\begin{align*}
E_{g^{\delta}}(\psi^u)\leq E_{g^{\delta}}(w).
\end{align*}
Indeed, let $r=w-\psi^u,$ then
\begin{align*}
E_{g^{\delta}}(w)=E_{g^{\delta}}(\psi^u)+E_{g^{\delta}}(r)+2 \int_{\cS} g^{\delta}\nabla\psi^u\nabla r=E_{g^{\delta}}(\psi^u)+E_{g^{\delta}}(r)
\end{align*}
where the last equality follows from the fact $r|_{z=0}=0$ and $e_2\cdot g^{\delta}\nabla\psi^u|_{z=-1}=\frac{1}{\p_z\rho^{\delta}}\p_z\psi^u|_{z=-1}=0.$ We thus have that
\begin{align*}
\langle G[\zeta^{\delta}] u, u\rangle= E_{g^{\delta}}(\psi^u)\leq \int_{\cS} g^{\delta} \nabla u^H \nabla u^H \d x\d z.
\end{align*}
Similarly, $u^H$ is the minimizer of energy $E(w)=\int_{\cS} \nabla w \cdot \nabla w \,\d x\d z$ so that
\beqs
\langle G[0] u, u\rangle=\int_{\cS} \nabla u^H\,\nabla u^H \d x\d z \leq \int_{\cS} \nabla\psi^u\,\nabla\psi^u \,\d x\d z.
\eeqs
The desired result \eqref{equiv-norm} then follows from \eqref{g-bounds}.

\textbf{ Proof of \eqref{Frechet-zeroorder} .} Let us now prove \eqref{Frechet-zeroorder}. Denote $v^{H}(x,z):= \f{\cosh((z+1)|D_x|)}{\cosh (|D_x|)} v.$ We compute
\begin{align*}
\langle \sqrt{G[0]}^{-1} D_{\zeta} G[\zeta^{\delta}]u\cdot h, v \rangle&= \langle D_{\zeta} G[\zeta^{\delta}]u\cdot h, \sqrt{G[0]}^{-1} v \rangle= D_{\zeta}\int_{\cS} g^{\delta}(\zeta^{\delta})\nabla\psi^u \nabla \sqrt{G[0]}^{-1} v^H\\
& \lesssim \bigg(\|(D_{\zeta}g^{\delta}\cdot h)\, \nabla\psi^u\|_{L^2}+\|g^{\delta}\nabla (D_{\zeta}\psi^u\cdot h)\|_{L^2}\bigg)\| \nabla \sqrt{G[0]}^{-1} v^H\|_{L^2(\cS)}\\
&\lesssim \Lambda\Big(\f1{c_0},\|\zeta^\delta\|_{W^{1,\infty}}\Big)\|h\|_{W^{1,\infty}}\|\nabla \psi^u\|_{L^2(\cS)}\|v\|_{L^2(\mR)}
\end{align*}
which, by \eqref{equiv-norm} and duality, implies \eqref{Frechet-zeroorder}.

\textbf{Proof of \eqref{highorder-GN}.} Denote $\rho^{a}(x,z)=z+(1+z)e^{\epsilon z \langle D_x\rangle}\zeta^{a}, (\epsilon>0)$ and let $g^a$ be defined in the same way as \eqref{def-gdelta}, with $\rho^{\delta}$ replaced by $\rho^a.$ Let $\psi^u$ be the solution of \eqref{defpsiu}. By the trace theorem, we have
\begin{align*}
&\|G[\zeta^{\delta}]u\|_{H^{m+\sigma}(\mR)}\leq \|g^{\delta}\nabla\psi^u|_{z=0}\|_{H^{m+\sigma}(\mR)}\lesssim \|g^{\delta}\nabla\psi^u\|_{H^{m+\sigma+\f12}(\cS)}\\
&\lesssim \big(\|g^a\|_{W^{m+2,\infty}}+\|g^{\delta}-g^a\|_{H^{m+\f32}}\big) \|\nabla\psi^u\|_{H^{m+\sigma+\f12}(\cS)}\\
&\lesssim \Lambda_m\, \|\nabla\psi^u\|_{H^{m+\sigma+\f12}(\cS)}.
\end{align*}
Since $\psi^u$ solves \eqref{defpsiu}, we have by the elliptic theory that, for $s= m+\sigma+\frac12,$
\begin{align*}
\|\nabla\psi^u\|_{H^s(\cS)}
&\lesssim \Lambda\Big(\f1{c_0},
\|g^a\|_{W^{m+2,\infty}}
+\|g^\delta-g^a\|_{H^s(\cS)}\Big)
\|\nabla u^H\|_{H^s(\cS)}\\
&\lesssim \Lambda_m
\|\sqrt{G[0]}u\|_{H^s(\mR)}.
\end{align*}
where $u^H= \f{\cosh((z+1)|D_x|)}{\cosh (|D_x|)} u.$ 

\textbf{Proof of \eqref{highfrechet-GN}.} We shall use the same flattened formulation as above. For
\beqs
\zeta^\theta := \zeta^\delta+\theta_1h_1+\cdots+\theta_nh_n,
\eeqs
let $g^\theta$ be the coefficient matrix in the fixed strip $\cS$, and let $\psi^{u,\theta}$ be the solution of the corresponding elliptic problem with trace $u$ on $\{z=0\}$. Thus
\beqs
G[\zeta^\theta]u = e_2\cdot g^\theta\nabla_{x,z}\psi^{u,\theta}\big|_{z=0}.
\eeqs
We differentiate this identity with respect to $\theta_1,\ldots,\theta_n$ and then set $\theta=0$. The resulting expression for
\beqs
D_\zeta^nG[\zeta^\delta]u\cdot(h_1,\ldots,h_n)
\eeqs
is a finite sum of  terms of the form
\beqs
e_2\cdot \Big(D_\zeta^{q_0}g^\delta\cdot H_0\Big) \nabla_{x,z} \Big(D_\zeta^{q_1}\psi^u\cdot H_1\Big)\Big|_{z=0},
\eeqs
where $q_0+q_1= n$, and $H_0,H_1$ are two subfamilies of $(h_1,\ldots,h_n)$. By the trace theorem, it is enough to estimate such terms in $H^{m+\sigma+\f12}(\cS)$.

Denote for short $s=m+\sigma+\frac12\geq 2.$ At this stage, it is useful to introduce the uniformly local space 
\begin{align*}
    \|f\|_{H^s_{\rm{ul}}(\cS)}:=\sup_{k\in \mathbb{Z}}\|\chi(x-k)f\|_{H^s(\cS)}
\end{align*}
where $\chi\in C_{c}^{\infty}(\mR)$ and equals to $1$ on $[-1,1].$ By the product estimate, 
\begin{align*}
    \|fg\|_{H^s}\lesssim \|f\|_{H_{\rm{ul}}^s}\|g\|_{H^s}, \qquad \|fg\|_{H_{\rm{ul}}^s}\lesssim \|f\|_{H_{\rm{ul}}^s}\|g\|_{H_{\rm{ul}}^s}.
\end{align*}

We use standard elliptic estimates in the flattened strip, both in usual and uniformly local Sobolev spaces (see, in particular, Section 3 of \cite{ABZ-uniformlocal} for the latter). First, for any $H\subset\{h_1,\cdots,h_n\}$,
\beqs
\|D_\zeta^qg^\delta\cdot H\|_{H^{s}(\cS)} \leq \Lambda_m \prod_{h_j\in H\cap\{h_1,\ldots,h_{n_0}\}} \|h_j\|_{W^{m+2,\infty}} \prod_{h_j\in H\cap\{h_{n_0+1},\ldots,h_n\}}\|h_j\|_{H^{s+\frac12}},
\eeqs
with the convention that if $H$ contains no factor among $\{h_{n_0+1},\ldots,h_n\}$, then the same quantity is controlled in $H^s_{\rm{ul}}(\cS)$ by the product of the corresponding $W^{m+2,\infty}$-norms. This follows from the fact that $g^\delta$ is a smooth function of $\p_z\rho^\delta$ and $\p_x\rho^\delta$, together with the regularizing extension $h\mapsto (1+z)e^{\epsilon z\langle D_x\rangle}h.$ Note that $s+\f12=m+\sigma+1\leq m+2$ for $\sigma\in[0,1].$
Second, for the differentiated potentials one has
\beqs
\begin{aligned}
&\left\| \nabla_{x,z}\big(D_\zeta^q\psi^u\cdot H\big)\right\|_{H^{s}(\cS)} \\
&\qquad\leq \Lambda_m \|u\|_{W^{m+2,\infty}} \prod_{h_j\in H\cap\{h_1,\ldots,h_{n_0}\}} \|h_j\|_{W^{m+2,\infty}} \prod_{h_j\in H\cap\{h_{n_0+1},\ldots,h_n\}} \|h_j\|_{H^{s+\frac12}},
\end{aligned}
\eeqs
again with the convention that if $H$ contains no localized factor, then the left-hand side is estimated in $H^s_{\rm{ul}}(\cS)$. For $q=0$, the estimate follows from
the uniformly local elliptic estimates applied
to $\psi^u.$ For higher-order derivatives, differentiating
\beqs
\Div_{x,z}(g^\theta\nabla_{x,z}\psi^{u,\theta})=0
\eeqs
with respect to the parameters $\theta_j$, one obtains an elliptic equation for $D_\zeta^q\psi^u\cdot H$. If $q\geq1$, this differentiated potential has zero trace on $\{z=0\}$. The source terms are finite sums of products of derivatives of $g^\delta$ and lower-order differentiated $\nabla\psi^u$. The desired bounds follow from the  elliptic estimate and induction on $q.$

Now let us fix one of the trace terms above. Since $0\leq n_0\leq n-1$, at least one of the factors $h_{n_0+1},\ldots,h_n$ is measured in $H^{m+\sigma+1}$. In each product, this localized factor appears either in $H_0$ or in $H_1$. If it appears in $H_0$, we estimate $D_\zeta^{q_0}g^\delta\cdot H_0$ in $H^{s}(\cS)$ and the differentiated potential factor in $H^s_{\rm{ul}}(\cS)$. If it appears in $H_1$, we do the opposite. If localized factors appear in both, we use that $H^{s}(\cS)$ is an algebra, since $s\geq2$. Therefore each trace term is bounded by
\beqs
\Lambda_m \|u\|_{W^{m+2,\infty}} \prod_{j=1}^{n_0}\|h_j\|_{W^{m+2,\infty}} \prod_{j=n_0+1}^{n}\|h_j\|_{H^{m+\sigma+1}} .
\eeqs
Summing over the finitely many terms produced by the differentiation, we find
\beqs
\|D_\zeta^nG[\zeta^\delta]u\cdot(h_1,\ldots,h_n)\|_{H^{m+\sigma}} \leq \Lambda_m \|u\|_{W^{m+2,\infty}} \prod_{j=1}^{n_0}\|h_j\|_{W^{m+2,\infty}} \prod_{j=n_0+1}^{n}\|h_j\|_{H^{m+\sigma+1}},
\eeqs
which proves \eqref{highfrechet-GN}.
\end{proof}
\begin{rmk}
When $\sqrt{G[0]}u\in H^{m+\sigma+\f12}$, starting the induction with the estimate for $\nabla\psi^u$ established in the proof of \eqref{highorder-GN}, we also obtain, for $0\leq n_0\leq n$,
\beqs
\begin{aligned}
&\|D_\zeta^n G[\zeta^\delta]u\cdot(h_1,\ldots,h_n)\|_{H^{m+\sigma}}\lesssim\Lambda_m
\|\sqrt{G[0]}u\|_{H^{m+\sigma+\f12}}
\prod_{j=1}^{n_0}\|h_j\|_{W^{m+2,\infty}}
\prod_{j=n_0+1}^{n}\|h_j\|_{H^{m+\sigma+1}}.
\end{aligned}
\eeqs
\end{rmk}
We will also need the following commutator estimate.
\begin{prop}
For every integer $1\leq \alpha\leq m+1$,
\begin{align}\label{commutator-DN}
 \|[\p_x^\alpha,G[\zeta^\delta]]u\|_{L^2}
\lesssim \Lambda_m
\|\sqrt{G[0]}u\|_{H^{\alpha-\f12}}. 
\end{align}
\end{prop}
\begin{proof}
We use the same notation as in the proof of previous proposition. Let $g^{\delta}$ be defined in \eqref{def-gdelta}. And for any function $w,$ let $\psi^{w}$ be the solution of elliptic problem
\beqs
\Div_{x,z}\big(g^\delta\nabla_{x,z}\psi^w\big)=0 \quad\text{in }\cS,\qquad \psi^w|_{z=0}=w ,
\eeqs
with the vanishing Neumann condition on $z=-1$. It follows from the
Green's formula that
\begin{align*} 
\big\langle G[\zeta^\delta]u,v\big\rangle = \int_{\cS} g^\delta\nabla\psi^u\cdot\nabla\psi^v \,\d x\d z .
\end{align*}
Consequently,
\begin{align*}
\big\langle[\p_x^\alpha,G[\zeta^\delta]]u,v\big\rangle &=(-1)^\alpha \int_{\cS} g^\delta\nabla\psi^u\cdot\nabla\p_x^\alpha\psi^v \,\d x\d z - \int_{\cS} g^\delta\nabla\psi^{\p_x^\alpha u}\cdot\nabla\psi^v \,\d x\d z .
\end{align*}
Since $ \psi^{\p_x^\alpha u}-\p_x^\alpha\psi^u$
have zero trace on $z=0$ and $g^{\delta}$ is symmetric, it holds that
\beqs
\int_{\cS} g^\delta\nabla\psi^{\p_x^\alpha u}\cdot\nabla\psi^v \,\d x\d z =\int_{\cS} g^\delta\nabla\p_x^\alpha\psi^u\cdot\nabla\psi^v \,\d x\d z .
\eeqs
Therefore, we find the identity
\begin{align*} 
\big\langle[\p_x^\alpha,G[\zeta^\delta]]u,v\big\rangle_{L^2} =\int_{\cS}[\p_x^\alpha,g^\delta]\nabla\psi^u\cdot\nabla\psi^v \,\d x\d z .
\end{align*}
It remains to estimate the right-hand side. By the standard elliptic estimates in the flattened strip,
\begin{align*} 
\|\nabla\psi^u\|_{H^{\alpha-\f12}(\cS)} &\leq \Lambda\Big( c_0^{-1}, \|\zeta^a\|_{W^{m+4,\infty}}, \|\zeta\|_{H^{m+2}} \Big) \|\sqrt{G[0]}u\|_{H^{\alpha-\f12}},\\
\|\nabla\psi^v\|_{H^{-\f12}(\cS)} &\leq \Lambda\Big( c_0^{-1}, \|\zeta^\delta\|_{W^{1,\infty}} \Big) \|v\|_{L^2}.
\end{align*}
Moreover, the regularizing flattening also provides the commutator bound \footnote{Indeed, writing $g^\delta=g^a+(g^\delta-g^a)$,
one obtains this estimate by expanding the commutator
and applying the Sobolev product estimates in $\cS$,
using $g^a\in W^{m+2,\infty}(\cS)$ and
$g^\delta-g^a\in H^{m+\f32}(\cS)$.}
\begin{align*}
\|[\p_x^\alpha,g^\delta]\nabla\psi^u\|_{H^{\f12}(\cS)} \leq \Lambda\Big( c_0^{-1}, \|\zeta^a\|_{W^{m+4,\infty}}+ \|\zeta\|_{H^{m+2}} \Big) \|\nabla\psi^u\|_{H^{\alpha-\f12}(\cS)} .
\end{align*}
The previous three estimates imply
\beqs
\left| \big\langle [\p_x^\alpha,G[\zeta^\delta]]u,v\rangle\right|\leq\Lambda\Big(c_0^{-1}, \|\zeta^a\|_{W^{m+4,\infty}}+\|\zeta\|_{H^{m+2}} \Big) \|\sqrt{G[0]}u\|_{H^{\alpha-\f12}} \|v\|_{L^2}.
\eeqs
The estimate \eqref{commutator-DN} then follows from duality.
\end{proof}
We also use the following lemma to handle the transport term when performing energy estimates in the next subsection.
\begin{lem}\label{lem-transport}
Assume \eqref{assump-zetad} holds true. We have
\begin{align*}
\big|\langle G[\zeta^{\delta}] u, v\,\p_x u\rangle\big| \leq \Lambda\Big(\f{1}{c_0}, \|\zeta^\delta\|_{W^{2,\infty}}\Big) \|v\|_{W^{1,\infty}} \,\langle G[\zeta^{\delta}] u, u\rangle.
\end{align*}
\end{lem}
\begin{proof}
In this proof, it is convenient to use the affine flattening
$\rho^\delta(x,z)=z+(1+z)\zeta^\delta(x)$
and the associated coefficient matrix $g^\delta$ defined as in \eqref{def-gdelta}.
Moreover, we regard $v$ as a function on $\cS$ independent of $z$.
By Green's formula and the fact that $g^{\delta}$ is symmetric,
\begin{align*}
\langle G[\zeta^{\delta}] u, v\,\p_x u\rangle &=\int_{\mR} e_2\cdot g^{\delta}\nabla\psi^u \, v \p_x \psi^u\,\d x =\int_{\cS} \Div \big(g^{\delta}\nabla\psi^u \, v \p_x \psi^u\big)\, \d x\d z\\
&= \int_{\cS} \nabla v \cdot (g^{\delta}\nabla\psi^u ) \,\p_x\psi^u-\f12 \p_x v (g^{\delta}\nabla\psi^u )\cdot \nabla \psi^u-\f12 \big((\p_xg^{\delta})\nabla\psi^u \big)\cdot \nabla\psi^u\, v\\
&\lesssim \|v\|_{W^{1,\infty}(\cS)} \|g^{\delta}\|_{W^{1,\infty}(\cS)}\|\nabla\psi^u\|_{L^2(\cS)}^2\\
&\lesssim \Lambda\big(\f{1}{c_0},\|\zeta^{\delta}\|_{W^{2,\infty}}\big)\|v\|_{W^{1,\infty}} \,\langle G[\zeta^{\delta}] u, u\rangle.
\end{align*}
\end{proof}

\subsection{A priori estimates for the remainder--proof of Theorem \ref{thm-apriori-remainder}}

\subsubsection{Control of the source term}
In this subsection, we aim to prove that the source terms $(F_1,F_2)^t$ can be controlled by $E_m(t),$ without losing derivatives.

As a preparation, we first establish some favorable estimates for the quantities:
\beqs
B:=B^{\delta}-B^a, \qquad V:=V^{\delta}-V^a.
\eeqs
Throughout this section, we will denote
\beq \label{def-Lmt}
\Lambda_{m,t}:=\Lambda\Big( \f{1}{c_0}, \|(\zeta^a,\varphi^a)(t)\|_{W^{m+4,\infty}} +E_m(t) \Big)
\eeq
with $E_m$ defined in \eqref{energy} and $\Lambda$ a smooth non-decreasing function in its arguments that can change from line to line.

\begin{lem}\label{lem-BV}
Assume \eqref{assumption-zetad} holds true. Then for any $t\in[0,T],$ it holds that
\begin{align}\label{highes-BV-0}
\|(B,V)(t)\|_{H^{m+\f32}} \lesssim \Lambda_{m,t} \,\big(\|\zeta(t)\|_{H^{m+2}}+\|\sqrt{G[0]}\vp(t)\|_{H^{m+3/2}}+\|\sqrt{G[0]}W(t)\|_{H^m}\big).
\end{align}
As a consequence of Remark \ref{rmk-norm},
\begin{align}\label{highes-BV}
\|(B,V)(t)\|_{H^{m+\f32}} \lesssim \Lambda_{m,t} E_m(t).
\end{align}
\end{lem}
\begin{proof}
We first observe that if \eqref{highes-BV-0} holds for $B,$ then the estimate also holds for $V.$ Indeed, by the definition of $V^{\delta}, V^a$ (see \eqref{BVdelta}), it holds that
\begin{align}\label{id-pxV}
V= \p_x \vp- B \p_x\zeta^{\delta}-B^a \p_x \zeta, \qquad \p_x V= W-\p_x B \p_x\zeta^{\delta}-\p_x B^a \p_x\zeta\,.
\end{align}
By using the fact that $H^{m+1/2}(\mR) (m\geq 2)$ is an algebra, we find
\begin{align*}
&\|V\|_{L^2}\lesssim \|\p_x\vp\|_{L^2}+\Lambda_{m,t}\|(B,\p_x\zeta)\|_{L^2},\\
& \|\p_x V\|_{H^{m+1/2}}\lesssim \Lambda_{m,t} \big(\|\zeta\|_{H^{m+3/2}}+\|B\|_{H^{m+3/2}}+\|\sqrt{G[0]}W\|_{H^{m}}+\|V\|_{L^2}\big). 
\end{align*}
Hereafter, for notational convenience, we suppress the dependence on $t$ in all quantities. Nevertheless, all estimates in this proof should be understood as being pointwise in $t$.

We now focus on the proof of \eqref{highes-BV-0} for $B.$ From the definitions of $B^{\delta}, B^a$ (see \eqref{BVdelta}), we can use estimates \eqref{highorder-GN}, \eqref{highfrechet-GN} in Proposition \ref{prop-GN-remainder} to get
\begin{align}\label{es-m+1-B}
\|B\|_{H^{m+1}}\lesssim \Lambda_{m,t} \big(\|\zeta\|_{H^{m+2}}+\|\sqrt{G[0]}\vp\|_{H^{m+3/2}}\big).
\end{align}
To finish the proof, it suffices to control $\p_x^{m+1} B$ in $H^{1/2},$ which is the focus of the following.

Let $\phi^{\delta}$ and $\phi^{a}$ be the harmonic extensions of $\varphi^\delta$ and $\varphi^a$ in the domains $\Omega_{\zeta^\delta}$ and $\Omega_{\zeta^a}$ with vanishing Neumann boundary conditions. Recall that
\beqs
B^\delta=\p_z\phi^{\delta}|_{z=\zeta^\delta}, \qquad V^\delta=\p_x\phi^{\delta}|_{z=\zeta^\delta},
\eeqs
and similarly for $B^a,V^a$. For $\sigma=\delta,a$, let $\theta^{\sigma}$ be the harmonic function in $\Omega_{\zeta^{\sigma}}$ satisfying
\beqs
\theta^{\sigma}|_{z=\zeta^{\sigma}}=B^{\sigma},\qquad \p_z\theta^{\sigma}|_{z=-1}=0 .
\eeqs
Then
\beqs
G[\zeta^{\sigma}]B^{\sigma}=(\p_z-\zeta_x^{\sigma}\p_x)\theta^{\sigma}|_{z=\zeta^{\sigma}}.
\eeqs
Using $\Delta\phi^{\sigma}=0$, we compute
\beqs
\begin{aligned}
\p_xV^{\sigma} = \p_x\big(\p_x\phi^{\sigma}|_{z=\zeta^{\sigma}}\big) &= \big(\p_x^2\phi^{\sigma}+\zeta_x^{\sigma}\p_x\p_z\phi^{\sigma}\big)|_{z=\zeta^{\sigma}} \\
&= -(\p_z-\zeta_x^{\sigma}\p_x)\p_z\phi^{\sigma}|_{z=\zeta^{\sigma}} = -G[\zeta^{\sigma}]B^{\sigma}+\Gamma_1^{\sigma},
\end{aligned}
\eeqs
where
\beqs
\Gamma_1^{\sigma} := (\p_z-\zeta_x^{\sigma}\p_x) \big(\theta^{\sigma}-\p_z\phi^{\sigma}\big)|_{z=\zeta^{\sigma}}.
\eeqs
Taking the difference between the identities corresponding to $\sigma=\delta$ and $\sigma=a$ and setting $\Gamma_1:=\Gamma_1^\delta-\Gamma_1^a$, we get
\beqs
\p_xV= -G[\zeta^\delta]B+\big(G[\zeta^a]-G[\zeta^\delta]\big)B^a+\Gamma_1.
\eeqs
In view of \eqref{id-pxV},
\beq\label{eq-B}
A^\delta(x,D)B:= \big(G[\zeta^\delta]-\p_x\zeta^\delta\,\p_x\big)B = \Gamma_0+\Gamma_1-W,
\eeq
with
\beqs
\Gamma_0:= \p_xB^a\,\p_x\zeta +\big(G[\zeta^a]-G[\zeta^\delta]\big)B^a .
\eeqs
It follows from \eqref{highfrechet-GN} with $n=1$ that
\beq\label{es-Gamma0}
\|\Gamma_0\|_{H^{m+\f12}} \lesssim \Lambda_{m,t}\|\zeta\|_{H^{m+\f32}}.
\eeq
Moreover, we claim that
\beq\label{es-Gamma1}
\|\Gamma_1\|_{H^{m+\f12}} \lesssim \Lambda_{m,t}\bigg(\|\zeta(t)\|_{H^{m+2}}+\|\sqrt{G[0]}\vp(t)\|_{H^{m+\f32}} \bigg).
\eeq
With the above two estimates, we are able to finish the proof of the lemma. Since
\beqs
\big\langle G[\zeta^\delta]f,f\big\rangle \sim \big\langle G[0]f,f\big\rangle ,
\eeqs
and $\|\zeta^\delta\|_{W^{2,\infty}}\lesssim \Lambda_{m,t}$ , we have
\beqs
\|f\|_{H^{\f12}} \lesssim \|A^\delta f\|_{H^{-\f12}}+\Lambda_{m,t}\|f\|_{L^2}.
\eeqs
Taking $m+1$ derivatives in the equation \eqref{eq-B} for $B$, we get 
\beqs
A^\delta (\p_x^{m+1}B) = \p_x^{m+1}\big(\Gamma_0+\Gamma_1-W\big) -[\p_x^{m+1},G[\zeta^\delta]]B + [\p_x^{m+1},\p_x\zeta^\delta]\p_xB .
\eeqs
Hence
\beq\label{es-m+1/2-B}
\begin{aligned}
\|\p_x^{m+1} B\|_{H^{\f12}} &\lesssim \|\p_x(\Gamma_0+\Gamma_1-W)\|_{H^{m-\f12}} + \|[\p_x^{m+1},G[\zeta^\delta]]B\|_{H^{-\f12}} \\
&\quad +\|[\p_x^{m+1},\p_x\zeta^\delta]\p_xB\|_{H^{-\f12}}+\Lambda_{m,t}\|B\|_{H^{m+1}}.
\end{aligned}
\eeq
Thanks to \eqref{commutator-DN}, we control
\begin{align*}
\|[\p_x^{m+1},G[\zeta^\delta]]B\|_{H^{-\f12}}\lesssim \|[\p_x^{m+1},G[\zeta^\delta]]B\|_{L^2}\lesssim \Lambda_{m,t}\|B\|_{H^{m+1}}.
\end{align*}
By writing $\zeta^{\delta}=\zeta^a+\zeta,$ we can apply the rough commutator estimates for $\zeta^a$ (that puts always $L_x^{\infty}$ norm on derivatives of $\zeta^a$) and the classical commutator estimates $$\|[\p_x^{\alpha},f]g\|_{L^2}\lesssim \|f\|_{H^{\alpha}}\|g\|_{H^{\alpha-1}}, \qquad (\alpha\geq 2)$$ for $\zeta$ that
\begin{align*}
\|[\p_x^{m+1},\p_x\zeta^\delta]\p_xB\|_{H^{-\f12}}\lesssim \|[\p_x^{m+1},\p_x\zeta^\delta]\p_xB\|_{L^2}\lesssim \Lambda_{m,t}\|B\|_{H^{m+1}}.
\end{align*}
Plugging the above two estimates and \eqref{es-Gamma0}, \eqref{es-Gamma1} into \eqref{es-m+1/2-B} and using \eqref{es-m+1-B}, we find
\beqs
\|B\|_{H^{m+\f32}}\leq \Lambda_{m,t} \,\big(\|\zeta(t)\|_{H^{m+2}}+\|\sqrt{G[0]}\vp(t)\|_{H^{m+\f32}}+\|\sqrt{G[0]}W(t)\|_{H^m}\big).
\eeqs
We thus finish the proof for $B.$

It now remains to prove \eqref{es-Gamma1} for $\Gamma_1.$ For $\sigma=\delta,a$, set $ R^\sigma:=\theta^\sigma-\p_z\phi^\sigma.$ Then $ \Gamma_1^\sigma = (\p_z-\zeta_x^\sigma\p_x)R^\sigma|_{z=\zeta^\sigma},$ and $\Gamma_1=\Gamma_1^{\delta}-\Gamma_1^a.$ By the definition, $R^\sigma$ is harmonic in $\Omega_{\zeta^\sigma}$, satisfying
\begin{equation*}
R^\sigma|_{z=\zeta^\sigma}=0,
\end{equation*}
and, on the bottom,
\beqs
\p_zR^\sigma|_{z=-1} = -\p_z^2\phi^\sigma|_{z=-1} = \p_x^2\phi^\sigma|_{z=-1},
\eeqs
which in general does not vanish. The point, however, is that the non-vanishing Neumann condition at the bottom has only a weak effect on the trace of the solution at the upper boundary. We flatten both domains onto the fixed strip $\cS:=\mR\times[-1,0]$ by the regularizing changes of variables $\mathfrak C^\sigma$ used in \eqref{def-flatten-delta}. Denote by $r^\sigma:=R^\sigma\circ\mathfrak C^\sigma$ the corresponding functions in the strip. Then $r^\sigma$ solves an elliptic problem of the form
\beqs
\Div_{x,z}\big(g^\sigma\nabla_{x,z}r^\sigma\big)=0 \quad\text{in }\cS, \qquad r^\sigma|_{z=0}=0,
\eeqs
with Neumann boundary data on $\{z=-1\}$ depending on $\p_x^2\phi^\sigma|_{z=-1}$. Let $\chi_0\in C^\infty([-1,0])$ be such that
\beqs
\chi_0=1 \quad \text{in } [-1/2, 0],\qquad \chi_0=0 \quad \text{in } [-1,-3/4].
\eeqs
and let $\widetilde r^\sigma:=\chi_0\, r^\sigma.$ Since $\chi_0=1$ near $z=0$, the Neumann trace of $\widetilde r^\sigma$ on $\{z=0\}$ is the same as that of $r^\sigma$. Hence
\beqs
\Gamma_1^\sigma = e_2\cdot g^\sigma\nabla_{x,z}\widetilde r^\sigma|_{z=0}.
\eeqs
Moreover, $\widetilde r^\sigma$ satisfies homogeneous boundary conditions on both $z=0$ and $z=-1$, and
\beqs
\Div_{x,z}\big(g^\sigma\nabla_{x,z}\widetilde r^\sigma\big) = [\Div_{x,z}(g^\sigma\nabla_{x,z}),\chi_0]r^\sigma =:\cF^\sigma .
\eeqs
The source $\cF^\sigma$ is supported in a compact substrip strictly separated from the upper and lower boundaries.

We now estimate
\beqs
\Gamma_1=\Gamma_1^\delta-\Gamma_1^a = e_2\cdot g^\delta\nabla(\widetilde r^\delta-\widetilde r^a)|_{z=0} + e_2\cdot (g^\delta-g^a)\nabla\widetilde r^a|_{z=0}.
\eeqs
The second term is straightforward to control. Indeed, it follows from regularizing flattening that
\begin{equation*}
\|g^\delta-g^a\|_{H^{m+1}(\cS)} \lesssim \Lambda_{m,t} \|\zeta\|_{H^{m+3/2}}.
\end{equation*}
The Schauder estimates for the elliptic equation satisfied by $\widetilde r^a$, together with the smoothness of the approximate solution, yield
\begin{equation*}
\|\nabla\widetilde r^a\|_{W^{m+1,\infty}(\cS)} \leq \Lambda\big(\frac{1}{c_0},\|(\zeta^a,\varphi^a)\|_{W^{m+3,\infty}}\big).
\end{equation*}
Therefore, by the trace inequality
\beq\label{secterm:sec4}
\|e_2\cdot(g^\delta-g^a)\nabla\widetilde r^a|_{z=0}\|_{H^{m+\f12}}\lesssim \|(g^\delta-g^a)\nabla\widetilde r^a\|_{H^{m+1}(\cS)} \lesssim \Lambda_{m,t} \|\zeta\|_{H^{m+3/2}}.
\eeq
We now estimate the first term. Let $\widetilde{q}:=\widetilde r^\delta-\widetilde r^a.$ Then $\widetilde{q}$ vanishes on both boundaries and solves
\beqs
\Div_{x,z}\big(g^\delta\nabla \widetilde q\big) = \cF^\delta-\cF^a - \Div_{x,z}\big((g^\delta-g^a)\nabla\widetilde r^a\big) \quad \text{in } \cS .
\eeqs
By the elliptic estimate with homogeneous boundary conditions and the trace theorem, we have
\beq\label{es-first-sec4}
\begin{aligned}
& \|e_2\cdot g^\delta\nabla \widetilde q|_{z=0}\|_{H^{m+\f12}}\lesssim \| g^\delta\nabla \widetilde q\|_{H^{m+1}(\cS)}\\
&\lesssim
\Big( \|\cF^\delta-\cF^a\|_{H^m(\cS)} + \|(g^\delta-g^a)\nabla\widetilde r^a\|_{H^{m+1}(\cS)} \Big) \Lambda_{m,t}\,.
\end{aligned}
\eeq
Since the sources $\cF^\sigma$ are supported on $\Supp\chi_0'\subset[-\f34,-\f12]$,
\beq\label{diff-cF}
\|\cF^\delta-\cF^a\|_{H^m(\cS)} \lesssim \big(\|\zeta\|_{H^{m+2}}+\|\chi_1 q\|_{H^{m+1}}\big)
\,\Lambda_{m,t} 
\eeq
where $q:= r^\delta- r^a$ and $\chi_1(z)\in C_c^{\infty}((-1,0))$ equals $1$ on $ [-\f34,-\f12].$ Since $q$ solves the elliptic equation
\beqs
\Div(g^\delta\nabla q) = -\Div\big((g^\delta-g^a)\nabla r^a\big).
\eeqs
Applying the interior elliptic estimate we obtain
\beqs
\begin{aligned}
\|\chi_1 q\|_{H^{m+1}(\cS)} &\lesssim
\Lambda_{m,t} \Big( \|\chi_2\, q\|_{H^1(\cS)} + \|(g^\delta-g^a)\nabla r^a\|_{H^m(\cS)} \Big)
\end{aligned}
\eeqs
where $\chi_2\in C_c^{\infty}((-1,0))$ equals $1$ on $[-\f78,-\f14].$ Here we used the standard local estimate saying that the $H^{m+1}$ norm in an interior substrip is controlled by the $H^1$ norm in a slightly larger substrip and by the $H^m$ norm of the divergence source. Noting that
\beqs
e_2\cdot\big(g^\delta\nabla q+
(g^\delta-g^a)\nabla r^a\big)|_{z=-1}
=\p_x^2(\psi^\delta-\psi^a)|_{z=-1},
\eeqs
where $\psi^\sigma=\phi^\sigma\circ\mathfrak C^\sigma$,
we infer from the elliptic estimate and the trace theorem that
\beqs
\begin{aligned}
\|\nabla q\|_{L^2(\cS)}
&\lesssim \Lambda_{m,t}\Big(
\|\nabla(\psi^\delta-\psi^a)\|_{H^1(\cS)}
+\|\zeta\|_{H^{\f32}}\Big)\\
&\lesssim \Lambda_{m,t}\Big(
\|\p_x\vp\|_{H^{\f12}}+\|\zeta\|_{H^{\f32}}\Big).
\end{aligned}
\eeqs
Plugging the above estimates into \eqref{diff-cF}, we obtain that
\beqs
\|\cF^\delta-\cF^a\|_{H^m(\cS)} \lesssim \Lambda_{m,t} \big( \|\zeta\|_{H^{m+2}}+\|\p_x \vp\|_{H^{\f12}} \big).
\eeqs
Combining this estimate with \eqref{es-first-sec4}, \eqref{secterm:sec4}, we find
\beqs
\|\Gamma_1\|_{H^{m+\f12}} \lesssim \Lambda_{m,t} \, \big( \|\zeta\|_{H^{m+2}}+\|\sqrt{G[0]} \vp\|_{H^{m+\f32}} \big) .
\eeqs
The proof of \eqref{es-Gamma1} is thus finished by recalling the definition \eqref{def-Lmt} of $\Lambda_{m,t}$.
\end{proof}

Let us remark that by \eqref{id-pxV} and \eqref{highes-BV},
we have
\beqs
\|W\|_{H^{m+\f12}}
\lesssim \|W\|_{L^2}+\|\sqrt{G[0]}W\|_{H^m}
\lesssim \Lambda_{m,t}E_m.
\eeqs
We also need to control $b:=b^{\delta}-b^a$ in $H^{m+\f12}$ as established in the following lemma.
\begin{lem}\label{lem-high-b}
Assume \eqref{assumption-zetad} holds true. Then for any $t\in[0,T],$ it holds that
\begin{align}\label{highes-b}
\|b(t)\|_{H^{m+1/2}} \lesssim \Lambda_{m,t}\, E_m(t).
\end{align}
\end{lem}
\begin{proof}
Let us recall that $b=b^{\delta}-b^a$ where
\beqs
b^{\sigma}=-\p_zP^{\sigma}|_{z=\zeta^{\sigma}}, \qquad (\sigma=\delta,a).
\eeqs
Moreover, the pressures $P^{\sigma}$ solve
\beqs
\Delta P^{\sigma}=-|\na^2\phi^{\sigma}|^2 \quad \text{in } \Omega_{\zeta^{\sigma}},\qquad P^{\sigma}|_{z=\zeta^{\sigma}}=0, \qquad \p_zP^{\sigma}|_{z=-1}=-\gamma.
\eeqs
We flatten both domains onto the fixed strip $\cS:=\mR\times[-1,0]$ by the regularizing changes of variables $\mathfrak C^\sigma$ used in \eqref{def-flatten-delta}. Denote $Q^{\sigma}=P^{\sigma}\circ \mathfrak C^\sigma.$ Then $Q^{\sigma}$ solves
\begin{align}\label{PDE-Qsigma}
\Div(g^{\sigma}\nabla Q^{\sigma})=-\p_z\rho^{\sigma}|(\na^{\rho^{\sigma}})^2\psi^{\sigma}|^2 \quad \text{in } \cS,\qquad Q^{\sigma}|_{z=0}=0, \qquad \p_z^{\rho^{\sigma}} Q^{\sigma}|_{z=-1}=-\gamma.
\end{align}
where $\p_x^{\rho^{\sigma}}=\p_x-\f{\p_x\rho^{\sigma}}{\p_z\rho^{\sigma}}\p_z, \p_z^{\rho^{\sigma}}=\f{1}{\p_z\rho^{\sigma}}\p_z$ and $\rho^{\sigma} (x,z):=z+(1+z)e^{\epsilon z \langle D_x\rangle}\zeta^{\sigma}, (\epsilon>0).$  

Denote for short $J^{\sigma}=\p_z \rho^{\sigma}|_{z=0}=1+\zeta^{\sigma}+\epsilon\langle D_x \rangle\zeta^{\sigma}.$ By the definition, we find
\begin{align*}
b=\big(\f{1}{\p_z\rho^a}\p_zQ^a-\f{1}{\p_z\rho^{\delta}}\p_z Q^{\delta}\big)\big|_{z=0}=-\f{1}{J^{\delta}}\p_z Q|_{z=0}+\big(\f{1}{J^a}-\f{1}{J^{\delta}}\big)\p_zQ^a|_{z=0}
\end{align*}
where $Q=Q^{\delta}-Q^a.$ We estimate the first term by the trace theorem:
\beqs
\left\| \f1{J^{\delta}}\p_zQ\big|_{z=0} \right\|_{H^{m+\f12}} \lesssim \Lambda\Big(\f1{c_0},\|\zeta^a\|_{W^{m+2,\infty}}+\|\zeta\|_{H^{m+2}}\Big) \|\nabla Q\|_{H^{m+1}(\cS)} .
\eeqs
For the second term, we use the product estimate in $H^{m+\f12}$:
\beqs
\begin{aligned}
&\left\|\left( \f1{J^a}- \f1{J^{\delta}} \right)\p_zQ^a\big|_{z=0} \right\|_{H^{m+\f12}}\lesssim \left\| \f1{J^a}- \f1{J^{\delta}} \right\|_{H^{m+\f12}} \|\p_zQ^a|_{z=0}\|_{W^{m+1,\infty}} .
\end{aligned}
\eeqs
Since
\beqs
\f1{J^a} - \f1{J^{\delta}} = \f{\zeta+\epsilon\langle D_x \rangle\zeta}{J^aJ^{\delta}},
\eeqs
we have
\beqs
\left\| \f1{J^a} - \f1{J^{\delta}} \right\|_{H^{m+\f12}} \leq \Lambda\Big(\f1{c_0},\|\zeta^a\|_{W^{m+2,\infty}}+\|\zeta\|_{H^{m+2}}\Big) \|\zeta\|_{H^{m+\f32}} .
\eeqs
It remains to bound $\p_zQ^a|_{z=0}$ in $W^{m+1,\infty}$. Since $Q^a$ solves the elliptic problem
\beqs
\Div(g^a\nabla Q^a) = -\p_z\rho^a\big|(\na^{\rho^a})^2\psi^a\big|^2 \quad\text{in }\cS, \qquad Q^a|_{z=0}=0, \qquad \p_z^{\rho^a}Q^a|_{z=-1}=-\gamma .
\eeqs
We can apply Lemma \ref{lem-pressure-Winfty} with
\beqs
F^a=-\p_z\rho^a\big|(\na^{\rho^a})^2\psi^a\big|^2, \qquad \psi^a=\phi^a\circ\mathfrak C^a .
\eeqs
The elliptic estimates for the velocity potential and the bounds on the regularizing flattening imply
\beqs
\|g^a\|_{W^{m+2,\infty}(\cS)} + \|F^a\|_{W^{m+1,\infty}(\cS)} \leq \Lambda\Big( \f1{c_0}, \|(\zeta^a,\varphi^a)\|_{W^{m+4,\infty}} \Big).
\eeqs
Finally, by the maximum principle for the pressure equation,
\beqs
\|Q^a\|_{L^\infty(\cS)}\leq \Lambda\Big(\f1{c_0}, \|F^a\|_{L^\infty(\cS)}, \gamma \Big) \leq \Lambda\Big( \f1{c_0}, \|(\zeta^a,\varphi^a)\|_{W^{3,\infty}}\Big).
\eeqs
Combining the last two estimates with \eqref{maximumprinciple}, we find
\beqs
\|\p_zQ^a|_{z=0}\|_{W^{m+1,\infty}} \leq\Lambda\Big( \f1{c_0}, \|(\zeta^a,\varphi^a)\|_{W^{m+4,\infty}}\Big).
\eeqs
Consequently,
\beq\label{es-b-first}
\begin{aligned}
\|b\|_{H^{m+\f12}} &\lesssim \Lambda\Big( \f1{c_0}, \|(\zeta^a,\varphi^a)\|_{W^{m+4,\infty}}, \|\zeta\|_{H^{m+2}}\Big) \Big(\|\nabla Q\|_{H^{m+1}(\cS)} + \|\zeta\|_{H^{m+\f32}}\Big).
\end{aligned}
\eeq
Let $g:=g^\delta-g^a.$ By \eqref{PDE-Qsigma}, $Q$ solves the elliptic equation
\begin{align*}
\Div(g^{\delta}\nabla Q)=-\Div(g \nabla Q^a)-\p_z\rho^{\delta}|(\na^{\rho^{\delta}})^2\psi^{\delta}|^2+\p_z\rho^{a}|(\na^{\rho^{a}})^2\psi^{a}|^2 \quad \text{in } \cS
\end{align*}
with boundary conditions 
$$Q|_{z=0}=0, \qquad \p_z Q|_{z=-1}=\gamma \,\p_z\big(\rho^a-\rho^{\delta}\big)|_{z=-1}=-\gamma\, e^{-\epsilon \langle D_x \rangle}\zeta.$$ 
Then we infer from the elliptic estimates that
\begin{align*}
\|\nabla Q\|_{H^{m+1}(\cS)}\lesssim \big( \|\zeta\|_{H^{m+\f32}}+\|\nabla \psi\|_{H^{m+1}}\big) \Lambda_{m,t}\lesssim E_m(t)\, \Lambda_{m,t},
\end{align*}
where $\psi=\psi^{\delta}-\psi^a.$
Plugging this into \eqref{es-b-first}, we obtain \eqref{highes-b}.
\end{proof}

In the next lemma, we present a $W^{m+1,\infty}$ estimate for the trace of $\p_zQ^a,$ which is needed in the proof of the above lemma.

\begin{lem}\label{lem-pressure-Winfty}
Let $\cS=\mR\times[-1,0]$ and let $Q^a$ solve
\beqs
\Div(g^a\nabla Q^a)=F^a, \quad \text{ in }{\cS} \qquad Q^a|_{z=0}=0,
\eeqs
Assume that $g^a$ is uniformly elliptic, with ellipticity constant bounded from below by $c_0>0$. Then
\beq\label{maximumprinciple}
\|\p_zQ^a|_{z=0}\|_{W^{m+1,\infty}} \leq \Lambda\Big( \f1{c_0}, \|g^a\|_{W^{m+2,\infty}(\cS)} \Big) \Big( \|Q^a\|_{L^\infty(\cS)}+ \|F^a\|_{W^{m+1,\infty}(\cS)} \Big).
\eeq
\end{lem}
\begin{rmk}
Note that one can indeed replace $\|F^a\|_{W^{m+1,\infty}(\cS)}$ by $\|F^a\|_{W^{m+\iota,\infty}(\cS)}$ with any $\iota>0.$ For simplicity, we choose $\iota=1.$
\end{rmk}

\begin{proof}
Let $\chi=\chi(z)\in C^\infty([-1,0])$ be such that
\beqs
\chi=1 \quad \text{near } z=0, \qquad \chi=0 \quad \text{near } z=-1.
\eeqs
Since $\chi=1$ near the upper boundary,
\beqs
\p_zQ^a|_{z=0}=\p_z(\chi Q^a)|_{z=0}.
\eeqs
Moreover, denoting $L^a=\Div(g^a\nabla\cdot),$ then
\beqs
L^a(\chi Q^a) = \chi F^a+[L^a,\chi]Q^a .
\eeqs
We claim that
\beqs
\|[L^a,\chi]Q^a\|_{C^{m,\alpha}(\cS)} \leq \Lambda\Big( \f1{c_0}, \|g^a\|_{C^{m+1,\alpha}} \Big) \Big( \|Q^a\|_{L^\infty} + \|F^a\|_{C^{m-1,\alpha}} \Big),
\eeqs
with the convention that the last term involving $F^a$ is omitted when $m=0$. Indeed,
\beqs
\begin{aligned}
[L^a,\chi]Q^a &= \Div\big(g^a\nabla(\chi Q^a)\big) - \chi\Div(g^a\nabla Q^a) \\
&= \Div\big(g^a Q^a\nabla\chi\big)+ g^a\nabla Q^a\cdot\nabla\chi .
\end{aligned}
\eeqs
Thus $[L^a,\chi]Q^a$ is supported in $\Supp\chi'$, which is strictly separated from both boundaries. Choose $\chi_1=\chi_1(z)\in C^\infty([-1,0])$ such that
\beqs
\chi_1=1 \quad \text{on } \Supp\chi', \qquad \Supp\chi_1\Subset(-1,0).
\eeqs
By the product estimates in Hölder spaces,
\beqs
\|[L^a,\chi]Q^a\|_{C^{m,\alpha}} \leq \Lambda\big( \|g^a\|_{C^{m+1,\alpha}} \big) \|\chi_1 Q^a\|_{C^{m+1,\alpha}} .
\eeqs
Since $\chi_1$ is supported away from boundaries, we apply the interior Schauder estimate (see \cite[Corollary 6.3]{GT-book}) to $L^aQ^a=F^a$ to obtain, for $m\geq 1,$
\beqs
\|\chi_1Q^a\|_{C^{m+1,\alpha}} \leq \Lambda\Big( \f1{c_0}, \|g^a\|_{C^{m,\alpha}} \Big) \Big( \|Q^a\|_{L^\infty} + \|F^a\|_{C^{m-1,\alpha}} \Big).
\eeqs
This proves the commutator estimate.

We now apply the global Schauder estimate \cite[Theorem 6.6]{GT-book} to $\chi Q^a$. Since $\chi Q^a$ vanishes on the boundaries $z=0$ and $z=-1,$ we obtain for any $\alpha\in(0,1),$
\beqs
\begin{aligned}
\|\chi Q^a\|_{C^{m+2,\alpha}(\cS)} &\leq \Lambda\Big( \f1{c_0}, \|g^a\|_{C^{m+1,\alpha}} \Big) \Big( \|\chi Q^a\|_{L^\infty} + \|\chi F^a\|_{C^{m,\alpha}} + \|[L^a,\chi]Q^a\|_{C^{m,\alpha}} \Big).
\end{aligned}
\eeqs
By the preceding commutator estimate,
\beqs
\|\chi Q^a\|_{C^{m+2,\alpha}(\cS)} \leq \Lambda\Big( \f1{c_0}, \|g^a\|_{C^{m+1,\alpha}} \Big) \Big( \|Q^a\|_{L^\infty} + \|F^a\|_{C^{m,\alpha}} \Big).
\eeqs
Taking the trace at $z=0$, we get
\beqs
\begin{aligned}
\|\p_zQ^a|_{z=0}\|_{W^{m+1,\infty}} &= \|\p_z(\chi Q^a)|_{z=0}\|_{W^{m+1,\infty}} \\
&\lesssim \|\chi Q^a\|_{C^{m+2,\alpha}(\cS)} \leq \Lambda\Big( \f1{c_0}, \|g^a\|_{C^{m+1,\alpha}} \Big) \Big( \|Q^a\|_{L^\infty} + \|F^a\|_{C^{m,\alpha}} \Big).
\end{aligned}
\eeqs
Since $W^{s+1,\infty}$  embeds continuously into $C^{s,\alpha}$, this proves \eqref{maximumprinciple}.
\end{proof}

At this point, we present a result concerning the Taylor-sign condition for $b^{\delta}$ which will be used in the next subsection for the energy estimate of $(\eta, W).$
\begin{lem}
Assume \eqref{assumption-zetad} holds true and let the solution be sufficiently smooth. Then there exists $\beta=\beta\big(\gamma,\f{1}{c_0}, \|\zeta^{\delta}\|_{W^{2,\infty}}\big)>0$ such that
\begin{align}\label{taylor-sign-bdelta}
\inf_{x\in\mR} \, b^{\delta}(t,x)\geq \beta, \qquad \forall \, t \in [0,T].
\end{align}
Moreover, for any fixed $\alpha\in(0,\f12)$,
\beq\label{es-ptbinfty}
\begin{aligned}
&\|\pt b^\delta\|_{L^\infty}
+\|b^\delta\|_{W^{1,\infty}}\leq \Lambda\Big(\f1{c_0},
\|\zeta^\delta\|_{C^{3,\alpha}}
+\|\p_x\vp^\delta\|_{C^{2,\alpha}}
+\|(\pt\zeta^\delta,\pt\vp^\delta)\|_{C^{2,\alpha}}\Big).
\end{aligned}
\eeq
\end{lem}

\begin{proof}
Recall that $b^\delta=-\p_zP^\delta|_{z=\zeta^\delta}$ where the pressure $P^\delta$ solves
\beqs
\Delta P^\delta=-|\nabla^2_{x,z}\phi^\delta|^2 \quad\text{in }\Omega_{\zeta^\delta},\qquad P^\delta|_{z=\zeta^\delta}=0,\qquad \p_zP^\delta|_{z=-1}=-\gamma .
\eeqs
We first prove the positivity of $b^\delta$.
Set $K=1+\|\p_x^2\zeta^\delta\|_{L^\infty}$,
$M=1+\|\zeta^\delta\|_{L^\infty}$ and introduce
the barrier function
\beqs
q(x,z)=\f{\gamma}{K}e^{-KM}
\big(e^{K(\zeta^\delta(x)-z)}-1\big).
\eeqs
A direct computation shows that $\Delta q\geq0$,
$q|_{z=\zeta^\delta}=0$ and $\p_z q|_{z=-1}\geq-\gamma$.
Hence, by the maximum principle,
$P^\delta\geq q$ in $\Omega_{\zeta^\delta}$.
Since both functions vanish on the free surface, we obtain
\beqs
b^\delta=-\p_zP^\delta|_{z=\zeta^\delta}
\geq-\p_z q|_{z=\zeta^\delta}
=\gamma e^{-KM}>0,
\eeqs
which is \eqref{taylor-sign-bdelta}.

We now prove the estimate \eqref{es-ptbinfty}. To continue, we flatten the domain by the regularizing map $\mathfrak C^\delta$ (see \eqref{def-flatten-delta}) as in the proof of Lemma \ref{lem-high-b}. Let
\beqs
Q^\delta:=P^\delta\circ\mathfrak C^\delta,\qquad \psi^\delta:=\phi^\delta\circ\mathfrak C^\delta .
\eeqs
Then 
\beq\label{rewriten-bdelta}
b^\delta=-\f1{J^{\delta}}\p_zQ^\delta|_{z=0}
\eeq
and
$Q^\delta$ solves
\beqs
\Div(g^\delta\nabla Q^\delta)=F^\delta=-\p_z\rho^{\delta}\big|(\nabla^{\rho^\delta})^2\psi^\delta\big|^2 \quad\text{in }\cS,\qquad Q^\delta|_{z=0}=0,\qquad \p_z^{\rho^\delta}Q^\delta|_{z=-1}=-\gamma.
\eeqs
Note that $\phi^\delta-\vp^\delta(x)$ satisfies
\beqs
\Delta(\phi^\delta-\vp^\delta(x))=-\p_x^2\vp^\delta,
\eeqs
with homogeneous Dirichlet and Neumann conditions on the
free surface and the bottom, respectively. Hence, by the
maximum principle and Schauder estimates,
\beqs
\|\nabla\psi^\delta\|_{C^{2,\alpha}(\cS)}
\leq \Lambda\Big(\f1{c_0},
\|\zeta^\delta\|_{C^{3,\alpha}}
+\|\p_x\vp^\delta\|_{C^{2,\alpha}}\Big).
\eeqs
Following the similar arguments as in the previous lemma, we find
\beqs
\|\chi Q^\delta\|_{C^{2,\alpha}(\cS)} \leq \Lambda\Big(\f1{c_0},\|g^\delta\|_{C^{1,\alpha}}\Big) \Big(\|Q^\delta\|_{L^\infty}+\|F^\delta\|_{C^{0,\alpha}}\Big)
\eeqs
where $\chi\in C_c^{\infty}((-1,0])$ is a cut-off function that is localized near the upper boundary. By the maximum principle
\beqs
\|Q^\delta\|_{L^\infty} \leq \Lambda\Big(\f1{c_0}, \|\zeta^\delta\|_{L^\infty}, \|F^\delta\|_{L^\infty},\gamma\Big),
\eeqs
and the Schauder estimates for the elliptic equation satisfied by $\psi^\delta$ imply
\beqs
\|g^\delta\|_{C^{1,\alpha}}+\|F^\delta\|_{C^{0,\alpha}} \leq \Lambda\Big(\f1{c_0},\|\zeta^\delta\|_{C^{3,\alpha}}
+\|\p_x\vp^\delta\|_{C^{2,\alpha}}\Big).
\eeqs
Consequently,
\beqs
\|\chi Q^\delta\|_{C^{2,\alpha}} \leq \Lambda\Big(\f1{c_0},\|\zeta^\delta\|_{C^{3,\alpha}}
+\|\p_x\vp^\delta\|_{C^{2,\alpha}}\Big),
\eeqs
and thus
\beqs
\|b^\delta\|_{W^{1,\infty}} \leq \Lambda\Big(\f1{c_0},\|\zeta^\delta\|_{C^{3,\alpha}}
+\|\p_x\vp^\delta\|_{C^{2,\alpha}}\Big).
\eeqs
It remains to estimate $\pt b^\delta$. By \eqref{rewriten-bdelta},
\beqs
\|\pt b^\delta\|_{L^{\infty}} \lesssim c_0^{-2} \|\pt J^{\delta}\|_{L^{\infty}}\|\p_zQ^\delta|_{z=0}\|_{L^{\infty}}+ c_0^{-1} \|\p_z(\pt Q^\delta)|_{z=0}\|_{L^{\infty}}.
\eeqs
Thus it is enough to control $\p_z(\pt Q^\delta)|_{z=0}$ in $L^\infty$. Differentiating the elliptic equation for $Q^\delta$ in time, we find
\beqs
\Div(g^\delta\nabla \pt Q^\delta) = \pt F^\delta-\Div\big((\pt g^\delta)\nabla Q^\delta\big) \quad\text{in }\cS, \qquad \pt Q^\delta|_{z=0}=0.
\eeqs
The bottom boundary condition for $\pt Q^\delta$ is obtained by differentiating $\p_z^{\rho^\delta}Q^\delta|_{z=-1}=-\gamma:$
\begin{align*}
\p_z \pt Q^\delta|_{z=-1}=- \p_z\rho^{\delta}\pt \big(\f{1}{\p_z\rho^{\delta}}\big)|_{z=-1} \p_z Q^\delta|_{z=-1}.
\end{align*}
Following the similar arguments as above, we find
\beqs
\begin{aligned}
\|\chi\pt Q^\delta\|_{C^{2,\alpha}} &\leq \Lambda\Big(\f1{c_0},\|g^\delta\|_{C^{1,\alpha}}\Big) \Big( \|\pt Q^\delta\|_{L^\infty} +\|\pt F^\delta\|_{C^{0,\alpha}} +\|(\pt g^\delta)\nabla Q^\delta\|_{C^{1,\alpha}} +\|\pt\zeta^\delta\|_{C^{1,\alpha}} \Big).
\end{aligned}
\eeqs
The $L^\infty$ norm of $\p_tQ^\delta$ is controlled by the similar maximum principle for the inhomogeneous mixed boundary problem. Moreover,
\beqs
\|\pt g^\delta\|_{C^{1,\alpha}}+\|\pt F^\delta\|_{C^{0,\alpha}} \leq \Lambda\Big(\f1{c_0}, \|\zeta^\delta\|_{C^{3,\alpha}}
+\|\p_x\vp^\delta\|_{C^{2,\alpha}}, \|(\pt\zeta^\delta,\pt\vp^\delta)\|_{C^{2,\alpha}}\Big).
\eeqs
Using also the previous bound for $Q^\delta$, we obtain
\beqs
\|\chi\pt Q^\delta\|_{C^{2,\alpha}} \leq \Lambda\Big(\f1{c_0}, \|\zeta^\delta\|_{C^{3,\alpha}}
+\|\p_x\vp^\delta\|_{C^{2,\alpha}}, \|(\pt\zeta^\delta,\pt\vp^\delta)\|_{C^{2,\alpha}}\Big).
\eeqs
The estimate \eqref{es-ptbinfty} now follows from \eqref{rewriten-bdelta}.
\end{proof}

We are now able to prove the following estimate for the source terms $(F_1, F_2)^t.$ Recall that from \eqref{eq-diff-eta-W}, it holds that
\begin{align*}
F_1&=f_{21}^{\delta}-f_{21}^a+\big(G[\zeta^\delta]-G[\zeta^a]\big)V_2^a -V\p_x\eta^a, \\
F_2&=f_{22}^\delta-f_{22}^a-V\p_xV_2^a -b\,\eta^a\,.
\end{align*}
\begin{prop}\label{prop-tame-F1-F2}
Let $m\geq 2$. Assume \eqref{assumption-zetad} holds true. Then for any $t\in[0,T],$ it holds that
\begin{align*}
\|F_1\|_{H^m} +\|\sqrt{G[0]}F_2\|_{H^m} \leq \Lambda_{m,t} \,E_m(t).
\end{align*}
\end{prop}
\begin{proof}
By the Taylor expansion
\begin{align*}
\big(G[\zeta^\delta]-G[\zeta^a]\big)V_2^a=\int_0^1 D_{\zeta}G[\zeta^a+s\zeta]V_2^a \cdot \zeta \,\d s.
\end{align*}
We can thus apply \eqref{highfrechet-GN} to obtain that, for $\sigma=0,\f12$
\beq\label{diff-DN-a}
\begin{aligned}
\|\big(G[\zeta^\delta]-G[\zeta^a]\big)V_2^a\|_{H^{m+\sigma}}&\lesssim 
\Lambda_{m,t}\|V_2^a\|_{W^{m+2,\infty}}\|\zeta\|_{H^{m+1+\sigma}}\\
&\lesssim \Lambda_{m,t} \|\zeta\|_{H^{m+2}}.
\end{aligned}
\eeq
Moreover, applying \eqref{highes-BV}, \eqref{highes-b}, we bound directly
\begin{align*}
&\|V\p_x\eta^a\|_{H^m}+\|V\p_xV_2^a\|_{H^{m+\f12}}+\|b\,\eta^a\|_{H^{m+\f12}}\\
&\lesssim \big(\|V_2^a\|_{W^{m+2,\infty}}+\|\zeta^a\|_{W^{m+3,\infty}}\big)\big(\|V\|_{H^{m+\f12}}+\|b\|_{H^{m+\f12}}\big)\lesssim \Lambda_{m,t} E_m(t).
\end{align*}
It now remains to control $f_{21}^{\delta}-f_{21}^a$ in $H^{m}$ and $f_{22}^{\delta}-f_{22}^a$ in $H^{m+1/2}.$ Recall that by definition,
\begin{align*}
f_{21}^{\delta}-f_{21}^a&=D_\zeta^2G[\zeta^{\delta}]\vp^{\delta}\cdot(\p_x\zeta^{\delta},\p_x\zeta^{\delta})-D_\zeta^2G[\zeta^{a}]\vp^{a}\cdot(\p_x\zeta^{a},\p_x\zeta^{a})\\
& +2\big(D_\zeta G[\zeta^{\delta}](\p_x\vp^{\delta})\cdot\p_x\zeta^{\delta}-D_\zeta G[\zeta^{a}](\p_x\vp^{a})\cdot\p_x\zeta^{a}\big)-\big( \p_xV^{\delta}\p_x^2\zeta^{\delta}-\p_xV^{a}\p_x^2\zeta^{a}\big);
\end{align*}
\begin{align*}
f_{22}^{\delta}-f_{22}^a=\big(\p_xB^{\delta}G[\zeta^{\delta}]V^{\delta}-\p_xB^{a}G[\zeta^{a}]V^{a}\big) - \big( \p_xV^{\delta}\big(V_2^{\delta}+\p_xB^{\delta}\p_x\zeta^{\delta}\big)-\p_xV^{a}\big(V_2^{a}+\p_xB^{a}\p_x\zeta^{a}\big) \big).
\end{align*}
The last terms in the above two definitions can be dealt with readily, for instance
\begin{align*}
& \| \p_xV^{\delta}\p_x^2\zeta^{\delta}-\p_xV^{a}\p_x^2\zeta^{a}\|_{H^m}\lesssim \|\p_x V \p_x^2\zeta^{\delta}\|_{H^m}+\|\p_x V^a \p_x^2\zeta\|_{H^m}\lesssim \Lambda_{m,t}\,\big(\|V\|_{H^{m+1}}+\|\zeta\|_{H^{m+2}}\big), \\
&\| \p_xV^{\delta} V_2^{\delta}-\p_xV^{a}V_2^{a}\|_{H^{m+\f12}}\lesssim \|\p_x V \,V_2^{\delta}\|_{H^{m+\f12}}+\|\p_x V^a W \|_{H^{m+\f12}}\lesssim \Lambda_{m,t}\,\big(\|V\|_{H^{m+\f32}}+\|W\|_{H^{m+\f12}}\big).
\end{align*}
The estimate \eqref{highes-BV} then leads to the desired estimate. We are left to control the terms that contain Dirichlet-Neumann operators. Let us control the first term in $f_{22}^{\delta}-f_{22}^a,$ the other terms are treated in the same way. We write
\begin{align*}
\p_xB^{\delta}G[\zeta^{\delta}]V^{\delta}-\p_xB^{a}G[\zeta^{a}]V^{a}=\p_x B^{\delta}\big(G[\zeta^{\delta}]V^{\delta}-G[\zeta^{a}]V^{a}\big) +\p_x B \,G[\zeta^{a}]V^{a}. 
\end{align*}
The second one can be bounded directly, by \eqref{highes-BV}
\begin{align*}
\| \p_x B \,G[\zeta^{a}]V^{a}\|_{H^{m+\f12}}\lesssim \|\p_x B\|_{H^{m+\f12}} \| G[\zeta^{a}]V^{a}\|_{W^{m+1,\infty}} \lesssim \Lambda_{m,t} E_m(t).
\end{align*}
For the remaining part, we write further
\begin{align*}
G[\zeta^{\delta}]V^{\delta}-G[\zeta^{a}]V^{a} =(G[\zeta^{\delta}]-G[\zeta^{a}])V^{a}+G[\zeta^{\delta}]V
\end{align*}
and bound
\begin{align*}
&\|\p_x B^{\delta}\big(G[\zeta^{\delta}]V^{\delta}-G[\zeta^{a}]V^{a}\big) \|_{H^{m+\f12}}\\
&\lesssim \big(\|B\|_{H^{m+\f32}}+\|B^a\|_{W^{m+2,\infty}}\big) \big( \|(G[\zeta^{\delta}]-G[\zeta^{a}])V^{a}\|_{H^{m+\f12}}+ \|G[\zeta^{\delta}]V\|_{H^{m+\f12}}\big)\\
&\lesssim \Lambda_{m,t} E_m(t).
\end{align*}
where in the last inequality, we have used \eqref{highes-BV}, \eqref{diff-DN-a}, \eqref{highorder-GN}.

\end{proof}

\subsubsection{Energy estimate for $\eta,W$}
In this section, we derive the a priori energy estimate for $\eta, W$ defined in \eqref{def-eta-W}.

\begin{prop}\label{prop-es-etaW}
Assume \eqref{assumption-zetad} holds. Then for any $t\in [0,T],$
\begin{align*}
\|(\eta, W)(t)\|_{X^m}\lesssim \overline{\Lambda}_{m,T}\int_0^t  \big(E_m(\tau)+\|R^a(\tau)\|_{X^{m+\f52}} \big) \d \tau.
\end{align*}
where $\overline{\Lambda}_{m,T}$ is defined in \eqref{def-TLmt}.
\end{prop}

Before presenting the proof, we derive the equations for the differentiated unknowns and estimate the resulting commutators. Applying $\p_x^\alpha$ $(0\leq \alpha\leq m)$ to \eqref{eq-diff-eta-W}, we get, by denoting $(\eta^{\alpha}, W^{\alpha})=(\p_x^{\alpha}\eta, \p_x^{\alpha}W),$
\begin{align}\label{eq-diff-alpha-eta-W}
\left\{
\begin{aligned}
D_t^\delta\eta^{\alpha}-G[\zeta^\delta] W^{\alpha} &=\p_x^\alpha F_1 -[\p_x^\alpha,V^\delta]\p_x\eta +[\p_x^\alpha,G[\zeta^\delta]]W -\p_x^\alpha \cR_1^a \\
&:=\p_x^\alpha F_1+\mathcal{C}_{\eta}^{\alpha} -\p_x^\alpha \cR_1^a\,, \\
D_t^\delta W^\alpha +b^\delta\eta^\alpha &=\p_x^\alpha F_2 -[\p_x^\alpha,V^\delta]\p_xW -[\p_x^\alpha,b^\delta]\eta -\p_x^\alpha \cR_2^a \\
&:=\p_x^\alpha F_2+ \mathcal{C}_{W}^\alpha -\p_x^\alpha \cR_2^a .
\end{aligned}
\right.
\end{align}
Here and below the symbols $\mathcal{C}_{\eta}^\alpha, \mathcal{C}_{W}^\alpha$ denote commutator terms.

We first gather some useful estimates on the commutators.
\begin{lem}\label{lem-commutator}
Let $V:=V^{\delta}-V^a,\, b:=b^{\delta}-b^a.$ It holds that
\begin{align*}
&\sum_{0\leq \alpha\leq m} \bigg(\|\mathcal{C}_{\eta}^\alpha\|_{L^2(\mR)}+ \|\sqrt{G[0]}\mathcal{C}_{W}^\alpha\|_{L^2(\mR)}\bigg)\lesssim \Lambda_{m,t}\|(\eta, W)\|_{X^m}.
\end{align*}
\end{lem}
\begin{proof}
On the one hand, we use the rough commutator estimates
\begin{align}\label{commutatorineq-rough}
\|[\p_x^{\alpha}, f]h\|_{H^{\sigma}}\lesssim \|f\|_{W^{\alpha+[\sigma+\f12],\infty}}\|h\|_{H^{\alpha-1+\sigma}}, \qquad \,( 1\leq \alpha\leq m, \sigma= 0, 1/2)
\end{align}
to obtain
\begin{align*}
&\|[\p_x^{\alpha}, V^a]\p_x\eta\|_{L^2}\lesssim \|V^a\|_{W^{m+1,\infty}}\|\eta\|_{H^m};\\
&\|[\p_x^{\alpha}, V^a]\p_xW\|_{H^\f12}\lesssim \|V^a\|_{W^{m+1,\infty}} \|\p_x W\|_{H^{m-\f12}};\\
&\|[\p_x^{\alpha}, b^{a}] \eta \|_{H^\f12}\lesssim \|b^a\|_{W^{m+1,\infty}} \|\eta\|_{H^{m-\f12}}.
\end{align*}
On the other hand, we apply the commutator estimate \footnote{\, For its proof, one can apply the one-dimensional Sobolev product law: $\|uv\|_{H^s}\lesssim \|u\|_{H^{s_1}}\|v\|_{H^{s_2}}$ with $s=0,\f12$, $s_1+ s_2> s+\f12, s_1\geq s, s_2\geq s.$ }
\begin{align}\label{commutatorineq-tame}
\|[\p_x^{\alpha}, f]h\|_{H^{\sigma}}\lesssim \|\p_x f\|_{H^{m-\f12}}\|h\|_{H^{m-1+\sigma}}, \qquad \,( 1\leq \alpha\leq m, \sigma= 0, 1/2)
\end{align}
to find
\begin{align*}
\|[\p_x^{\alpha}, V]\p_x\eta\|_{L^2} +\|[\p_x^{\alpha}, V]\p_xW\|_{H^\f12} +\|[\p_x^{\alpha}, b] \eta \|_{H^\f12}\lesssim \|(V, b)\|_{H^{m+\f12}}\|(\eta, W)\|_{X^m}.
\end{align*}
It now remains to bound the term $[\p_x^\alpha,G[\zeta^\delta]]W$ in $L^2.$ For this we apply \eqref{commutator-DN} to get
\begin{align*}
\|[\p_x^\alpha,G[\zeta^\delta]]W\|_{L^2}
\lesssim \Lambda_{m,t}
\|\sqrt{G[0]}W\|_{H^{m-\f12}}.
\end{align*}
\end{proof}

\begin{proof}[Proof of Proposition \ref{prop-es-etaW}]
Taking the $L^2$-inner product of \eqref{eq-diff-alpha-eta-W} with $\big(b^\delta \eta^{\alpha},\; G[\zeta^\delta]W^{\alpha}\big),$ we obtain
\beqs
\begin{aligned}
&\f12\f{\d}{\d t}\int_\mR b^\delta |\eta^{\alpha}|^2 +G[\zeta^\delta]W^{\alpha}\,W^{\alpha}\,\d x \\
&=\f12\int_\mR \Big((\p_t-\p_x)b^\delta+ \p_x(V^\delta b^\delta)\Big)|\eta^{\alpha}|^2\,\d x
+\f12\int_\mR \Big(D_\zeta G[\zeta^\delta]W^{\alpha} \cdot \p_t\zeta^\delta\Big) W^{\alpha}\,\d x \\
&\quad +\int_\mR G[\zeta^\delta]W^{\alpha}\, (1-V^\delta)\p_x W^{\alpha} \,\d x \\
&\quad +\int_\mR
\big(\p_x^\alpha F_1+ 
\mathcal{C}_{\eta}^\alpha -\p_x^\alpha \cR_1^a\big)b^\delta\eta^{\alpha}+\big(\p_x^\alpha F_2+ 
\mathcal{C}_{W}^\alpha -\p_x^\alpha \cR_2^a\big)G[\zeta^\delta]W^{\alpha}\,\d x \\
&:=\mathcal{I}_1^{\alpha}+\mathcal{I}_2^{\alpha}+\mathcal{I}_3^{\alpha}+\mathcal{I}_4^{\alpha}\,.
\end{aligned}
\eeqs
The first term can be controlled easily by
\begin{align*}
\mathcal{I}_1^{\alpha}&\lesssim 
\Lambda\Big(
\|\pt b^\delta\|_{L^\infty}+\|(b^\delta,V^\delta)\|_{W^{1,\infty}}
\Big)\|\eta^{\alpha}\|_{L^2}^2. 
\end{align*}
Thanks to \eqref{Frechet-zeroorder}, the second term $\mathcal{I}_2$ satisfies
\begin{align*}
\mathcal{I}_2^{\alpha} &\lesssim \|\sqrt{G[0]} W^{\alpha}\|_{L^2} \big\|\sqrt{G[0]}^{-1} \Big(D_\zeta G[\zeta^\delta]W^{\alpha} \cdot \p_t\zeta^\delta\Big) \big\|_{L^2} \\
&\lesssim \Lambda \big(\|\zeta^{\delta}\|_{W^{1,\infty}}\big)\|\p_t\zeta^\delta\|_{W^{1,\infty}} \|\sqrt{G[0]} W^{\alpha}\|_{L^2}^2.
\end{align*}
Applying Lemma \ref{lem-transport} with $u=W^{\alpha}, v=1-V^{\delta},$ we control the next term $\mathcal{I}_3$ by
\begin{align*}
\mathcal{I}_3^{\alpha} \lesssim \Lambda\Big(\f1{c_0},\|\zeta^\delta\|_{W^{2,\infty}}\Big)(1+\|V^{\delta}\|_{W^{1,\infty}}) \|\sqrt{G[0]}W^{\alpha}\|_{L^2(\mR)}^2.
\end{align*}
Finally, using \eqref{equiv-norm}, the last term $\mathcal{I}_4$ can be bounded by
\begin{align*}
\mathcal{I}_4^{\alpha}\lesssim (1+\|b^{\delta}\|_{L^{\infty}}) \|(\eta^{\alpha}, W^{\alpha})\|_{X^0}\big(\|F\|_{X^{\alpha}}+\|\cR^a\|_{X^{\alpha}}+\|(\mathcal{C}_{\eta}^\alpha,\mathcal{C}_{W}^\alpha)\|_{X^0} \big).
\end{align*}
Moreover, from the equation satisfied by $U^\delta$,
we infer that
\beqs
\begin{aligned}
\|(\pt\zeta^\delta,\pt\vp^\delta)\|_{C^{2,\alpha}}
&\lesssim \Lambda\Big(\f1{c_0},
\|\zeta^\delta\|_{C^{3,\alpha}}
+\|\p_x\vp^\delta\|_{C^{2,\alpha}}\Big)\lesssim \Lambda_{m,t},
\end{aligned}
\eeqs
where the last inequality follows from Sobolev embeddings
and Remark~\ref{rmk-norm}.
Thanks to \eqref{es-ptbinfty}, it holds that
\begin{align*}
\|\pt b^{\delta}\|_{L^{\infty}}+\|b^{\delta}\|_{W^{1,\infty}}\lesssim \Lambda_{m,t} . 
\end{align*}
Combining the previous estimates together and applying Lemma \ref{lem-commutator} we then find that
\begin{align*}
& \f{\d}{\d t} \sum_{\alpha=0}^m \int_\mR b^\delta |\eta^{\alpha}|^2
+G[\zeta^\delta]W^{\alpha}\,W^{\alpha}\,\d x 
\\
& 
\lesssim \Lambda_{m,t} \|(\eta, W)(t)\|_{X^m}\big( 
E_m(t)+\|\cR^a(t)\|_{X^{m}}\big).
\end{align*}
Thanks to Proposition \ref{prop-tame-F1-F2}, we find by integrating in time that
\begin{align*} 
\sum_{\alpha=0}^m \int_\mR b^\delta |\eta^{\alpha}|^2 +G[\zeta^\delta]W^{\alpha}\,W^{\alpha}\,\d x \lesssim \int_0^t \Lambda_{m,\tau} \|(\eta, W) (\tau)\|_{X^m} \, \big(E_m(\tau) +\|R^a(\tau)\|_{X^{m+\f52}} \big) \d \tau.
\end{align*}
Note that by the definition \eqref{def-cRa}, Proposition
\ref{prop-GN-remainder}, it holds that
\begin{align*}
\|\cR^a(t)\|_{X^{m}}\lesssim 
\Lambda_{m,t}\|R^a\|_{X^{m+\f52}}.
\end{align*}
Using the Taylor sign \eqref{taylor-sign-bdelta} and the equivalence \eqref{equiv-norm}, the desired estimate follows.
\end{proof}

\subsubsection{Lower order estimate}
In view of Proposition \ref{prop-es-etaW}, to finish the proof of Theorem \ref{thm-apriori-remainder}, it suffices to control $(\zeta,\vp)=(\zeta^{\delta},\vp^{\delta})-(\zeta^{a},\vp^{a})$ in a lower order norm $X^0.$ A straightforward computation shows that $(\zeta,\vp)^t$ solves
\begin{align*}
\left\{ \begin{array}{l} ( \pt -\p_x)\zeta -G[0]\vp=f_{01}-R_1^a, \\[5pt]
( \pt -\p_x)\vp+\gamma\,\zeta =f_{02}-R_2^a.
\end{array}
\right.
\end{align*}
where
\begin{align*}
f_{01}&=\big(G[\zeta^{\delta}]-G[\zeta^a]\big) \vp^a+\big(G[\zeta^{\delta}]-G[0]\big)\vp, \\
f_{02} &= \f12 \big( (1+(\p_x\zeta^{\delta})^2)(B^{\delta})^2- (1+(\p_x\zeta^{a})^2)(B^{a})^2+(\p_x\vp^a)^2-(\p_x\vp^{\delta})^2\big).
\end{align*}
Taking the $L^2$ inner product of the above equation with $(\gamma\zeta, G[0]\vp)^t$ we find
\begin{align*}
\f{\pt}{2} \int_{\mR} \gamma\,\zeta^2 + |\sqrt{G[0]}\vp |^2\, \d x=\int_{\mR} \gamma \zeta \big(f_{01}-R_1^a\big)+ \sqrt{G[0]}\vp\, \sqrt{G[0]} \big(f_{02}-R_2^a\big)\, \d x.
\end{align*}
Integrating in time, we obtain
\begin{align*}
\|(\zeta,\vp)(t)\|_{X^0}\lesssim \int_0^t \|(f_{01},f_{02})(\tau)\|_{X^0}+\|R^a(\tau)\|_{X^0}\, \d\tau.
\end{align*}
Using Proposition \ref{prop-GN-remainder} and Lemma \ref{lem-BV}, one readily checks, under the assumption \eqref{assumption-zetad},
\begin{align*}
\|(f_{01},f_{02})(\tau)\|_{X^0}\lesssim \Lambda_{m,\tau} \big( \|\zeta(\tau)\|_{H^2}+\|\p_x\vp(\tau)\|_{H^1}\big).
\end{align*}
In view of Remark \ref{rmk-norm},
\begin{align*}
\|(\zeta,\vp)(t)\|_{X^0}\lesssim \int_0^t \Lambda_{m,\tau} E_m(\tau)+\|R^a(\tau)\|_{X^0}\, \d\tau.
\end{align*}
Together with Proposition \ref{prop-es-etaW}, this proves Theorem \ref{thm-apriori-remainder}.

\subsection{Local well-posedness of the remainder}\label{subsec-localposedness}
Based on the a priori estimates established in Theorem \ref{thm-apriori-remainder}, we prove in this
subsection the existence of the remainder in a suitable Sobolev space up to the instability time
$T_{\delta,\theta}$, where $T_{\delta,\theta}$ and
$\Theta_\delta$ are defined in \eqref{Tdelta}. Here $\theta>0$ is chosen sufficiently small, independently of $\delta$.
\begin{thm}\label{thm-remainder}
Let $m\geq3$ and let $\underline U=(\underline{\zeta},\underline{\vp})$ satisfy
\begin{align*}
\inf_{x\in\mR}\,(1+\underline{\zeta}(x))\geq 10\, c_0>0.
\end{align*}
There exists $N_0\geq1$  such that, for any  $N\geq N_0$, there exist 
$\theta_0=\theta_0(N)>0,\delta_0=\delta_0(N)>0,$ such that for any
    $\theta\in (0,\theta_0], \delta\in (0,\min\{\theta/2,\delta_0\}],$ the approximate solution $U^a:=\underline U+\sum_{j=1}^N\delta^jU_j$ constructed in Proposition \ref{prop-approx} solves \eqref{eq-approx}--the water-wave equation up to error $R^a,$ with the properties
\begin{align}\label{property-Ra}
\inf_{x\in\mR}\,(1+\zeta^a(t, x))\geq 8 c_0>0, \qquad \|R^a(t)\|_{X^{m+\f52}}\lesssim \big(\Theta_\delta(t)\big)^{N+1}, \qquad \forall \, t\in [0, T_{\delta,\theta}] .
\end{align}
Then the remainder equation
\beq\label{remaindereq-1}
\p_tU=\cF(U^a+U)-\cF(U^a)-R^a,\qquad U|_{t=0}=0
\eeq
admits a unique solution on $[0,T_{\delta,\theta}]$. Moreover, there is a constant $C_N>0$ independent of $\delta$ and $\theta,$ such that
\beq\label{keyes-remainder}
E_m(t)\leq C_N \big(\Theta_\delta(t)\big)^{N+1}\leq C_N \theta^{N+1}, \qquad \forall \, t\in [0, T_{\delta,\theta}] .
\eeq
In particular, the exact solution $U^\delta:=U^a+U$ satisfies, for all $0\leq t\leq T_{\delta,\theta}$,
\beqs
\inf_{x\in\mR}(1+\zeta^\delta(t,x))\geq 4 c_0\,.
\eeqs
\end{thm}

\begin{proof}
We argue by a bootstrap and continuation argument. Note that by the construction of the approximate solution, after
decreasing $\theta_0(N)$ if necessary, we have
\beqs
\sup_{0\leq t\leq T_{\delta,\theta}}
\|U^a(t)\|_{W^{m+4,\infty}}
\leq 1+\|\underline U\|_{W^{m+4,\infty}}.
\eeqs

The existence of the solution for the remainder equation follows from the standard parabolic regularization argument. For $\eps>0$, consider the regularized equation
\beq\label{regularized}
\p_tU^\eps=\cF(U^a+U^\eps)-\cF(U^a)-R^a+\eps\p_x^2U^\eps, \qquad U^\eps|_{t=0}=0.
\eeq
For fixed $\eps>0$, this is a quasilinear parabolic problem. Hence, by a standard fixed-point argument, it admits a smooth solution on a time interval $[0,T_\eps]$. 
To establish existence for $\eps=0$, it suffices to derive the energy estimate for \eqref{regularized} uniformly with respect to $\eps$ and then pass to the limit as $\eps$ tends to zero.
For simplicity, we omit the superscript $\eps$ on the remainder and still denote by $U^\delta=U^a+U$ the total solution.
We use the same definition as in 
\eqref{def-bsigma}. It then holds that
\beqs
\gamma+D_t^{\delta} B^{\delta}
=b^{\delta}+\eps DB[U^\delta]\p_x^2U.
\eeqs
Thus, the regularization adds to the right-hand sides of
\eqref{eq-diff-eta-W} the terms $\eps\p_x^2\eta$ and
$\eps(\p_x^2W+\cH)$, respectively, where
\beqs
\cH=\p_x^4\vp-B^\delta\p_x^4\zeta
-\p_x^2W-\eta^\delta DB[U^\delta]\p_x^2U.
\eeqs
Recalling that $W=\p_x^2\vp-B^\delta\eta-B\eta^a$ and using
\beqs
\p_x^2B^\delta=DB[U^\delta]\p_x^2U^\delta
+D^2B[U^\delta](\p_xU^\delta,\p_xU^\delta),
\eeqs
we rewrite $\cH$ as
\beqs
\begin{aligned}
\cH={}&2\p_xB^\delta\p_x\eta+A\eta
+2\p_xB\p_x\eta^a+B\p_x^2\eta^a
+(A-\p_x^2B^a)\eta^a,
\end{aligned}
\eeqs
where
\beqs
A:=DB[U^\delta]\p_x^2U^a
+D^2B[U^\delta](\p_xU^\delta,\p_xU^\delta).
\eeqs
By the definition of $B[U]$, the estimates of Proposition
\ref{prop-GN-remainder} and the remark following its proof,
together with Taylor's formula, we have
\beqs
\|A-\p_x^2B^a\|_{H^m}\lesssim
\Lambda_{m,t}\big(\|\zeta\|_{H^{m+2}}
+\|\sqrt{G[0]}\vp\|_{H^{m+\f32}}\big).
\eeqs
Therefore, by \eqref{highes-BV} and Remark~\ref{rmk-norm},
\beqs
\|\cH\|_{H^m}
\lesssim\Lambda_{m,t}(E_m+\|\p_x\eta\|_{H^m}).
\eeqs
Denote for short
\beqs
D_m^2:=\|\p_x\eta\|_{H^m}^2
+\|\sqrt{G[0]}\p_xW\|_{H^m}^2.
\eeqs
By \eqref{highorder-GN} and interpolation, we have
\beqs
\|G[\zeta^\delta]W^\alpha\|_{L^2}
\lesssim\Lambda_{m,t}
\|\sqrt{G[0]}W^\alpha\|_{H^{\f12}}
\lesssim\Lambda_{m,t}E_m^{\f12}(E_m+D_m)^{\f12}.
\eeqs
Thus, for any $\nu>0$, the additional source term satisfies
\beqs
\begin{aligned}
\eps\sum_{\alpha=0}^m
\big|\langle\p_x^\alpha\cH,
G[\zeta^\delta]W^\alpha\rangle\big|
&\lesssim\eps\Lambda_{m,t}
E_m^{\f12}(E_m+D_m)^{\f32}\leq \nu\eps D_m^2
+C_\nu\eps\Lambda_{m,t}E_m^2.
\end{aligned}
\eeqs
On the other hand, integrating by parts and using
\eqref{taylor-sign-bdelta}, \eqref{equiv-norm} and
\eqref{Frechet-zeroorder} to control the commutator
$[\p_x,G[\zeta^\delta]]W^\alpha
=D_\zeta G[\zeta^\delta]W^\alpha\cdot\p_x\zeta^\delta$,
we obtain, for some $c>0$,
\beqs
\begin{aligned}
&\eps\sum_{\alpha=0}^m
\Big(\langle b^\delta\eta^\alpha,\p_x^2\eta^\alpha\rangle
+\langle G[\zeta^\delta]W^\alpha,\p_x^2W^\alpha\rangle\Big)\leq -c\eps D_m^2+\eps\Lambda_{m,t}E_m^2.
\end{aligned}
\eeqs
Moreover, for $m\geq3$, the estimate \eqref{es-ptbinfty}
remains uniform with respect to $\eps\in(0,1]$, since
\beqs
\eps\|\p_x^2U\|_{H^3}
\lesssim\|\zeta\|_{H^{m+2}}
+\|\sqrt{G[0]}\vp\|_{H^{m+\f32}}
\lesssim\Lambda_{m,t}E_m.
\eeqs
 Thus, taking $\nu$ sufficiently small and recovering the superscript $\eps$, we obtain, uniformly in $\eps$,
\beqs
\begin{aligned}
&E_m^\eps(t)^2+c\eps\int_0^t D_m^\eps(\tau)^2\,\d\tau\lesssim\int_0^t
\Lambda\Big(\f1{c_0},\|U^a(\tau)\|_{W^{m+4,\infty}}
+E_m^\eps(\tau)\Big)
\big(E_m^\eps(\tau)+\|R^a(\tau)\|_{X^{m+\f52}}\big)
E_m^\eps(\tau)\,\d\tau.
\end{aligned}
\eeqs
By the standard continuity argument, there exist $T_*\in (0,T_{\delta,\theta}]$ and $C_*>0$, both independent of $\eps$, such that
\beqs
\sup_{0\leq t\leq T_*}E_m^\eps(t)\leq C_* .
\eeqs
The equation provides a uniform bound for $\p_tU^\eps$ in a lower Sobolev space. Hence, by compactness arguments one obtains a limit $U$ such that, up to a subsequence, $U^\eps$ converges to $U$ strongly in lower-order local Sobolev spaces. This allows us to pass to the limit in the equation and find that $U$ solves the remainder equation \eqref{remaindereq-1} in $[0,T_{*}].$

We now prove that the solution exists on $[0,T_{\delta,\theta}]$ and that \eqref{keyes-remainder} holds. Let $T^*\in(0, T_{\delta,\theta}]$ be the maximal time on which the solution exists and the following bootstrap assumptions hold:
\beqs
E_m(t)\leq \theta^{N},\qquad \inf_{x\in\mR}\,(1+\zeta^\delta(t,x))\geq 2c_0,\qquad
\qquad 0\leq t<T^* .
\eeqs
Under these assumptions, the a priori estimate of Theorem \ref{thm-apriori-remainder} applies on $[0,T^*)$. Since $U^a$ is bounded in $W^{m+4,\infty}$ and $E_m(t)\leq \theta^{N}$, the coefficient in the energy estimate is bounded by a constant $C$ independent of $\delta,\theta,N$. Hence
\beqs
E_m(t)\leq C \int_0^t e^{C(t-\tau)}\|R^a(\tau)\|_{X^{m+\f52}}\,\d\tau, \qquad 0\leq t<T^* .
\eeqs
Using \eqref{property-Ra}, we obtain
\beqs
\begin{aligned}
E_m(t) &\leq \tilde{C}\int_0^t e^{C(t-\tau)} \delta^{N+1}\f{e^{(N+1)\mu_0\tau}}{(1+\tau)^{(N+1)/2l}}\,\d\tau \\
&\leq C_N\delta^{N+1}\f{e^{(N+1)\mu_0t}}{(1+t)^{(N+1)/2l}} = C_N\big(\Theta_\delta(t)\big)^{N+1},
\end{aligned}
\eeqs
provided $N$ is chosen sufficiently large so that $(N+1)\mu_0>C$. Therefore, for $0\leq t<T^*$,
\beqs
E_m(t)\leq C_N\theta^{N+1}.
\eeqs
Choosing $\theta$ sufficiently small, we obtain the improved estimate
\beqs
E_m(t)\leq \f12\theta^N,\qquad 0\leq t<T^* .
\eeqs
It remains to improve the geometric assumptions. By the definition of the energy $E_m(t)$ and Sobolev embedding
\beqs
\|\zeta(t)\|_{W^{2,\infty}}\leq C E_m(t)
\leq C \theta^N . 
\eeqs
Hence, after decreasing $\theta$ if necessary,
\beqs
\begin{aligned}
\inf_{x\in\mR}(1+\zeta^\delta(t,x)) &\geq \inf_{x\in\mR}(1+\zeta^a(t,x))-\|\zeta(t)\|_{L^\infty} \\
&\geq 8 c_0-C_N\theta^{N+1}\geq 4c_0 .
\end{aligned}
\eeqs
Therefore all bootstrap assumptions are improved on $[0,T^*)$.

By the usual continuation argument, the solution cannot stop before $T_{\delta,\theta}$. Hence $T^*=T_{\delta,\theta}$. The estimate $E_m(t)\leq C_N\big(\Theta_\delta(t)\big)^{N+1}$ on $[0,T_{\delta,\theta}]$ follows from the previous argument. 
Uniqueness follows by applying the same energy estimate
at a sufficiently low regularity level to the difference
of two solutions, which satisfies a system of the same quasilinear structure with zero initial data and zero source terms.
This proves the theorem.
\end{proof}

\section{Proof of the nonlinear instability}

In this section, we prove Theorem \ref{thm-nonlinear}.

\begin{proof}[Proof of Theorem \ref{thm-nonlinear}]
Let $\theta\in(0,\theta_0)$ be sufficiently small, where $\theta_0$ is given by Theorem \ref{thm-remainder}, and let $T:=T_{\delta,\theta}$ be defined by \eqref{Tdelta}. Write
\beqs
U^\delta=U^a+U, \qquad U^a=\underline U+\sum_{j=1}^N\delta^jU_j,
\eeqs
where $U^a$ is given by Proposition \ref{prop-approx} and $U$ by Theorem \ref{thm-remainder}. At $t=T$,
\beqs
U^\delta(T)=\underline U+\delta U_1(T)+\cE^\delta(T), \qquad \cE^\delta(T):=\sum_{j=2}^N\delta^jU_j(T)+U(T).
\eeqs
By \eqref{es-Uj}, \eqref{keyes-remainder}, and the definition of $T$,
\beqs
\|\cE^\delta(T)\|_{X^0}\lesssim\theta^2.
\eeqs
We first establish a coercivity estimate for the leading unstable packet relative to the translation direction. For $\xi\in[-\kappa/2,\kappa/2]$, let $X_\xi^0$ denote the natural Bloch fiber of $X^0$; at $\xi=0$, the potential component is understood modulo constants. Thus
\beqs
\|f\|_{X^0}^2\simeq \int_{-\kappa/2}^{\kappa/2} \|(\cB f)(\xi,\cdot)\|_{X_\xi^0}^2\,\d\xi.
\eeqs
Recall that $U_1$ is constructed from the eigenfunction branch $\tilde q(\xi,\cdot)$ in \eqref{def-U1}. Define 
\beqs
\mathfrak{c}(\xi):=\inf_{z\in\mC} \left( \|\tilde q(\xi,\cdot)+z\p_x\underline U\|_{X_\xi^0}^2 +|\xi|^2|z|^2 \right).
\eeqs
We have $\mathfrak{c}(\xi_0)>0$. Indeed, if $\xi_0\neq0$, the contrary would force first $z=0$ and then $\tilde q(\xi_0,\cdot)=0$. If $\xi_0=0$, it would imply
\beqs
\tilde q(0,\cdot)\in \Span\{\p_x\underline U,(0,1)^t\},
\eeqs
where $(0,1)^t$ is the constant-potential gauge mode. Both vectors on the right belong to the kernel of $\cL_0$, by translation and gauge invariance, whereas
\beqs
\cL_0\tilde q(0,\cdot)=\lambda_0\tilde q(0,\cdot), \qquad \Re\lambda_0=\mu_0>0,
\eeqs
which is impossible. Hence, by continuity, and taking $\iota$ smaller in the definition of
$I_{\xi_0}$ if necessary, there exists $c_*>0$ such that the following
estimate holds:
\beqs
\|a\tilde q(\xi,\cdot)+b\p_x\underline U\|_{X_\xi^0}^2 +|\xi|^2|b|^2\geq c_*|a|^2, \qquad \xi\in I_{\xi_0},\quad a,b\in\mC.
\eeqs
Consequently, for every $\psi\in L^2(\mR)$ with $\Supp\widehat\psi\subset[-\kappa/2,\kappa/2]$, it follows from the Bloch--Plancherel identity that
\beqs
\|\delta U_1(t)+\psi\p_x\underline U\|_{X^0}^2 +\|\p_x\psi\|_{L^2}^2 \gtrsim \delta^2\int_{I_{\xi_0}}e^{2\Re\lambda(\xi)t}\,\d\xi \gtrsim \delta^2\f{e^{2\mu_0t}}{(1+t)^{1/l}}.
\eeqs
In particular,
\beqs
\|\delta U_1(T)+\psi\p_x\underline U\|_{X^0} +\|\p_x\psi\|_{L^2}\geq c_1\theta
\eeqs
for some $c_1>0$ independent of $\delta$.

We next record the estimates needed to compare the linearized phase shift with the nonlinear composition. Let $\psi$ be admissible in \eqref{space-modulatednorm} and assume
\beqs
\underline U-\underline U\circ(\Id-\psi)\in X^0, \qquad \|\p_x\psi\|_{L^1}\leq\eta,
\eeqs
with $\eta>0$ sufficiently small. Since $\p_x\psi\in L^1$, the limits $\psi_\pm$ exist. The first component of $\underline U-\underline U\circ(\Id-\psi)$ belongs to $L^2$, and therefore $\psi_\pm$ are periods of $\underline{\zeta}$. Since $|\psi_+-\psi_-|\leq\|\p_x\psi\|_{L^1}$, after decreasing $\eta$ we have $\psi_+=\psi_-$. Any period $p$ of $\underline{\zeta}$ is also a period of $\underline{\vp}$: by the steady kinematic equation, $G[\underline{\zeta}](\underline{\vp}(\cdot+p)-\underline{\vp})=0$, so that the difference, which is $\ell$-periodic and has zero mean, vanishes. Subtracting this common period, which does not change $\underline U\circ(\Id-\psi)$, we may assume
\beqs
\psi_\pm=0, \qquad \|\psi\|_{L^\infty}\leq\|\p_x\psi\|_{L^1}.
\eeqs
Since $\underline{\zeta}$ is nonconstant and periodic, there exists $C>0$ such that
\beqs
\|f\|_{L^2}^2\leq C\left( \|\p_xf\|_{L^2}^2+\|(\p_x\underline{\zeta})f\|_{L^2}^2 \right).
\eeqs
This follows by applying the corresponding estimate on each period interval; for a function not known a priori to be in $L^2$, one first applies it to compactly supported truncations and then lets the truncation size tend to infinity. Writing
\beqs
\underline{\zeta}(x)-\underline{\zeta}(x-\psi(x))=a_\psi(x)\psi(x), \qquad a_\psi(x):=\int_0^1\p_x\underline{\zeta}(x-\tau\psi(x))\,\d\tau,
\eeqs
we have $\|a_\psi-\p_x\underline{\zeta}\|_{L^\infty}\lesssim\|\psi\|_{L^\infty}$. Hence, for $\eta$ small enough,
\beqs
\|\psi\|_{L^2} \lesssim \|\underline U-\underline U\circ(\Id-\psi)\|_{X^0} +\|\p_x\psi\|_{L^2}.
\eeqs
Finally, by Taylor expansion,
\beqs
\underline U(x)-\underline U(x-\psi(x)) =\psi(x)\p_x\underline U(x)-\cQ(\psi)(x),
\eeqs
where
\beqs
\cQ(\psi)(x):=\psi(x)^2\int_0^1(1-\tau) \p_x^2\underline U(x-\tau\psi(x))\,\d\tau.
\eeqs
Since $\underline U$ is smooth and periodic and $\widehat\psi$ has fixed compact support,
\beqs
\|\cQ(\psi)\|_{X^0} \lesssim \|\psi\|_{L^\infty}\|\psi\|_{H^{1/2}} \lesssim \|\psi\|_{L^\infty}\|\psi\|_{L^2}.
\eeqs
We can now conclude. Let $\varepsilon>0$ and choose an $\varepsilon$-minimizer $\psi_0$ in \eqref{space-modulatednorm}. Since $\psi=0$ is admissible and
\beqs
\|U^\delta(T)-\underline U\|_{X^0} \leq\delta\|U_1(T)\|_{X^0}+\|\cE^\delta(T)\|_{X^0} \lesssim\theta,
\eeqs
we may take $\varepsilon\leq\theta^2$ and obtain
\beqs
\|U^\delta(T)-\underline U\circ(\Id-\psi_0)\|_{X^0} +\|\p_x\psi_0\|_{L^1\cap L^2}\lesssim\theta.
\eeqs
Thus
\beqs
\|\underline U-\underline U\circ(\Id-\psi_0)\|_{X^0}\lesssim\theta,
\eeqs
and, after adding a common period to $\psi_0$, we infer from the preceding estimates that
\beqs
\|\psi_0\|_{L^\infty}+\|\psi_0\|_{L^2}\lesssim\theta, \qquad \|\cQ(\psi_0)\|_{X^0}\lesssim\theta^2.
\eeqs
Using
\beqs
U^\delta(T)-\underline U\circ(\Id-\psi_0) =\delta U_1(T)+\psi_0\p_x\underline U +\cE^\delta(T)-\cQ(\psi_0),
\eeqs
we infer from the coercivity estimate above that
\beqs
\begin{aligned}
&\|U^\delta(T)-\underline U\circ(\Id-\psi_0)\|_{X^0} +\|\p_x\psi_0\|_{L^1\cap L^2}\\
&\qquad\geq \|\delta U_1(T)+\psi_0\p_x\underline U\|_{X^0} +\|\p_x\psi_0\|_{L^2} -\|\cE^\delta(T)\|_{X^0}-\|\cQ(\psi_0)\|_{X^0}\\
&\qquad\geq c_1\theta-C\theta^2.
\end{aligned}
\eeqs
Taking $\theta$ sufficiently small and then letting $\varepsilon\to0$, we obtain
\beqs
N\big(U^\delta(T_{\delta,\theta}),\underline U\big) \geq\f{c_1}{2}\theta=: \theta_1>0.
\eeqs
The estimate on the initial perturbation and the relation $T_{\delta,\theta}\sim\log(1/\delta)$ follow from the construction of the approximate solution. Setting $T_\delta:=T_{\delta,\theta},$  we finish the proof.
\end{proof}

\appendix

\section{Some properties for pseudo-differential operators}
In this appendix, we recall some useful properties of general pseudo-differential operators:
\beqs
\big[{\rm Op}\big(q(y,z,\eta)\big)f(z)\big](y)=\frac{1}{2\pi}\int_{\mR}\int_{\mR}e^{\i(y-z)\eta}q(y,z,\eta)f(z)\,\d z\d \eta,
\eeqs
where $q(y,z,\eta)$ is called the amplitude. If $q$ is independent of $z,$ namely $q=q(y,\eta),$ then it is called the symbol of a pseudo-differential operator in the standard quantization and in this case we write the corresponding operator as $q(y,D_y).$ We first recall the following result concerning the representation of a pseudodifferential operator after a change of variables.

\begin{prop}\label{PDO-changevar}
Let $q(\rx,D_{\rx})\in\Psi^m$ be a pseudo-differential operator of order $m$, and let $X:\mR\rightarrow \mR$ be a smooth diffeomorphism satisfying $0<c\leq X'(y)\leq C<+\infty.$ Then there exists a unique pseudodifferential operator $p(y,D_y)$ such that
\begin{align*}
p(y,D_y) \big(f\circ X\big)=\big(q(\rx, D_{\rx})f\big)\circ X.
\end{align*}
\end{prop}

\begin{proof}
Let $\rx=X(y).$ We compute
\begin{align*}
&\quad(q(\rx,D_{\rx})f)(\rx)=\frac{1}{2\pi}\int_{\mR}\int_{\mR} e^{\i(\rx-\tilde{\rx})\tilde{\eta}}q({\rx},\tilde{\eta})f(\tilde{\rx})\d \tilde{\rx}\,\d \tilde{\eta}\\
&=\frac{1}{2\pi}\int_{\mR}\int_{\mR} e^{\i\big(X(y)-X(z)\big)\tilde{\eta}}q(X(y),\tilde{\eta})(f\circ X)(z)X'(z)\d z\d \tilde{\eta}\\
&=\frac{1}{2\pi}\int_{\mR}\int_{\mR} e^{\i \,b(y,z) (y-z)\tilde{\eta}}q(X(y),\tilde{\eta})(f\circ X)(z)X'(z)\d \tilde{\eta}\d z\\
&=\frac{1}{2\pi}\int_{\mR}\int_{\mR} e^{\i(y-z)\eta}q\big(X(y),\f{\eta}{b(y,z)}\big)\frac{X'(z)}{b(y,z)}(f\circ X)(z)\,\d \eta\d z
\end{align*}
where $b(y,z)=\int_0^1X'(\tau y+(1-\tau)z)\d \tau.$ Therefore, the PDO $q(\rx,D_{\rx})$ is changed into a general PDO with the amplitude $$a(y,z,\eta)=q\big(X(y),\f{\eta}{b(y,z)}\big)\frac{X'(z)}{b(y,z)}.$$ By \cite[Proposition 0.3.A]{Taylor-PDObook}, the operator $\Op(a(y,z,\eta))$ can be written as a usual PDO whose symbol admits the expansion
\begin{align}\label{sym-expan}
p(y,\eta)\sim \sum_{\alpha=0}^{+\infty}\frac{1}{\,\i^\alpha\alpha!}\, (\p_z^{\alpha}\p_{\eta}^{\alpha} a)(y,z,\eta)|_{z=y}.
\end{align}
where $\sim$ denotes an asymptotic expansion in symbol classes. This proves the proposition.
\end{proof}

\section{Conformal mapping for periodic fluid domains}
\begin{lem}\label{lem-conformal}
Let $\underline{\zeta}\in C^\infty(\mR)$ be $\ell$-periodic and satisfy $\inf_{\mR}(1+\underline{\zeta})>0$. There exist $\ell_c>0$ and a conformal mapping $Z=Z_1+\i Z_2$ from $\Omega_0=\mR\times(-1,0)$ onto $\Omega_{\underline{\zeta}}$, extending to a smooth diffeomorphism between their closures, such that
\begin{align*}
Z_1(\rx+\ell_c,\rz)&=Z_1(\rx,\rz)+\ell,& Z_2(\rx+\ell_c,\rz)&=Z_2(\rx,\rz),\\
Z_2(\rx,0)&=\underline{\zeta}\circ Z_1(\rx,0),& Z_2(\rx,-1)&=-1.
\end{align*}
Moreover, the Riemann stretch $\rho(\rx):=Z_1(\rx,0)$ satisfies $\rho'(\rx)>0$ for any $\rx\in\mR$.
\end{lem}
\begin{proof}
For completeness, we recall the classical construction of conformal coordinates (see, e.g., \cite{Toland96,CV-constant,Constantin22}),
taking advantage of the graph structure of the free surface.
Let $q$ be the smooth $\ell$-periodic solution of the elliptic problem
\beqs
\left\{
\begin{array}{ll}
\Delta q=0 \qquad \text{in } \Omega_{\underline{\zeta}},\\
q(x,\underline{\zeta}(x))=0,\qquad q(x,-1)=-1.
\end{array}
\right.
\eeqs
By the maximum principle and the Hopf lemma,
\beqs
-1<q<0\quad\text{in }\Omega_{\underline{\zeta}},\qquad
\p_z q(x,-1)>0,\qquad
\p_\nu q(x,\underline{\zeta}(x))
=\sqrt{1+|\p_x\underline{\zeta}|^2}\,\p_z q(x,\underline{\zeta}(x))>0.
\eeqs
Since $\Delta\p_z q=0$, a further application of the maximum principle yields
\beqs
\p_z q>0\quad\text{in }\overline{\Omega_{\underline{\zeta}}}.
\eeqs
Let $p$ be a harmonic conjugate of $q$, namely
$\p_xp=\p_zq$ and $\p_zp=-\p_xq$. By the periodicity of $\nabla q$,
\beqs
p(x+\ell,z)=p(x,z)+\ell_c,\qquad
\ell_c:=\int_0^\ell\p_zq(x,-1)\,\d x>0.
\eeqs
For any $\theta\in[-1,0]$, since $\p_zq>0$, there exists a smooth
$\ell$-periodic function $z_\theta$ such that
\beqs
q(x,z_\theta(x))=\theta,\qquad
z_\theta'(x)=-\f{\p_xq}{\p_zq}(x,z_\theta(x)).
\eeqs
Consequently,
\beqs
\f{\d}{\d x}p(x,z_\theta(x))
=\left(\p_zq+\f{|\p_xq|^2}{\p_zq}\right)(x,z_\theta(x))
=\f{|\nabla q|^2}{\p_zq}(x,z_\theta(x))>0.
\eeqs
Together with
$p(x+\ell,z_\theta(x+\ell))=p(x,z_\theta(x))+\ell_c$,
this ensures that $x\mapsto p(x,z_\theta(x))$ is a
diffeomorphism of $\mR$ onto itself.
Thus $p+\i q$ is a conformal diffeomorphism onto the unit strip.
Its inverse $Z$ has the required periodicity and boundary properties.
Finally, since $p(\rho(\rx),\underline{\zeta}(\rho(\rx)))=\rx$,
we have
\beqs
\rho'(\rx)
=\f{\p_zq}{|\nabla q|^2}
(\rho(\rx),\underline{\zeta}(\rho(\rx)))>0.
\eeqs
\end{proof}

\section{Spectral decomposition of the linearized operator}\label{app-spectral}
In this section, we give the proof of Lemma \ref{lem-spectralid}.
\begin{proof}[Proof of Lemma~\ref{lem-spectralid}]
We first show that, for every $\xi$,
\beq\label{spec-id-space}
\sigma\big(L_\xi|_{X^0_{\per,\xi}}\big)
=\sigma\big(L_\xi|_{\cH_{\per}}\big).
\eeq
Let $Y^r_{\per}:=H^r_{\per}\times H^{r+\f12}_{\per}.$ When $\xi\neq 0,$
$X_{\rm{per},\xi}^0\sim Y_{\per}^0.$
Since $\underline{d}\neq 0,$ the operator $L_{\xi}$ is elliptic. 
By eigenvalue or resolvent problems and bootstrapping, the generalized eigenfunctions associated with a finite  eigenvalue in $\cH_{\per}$ are smooth and hence belong to $Y_{\per}^0$ and the reverse holds true obviously. Therefore, \eqref{spec-id-space} holds  for any $\xi\neq 0.$  

At $\xi=0$, the potential component in $X_{\rm{per},0}^0$ is defined modulo
constants. Since $L_0e_0=0$, where $e_0=(0,1)^t$, any eigenfunction associated with a nonzero eigenvalue remains nonzero in the quotient space, thus if $0\neq \lambda\in\sigma(L_0|_{\cH_{\per}}),$ then $\lambda\in \sigma\big(L_0|_{X^0_{\per,0}}\big).$
Conversely, if
$L_0q-\lambda q=ae_0$ with $\lambda\neq0$, then
$q+\f{a}{\lambda}e_0$ is an eigenfunction associated with
$\lambda$. Thus if $0\neq \lambda\in \sigma\big(L_0|_{X^0_{\per,0}}\big)$ then $\lambda\in\sigma(L_0|_{\cH_{\per}}).$ 
Finally, by translation invariance,
$L_0(P\p_x\underline U)=0$, with
$P\p_x\underline U\neq0$ in $X^0_{\per,0}$.
We thus proved \eqref{spec-id-space} for $\xi=0.$

We now prove \eqref{spectralid-fixed}.
Let $\lambda$ belong to the resolvent set of $L_\xi$
on $\cH_{\per}$ for any $\xi.$ In particular,  $\lambda\neq0$. By the resolvent problem and the fact $\underline{d}>0$, we can check that for any $\xi\in (-\frac{\kappa}{2},\frac{\kappa}{2}],$
\beqs
\sup_\xi\|R_\xi(\lambda)\|_{\mathcal B(Y^0_{\per},Y^1_{\per})}<+\infty.
\eeqs
For $\xi\neq0$, we decompose $F=F^\perp+ae_0$, where
the second component of $F^\perp$ has zero mean. By
the definition of $G_\xi[0]$, uniformly in $\xi$, we have
\beqs
\|F\|_{X^r_{\per,\xi}}\sim
\|F^\perp\|_{Y^r_{\per}}+|\xi||a|.
\eeqs
Since $L_0e_0=0$, by smoothness in $\xi,$ we have
$\|L_\xi e_0\|_{Y^0_{\per}}\lesssim|\xi|$.
Using the identity
\beqs
R_\xi(\lambda)e_0
=\f{1}{\lambda}\big(e_0+R_\xi(\lambda)L_\xi e_0\big),
\eeqs
we infer that
$\|R_\xi(\lambda)e_0\|_{X^1_{\per,\xi}}
\lesssim_\lambda|\xi|$.
Therefore,
\begin{align*}
\|R_\xi(\lambda)F\|_{X^1_{\per,\xi}}
&\lesssim_\lambda
\|F^\perp\|_{Y^0_{\per}}+|\xi||a|\lesssim_\lambda\|F\|_{X^0_{\per,\xi}}.
\end{align*}
This uniform estimate, together with the Bloch--Plancherel
identity and \eqref{domain-graph-L}, implies that
$\lambda I-L$ is invertible from $X^1$ onto $X^0$. Thus $\lambda\notin \sigma(L|_{X^0})$ and the direction `$\subset$' is proven.

Conversely, let $\lambda$ be an eigenvalue of $L_{\xi_0}$
on $\cH_{\per}$ with a corresponding smooth eigenfunction
$q$ such that $\|q\|_{X^0_{\per,\xi_0}}>0$. 
Consider $W_\varepsilon$ defined by
\beqs
(\cB W_\varepsilon)(\xi,\cdot)=\chi_\varepsilon(\xi)q,
\eeqs
where $\chi_\varepsilon$ is normalized in $L^2$ and
supported in an $\varepsilon$-neighborhood of $\xi_0$.
By continuity of $L_\xi$ and the Bloch--Plancherel identity,
\beqs
\|(L-\lambda I)W_\vep\|_{X^0}\rightarrow0,
\qquad
\liminf_{\vep\to0}\|W_\vep\|_{X^0}>0.
\eeqs
Thus $\lambda\in\sigma(L|_{X^0})$, which proves
\eqref{spectralid-fixed}, and hence \eqref{spectralid}.
\end{proof}

\section*{Acknowledgments}
The authors thank Erik Wahlén for his continued interest in this work. Both authors acknowledge support from the ANR project ANR-24-CE40-3260.

\textbf{Declaration of AI use.}
This project began in 2025, with the main motivation of establishing
a nonlinear instability result in a setting where the second variation
of the Hamiltonian has infinitely many negative directions, thereby
complementing previous studies.
The overall strategy of the proof and its three main ingredients were
developed by the authors and were already in place by June 2026.
ChatGPT was used during the final stage of manuscript preparation for
proofreading and assisting in the elaboration of the proof of estimate
\eqref{highfrechet-GN}, variants of which have appeared in the literature
without detailed proofs.
All mathematical arguments have been  verified by the authors, who take responsibility for the content.
\bibliographystyle{siam}
\bibliography{wwnonlinear.bib}
\end{document}